\documentclass[11pt]{article}

\usepackage[margin=1in]{geometry}
\usepackage{amsmath,amssymb,amsfonts,amsthm,mathtools}
\usepackage{algorithm}
\usepackage{algpseudocode}
\usepackage{natbib}

\mathtoolsset{showonlyrefs=true}
\numberwithin{equation}{section}
\numberwithin{algorithm}{section}
\allowdisplaybreaks

\usepackage{bbm}
\usepackage{xcolor}
\usepackage[shortlabels]{enumitem}
\usepackage{pifont}
\usepackage[hidelinks]{hyperref}
\usepackage[normalem]{ulem}

\newcommand{\bm}[1]{\boldsymbol{#1}}

\newcommand{\floor}[1]{\lfloor {#1} \rfloor}
\newcommand{\ceil}[1]{\lceil {#1} \rceil}
\newcommand{\dd}{\mathrm{d}}
\newcommand{\one}{\mathbbm{1}}
\newcommand{\E}{\mathbb{E}}
\newcommand{\p}{\mathbb{P}}

\newcommand{\mF}{\mathbb{F}}
\newcommand{\mG}{\mathbb{G}}
\newcommand{\mR}{\mathbb{R}}

\newcommand{\g}{\mathcal{G}}
\newcommand{\f}{\mathcal{F}}

\newcommand{\C}{\mathcal{C}}

\newcommand{\Pc}{\mathcal{P}}
\newcommand{\Lc}{\mathcal{L}}

\newcommand{\law}{\operatorname{Law}}

\newcommand{\bmu}{\bm{\mu}}
\newcommand{\trans}{\mathrm{t}}

\newtheorem{prop}{Proposition}[section]
\newtheorem{thm}[prop]{Theorem}
\newtheorem{lemma}[prop]{Lemma}
\newtheorem{cor}[prop]{Corollary}
\newtheorem{assumption}[prop]{Assumption}

\theoremstyle{definition}
\newtheorem{defi}[prop]{Definition}

\theoremstyle{remark}
\newtheorem{rmk}[prop]{Remark}

\title{Diffusion Limit of Mean-field MDPs with Randomized Policies\\ and Common Noises}
\author{Yanwei Jia \thanks{Email: yanweijia@cuhk.edu.hk, Department of Systems Engineering and Engineering Management, The Chinese University of Hong Kong, New Territories, Hong Kong, China.}
\and Xiaoli Wei \thanks{Email: xiaoli.wei@hit.edu.cn, Institute for Advanced Study in Mathematics, Harbin Institute of Technology, China.}
\and
Xiang Yu \thanks{Email: xiang.yu@polyu.edu.hk, Department of Applied Mathematics, The Hong Kong Polytechnic University, Kowloon, Hong Kong, China.}
\and
Fengyi Yuan \thanks{Email: yuanfengyi@cuhk.edu.cn, School of Science and Engineering, the Chinese University of Hong Kong (Shenzhen), Shenzhen, China.}
}

\date{\vspace{-0.3in}}
\begin{document}

\maketitle
\begin{abstract}
Motivated by the growing adoption of algorithmic decision making, particularly reinforcement learning, this paper investigates the time-scaled limit of discrete-time mean-field  Markov decision processes (MDPs) under randomized feedback policies. At each step, the sampled action can affect the drift and coefficients of both idiosyncratic and common shocks. Interestingly, regardless of the laws of idiosyncratic and common noises in the discrete-time model, we reveal that the limiting dynamics  correspond to the exploratory conditional McKean-Vlasov diffusion process admitting a representation driven by four independent Brownian motions, only one of which is common. In the diffusion limit, the Brownian limits of the original shocks enter the state dynamics with the corresponding policy-averaged diffusion coefficients, while the respective covariance matrices under the policy determine two additional idiosyncratic diffusion terms. Remarkably, randomization of the common-noise coefficient itself generates an additional source of idiosyncratic randomness.  This result provides a unified diffusion representation for a wide class of mean-field Markovian systems under suitable time scaling and justifies the consistency between the continuous-time exploratory stochastic differential equation (SDE) in theoretical studies and the discrete-time observations and samplings in practical implementations. In several motivating examples, the convergence theory is employed to characterize the diffusion limits of the respective discrete-time recursions.

\end{abstract}

\section{Introduction}
With the fast developing artificial intelligence technologies, algorithmic decision making, most predominantly reinforcement learning (RL), has been adopted in a wide context, including the pricing in e-commerce, trading in financial markets, and matching demand and supply on platforms. In contrast to the conventional, model-based decision making theories, which often prescribes a single computed decision, algorithmic decision making in practice has a few unique features: (1) decisions are randomly generated due to adoption of stochastic algorithms; (2) observed information is often affected by a large number of other agents in the environment because agents interact with each other; (3) all agents share certain common information either due to correlation or because they are exposed to the same shock.
Mean-field models, encompassing both mean-field games (MFGs) and mean-field controls (MFCs), provide a tractable mathematical framework to describe and model these features when the population of agents is large. The resulting mean-field system characterizes the evolution of a representative agent whose state transitions and rewards are not only determined by her own decisions and idiosyncratic shocks, but also a \emph{common noise} and the conditional law of the population state (given the common-noise history), see, e.g., \citet{CarmonaDelarueLacker2016CommonNoise,CarmonaDelarue2018Vol1}.

In this paper, we aim to use the continuous-time mean-field system, owing to its analytical appeal of mathematical tools like McKean--Vlasov stochastic differential equations (SDEs), to describe and approximate the dynamics of algorithmic decision making, which are inherently executed in discrete time, and demonstrate its universality and tractability. Our framework is general and covers the discrete-time system that can be written as a general Markovian recursion structure, with randomized action, mean-field interaction, and a controlled common noise. More precisely, at each step, an agent observes the current state, samples an individual action from the randomized policy, experiences random shocks and updates her state. We address several fundamental questions: \emph{Under suitable time scaling, when and in what sense do genuine
discrete-time mean-field MDPs with sampled
actions and possibly non-Gaussian idiosyncratic and common shocks
converge, and what are the limiting dynamics? Beyond the convergence of the state dynamics, a fundamental
issue is how policy randomization affects common and
idiosyncratic sources of randomness in the diffusion limit,
and how this affects the conditional law of the representative
agent's state.}

This question has only been examined in the single-agent setting by \cite{CarmonaLauriere2026MixedPolicies,JiaOuyangZhang2026Sampling,bender2026continuous}, in which an exploratory SDE \citep{wang2020reinforcement} arises as a weak or strong limit of the high-frequency action randomization. In particular, when the volatility term is controlled, the limiting behavior (in the strong sense) is difficult to characterize \citep[Section~7]{CarmonaLauriere2026MixedPolicies} and in general does not need to converge to the corresponding exploratory SDE in the strong sense \citep[Example 4.7]{JiaOuyangZhang2026Sampling}. Therefore, to derive the SDE representation of its weak limit becomes particularly important. Moreover, how the action randomization affects the state dynamics through the mean-field interaction, idiosyncratic noise and common noise remains open.

In this paper, we establish a rigorous diffusion limit theory for a substantially broader class of time-scaled discrete-time mean-field MDPs in which randomized actions can control the drift and both the idiosyncratic and common volatilities. Assuming only finite second moments for the possibly non-Gaussian
idiosyncratic and common shocks, we prove that action sampling
gives rise to two additional Brownian terms in the diffusion limit,
one for each type of shock. At each discrete step of length $h>0$, an action is sampled from a feedback policy depending on the current state and the conditional state distribution given the discrete common-noise history, and the state is updated with drift of order $O(h)$ and idiosyncratic and common noise increments of order $O(\sqrt{h})$. We prove that as $h\downarrow 0$, the joint law of the interpolated state paths, noise paths, and conditional path law converges weakly to that of an exploratory conditional McKean--Vlasov diffusion, and we further establish the convergence of the associated policy value functions. In summary, the main theoretical results of this paper are as follows: %
\begin{itemize}
    \item We establish the weak convergence of time-scaled discrete-time mean-field MDPs under both randomized feedback policies and common noise to continuous-time exploratory conditional McKean--Vlasov diffusions (Theorem~\ref{thm:main-convergence} and Corollary~\ref{cor:full-convergence}), together with the convergence of the corresponding policy value functions (Theorem~\ref{cor:fixed-policy-values}), requiring only finite second moments of noises. Remarkably, our result reveals an invariance principle for policy exploration: regardless of the specific distributions of the discrete idiosyncratic and common noises, the limiting dynamics are universally governed by a Brownian-driven exploratory McKean--Vlasov SDE, which also justifies using Gaussian simulations to approximate policy values under unknown noise distributions (Theorem~\ref{cor:fixed-policy-values}).
Importantly, we establish the joint convergence of  the state process, the original noise processes,
an auxiliary process obtained by subtracting the
policy-averaged common-noise component, and the random
conditional path law, with the latter endowed with
the $2$-Wasserstein topology. Such a joint formulation
enables us to identify the limiting conditional dynamics
while preserving the dependence structure between the
state and the original noise processes, which cannot
be recovered from the marginal law of the state
process alone. As a byproduct,
our discrete-time approximation approach also provides
a constructive proof of weak existence for conditional
McKean--Vlasov SDEs with controlled common-noise
coefficients under continuity and linear growth conditions (Theorems~\ref{thm:main-convergence}
and~\ref{thm:conditional-sde-representation}).
This setting has  rarely been addressed in the
literature  on relaxed formulations of
mean-field control, where the common-noise coefficient
is often assumed to be uncontrolled or constant
\citep[cf.][]{CarmonaDelarueLacker2016CommonNoise,
DjetePossamaiTan2022}. Under an additional Lipschitz condition, we further establish uniqueness
of the joint law in Theorem~\ref{thm:joint-uniqueness}.
    \item We provide a complete four-Brownian-motion SDE representation (Theorem~\ref{thm:conditional-sde-representation}) for the limiting weak solutions,
without imposing any non-degeneracy condition on
the residual covariance matrices. The first two Brownian motions, $W$ and $B$, arise as the scaling limits of the discrete idiosyncratic and common shocks and enter the limiting dynamics with their respective policy-averaged diffusion
coefficients. The two additional Brownian motions, $W^\perp$ and $B^\perp$, capture the residual exploration risk arising from action sampling, with the corresponding diffusion coefficients determined by the covariance matrices of the idiosyncratic and common-noise diffusion coefficients under the randomized policy,
respectively. Of the four Brownian drivers, only $B$ serves as the common noise,
while $W$, $W^\perp$, and $B^\perp$ are idiosyncratic.
Most notably, policy randomization of the common-noise coefficient generates additional idiosyncratic rather than common randomness. By identifying this representation for every subsequential limit of the discrete-time dynamics, we provide a rigorous discrete-time foundation for the exploratory conditional McKean--Vlasov SDE in \citealt{RenWeiYuZhou2026,RenWeiYuZhou2026b}.

\end{itemize}

\subsection{Technical Challenges and Methodology}

In many practical algorithmic decision making applications, such as multi-armed bandits, demand realizations in algorithmic pricing, or economic models with general supply and observation shocks, Brownian motions or It\^o's integral do not necessarily exist, and the noises are neither Gaussian. Working solely with centered, unit-covariance idiosyncratic and common noises, our results demonstrate a \emph{universality} property. To the best of our knowledge, this is the first work to establish the exploratory diffusion limit for controlled dynamics driven by general non-Gaussian discrete noises under a minimal second-moment assumption. This stands in fundamental contrast to existing results on the convergence of discretely sampled policies in continuous-time RL and control \citep[e.g.,][]{JiaOuyangZhang2026Sampling,RenWeiYuZhou2026,CarmonaLauriere2026MixedPolicies}, as well as classical time-discretization schemes for mean-field systems \citep[e.g.,][]{CarmonaDelarueLacker2016CommonNoise}. In the aforementioned studies, the discrete-time model is constructed either as an Euler-type discretization of a continuous-time SDE or by holding a sampled action constant along an underlying Brownian It\^o diffusion between grid points. Consequently, the analysis therein rely heavily on the exact Gaussianity of the increments or on the availability of It\^o's formula and Burkholder--Davis--Gundy inequalities for continuous martingales on each inter-sampling interval. In our setting, without moments of order strictly greater than two, standard tightness criteria for conditional laws in the $2$-Wasserstein space (which typically invoke higher order moment bounds via Brownian quadratic variations; cf.~\citealt{CarmonaDelarueLacker2016CommonNoise}) break down. We overcome this in Lemma~\ref{lemma:uniform-integrability} by introducing a novel truncation-and-rescaling scheme: we construct auxiliary discrete processes driven by centered truncated noises and rescaled by the moment-normalization factor, establishing uniform fourth-moment bounds at each truncation level and a vanishing uniform maximal $L^2$ approximation error as the truncation level grows. This offers the uniform integrability of the squared path norms and the Lindeberg-type condition (Lemma~\ref{lemma:growth-ui-lindeberg}) needed to prove tightness in the $2$-Wasserstein topology and pass to the limit in the discrete generators.

On the other hand, incorporating mean-field interactions and common noise into randomized MDPs makes the characterization of the limiting problem itself highly nontrivial. Even without control randomization, conditional McKean--Vlasov SDEs are delicate mathematical objects because the state dynamics is coupled with a random measure flow conditioned on the common-noise filtration, and establishing weak existence, uniqueness, and martingale representations requires substantial care \citep{CarmonaDelarueLacker2016CommonNoise,HammersleySiskaSzpruch2021WeakMKVCommonNoise,LackerShkolnikovZhang2023}.
A particular difficulty in our convergence analysis
is that conditional distributions are generally
not continuous under joint weak convergence,
whereas both the state dynamics and the randomized
feedback policy depend on the conditional
distribution of the state. To pass from the discrete recursion to the continuous-time limit under mere continuity of the policy-averaged coefficients (Assumption~\ref{ass:averaged-continuity}), we formulate a two-level martingale problem on a canonical path-and-measure space (Definition~\ref{def:weak-solution}), inspired by \citet{DjetePossamaiTan2022}. By introducing an auxiliary process that removes the policy-averaged common-noise increment, we decouple the common-noise martingale structure under the full filtration from the conditional martingale structure given the terminal common-noise $\sigma$-field.
A key step is to establish that the conditional
sampling mechanism is preserved even when
conditioning on the terminal common-noise history
(Lemma~\ref{lemma:grid-conditional-compatibility}).
This allows us to verify the conditional-law
consistency and martingale properties in the limit
(Propositions~\ref{prop:limit-conditional-consistency}
--\ref{prop:limit-conditional-martingale}).

Finally,
a further technical challenge arises when the
common-noise diffusion coefficient depends on
the sampled action. Since the actions are sampled
individually while the common shock is shared by
all agents, it is not immediately clear whether
the additional randomness induced by action
sampling is common or idiosyncratic.
Specifically, our SDE representation in Theorem~\ref{thm:conditional-sde-representation} constructs four mutually orthogonal standard Brownian motions (allowing possibly degenerate residual covariance factors via predictable Moore--Penrose pseudo-inverse projections), each capturing a distinct source of randomness.
Most subtly, in the controlled common-noise diffusion term, while the policy-averaged response aggregates into the population-level common Brownian motion, the centered policy fluctuation around the mean common-noise volatility is conditionally uncorrelated across agents and orthogonal to the common Brownian motion: as shown in Lemma~\ref{lemma:discrete-generator-consistency} and Proposition~\ref{prop:limit-conditional-martingale}, its centered quadratic common-noise term vanishes in $L^1$ as $h\downarrow 0$, whereas its covariance survives to generate the fourth Brownian motion. Interestingly, we prove that the initial state, the limiting idiosyncratic Brownian motion, and both exploration-induced Brownian motions are jointly independent of the terminal common-noise $\sigma$-field, demonstrating that policy randomization in the common-noise coefficient ultimately manifests as an \emph{idiosyncratic} Brownian motion in the diffusion limit.

\subsection{Related Literature}

{Diffusion approximation of discrete-time Markov processes is a classical and fundamental topic in probability theory and operations research. Since the pioneering works of \citet{stroock_varadhan_2006} and \citet{EthierKurtz1986}, diffusion limits have been widely applied to uncontrolled Markovian dynamics or controlled Markov chains under deterministic (pure) policies, including heavy-traffic queueing networks \citep{HalfinWhitt1981,Glynn1990Diffusion}, stochastic approximation and numerical control schemes \citep{KushnerDupuis2001,KushnerYin2003}, market microstructure \citep{ContDeLarrard2013}, and statistical Markov experiments \citep{konakov2014statistical}. Only in recent years, motivated by some stochastic algorithms or the demand of exploration in reinforcement learning, has \emph{policy randomization} been incorporated into this diffusion-limit paradigm, initially in structured settings such as multi-armed bandits and sequentially randomized experiments \citep{fan2021diffusion,kuang2024weak}. Very recently, \citet{CarmonaLauriere2026MixedPolicies} extended this problem to general Markovian control models by examining the link between discrete-time MDPs under mixed policies and exploratory SDEs with relaxed controls. While our paper roughly follows the same paradigm, it differs from previous works, especially \citet{CarmonaLauriere2026MixedPolicies}, in the following essential aspects: we allow general non-Gaussian discrete noises requiring only finite second moments; the policy is randomized and the effect of such a randomization is rigorously characterized via additional Brownian motions in the limit; and we consider mean-field interactions with controlled common noise.

Our paper also bridges the discrete-time and continuous-time strands of the mean-field literature, which have largely been developed in parallel. On the discrete-time side, mean-field MDPs have been formulated to establish dynamic programming on probability measure spaces \citep{PhamWei2016DiscreteMKV,MottePham2022MFMDP,Bauerle2023MFMDP}, providing the natural framework for discrete-time mean-field Q-learning and policy optimization algorithms \citep{GuoHuXuZhang2019MFGLearning,EliePerolatLauriereGeistPietquin2020,AnahtarciKariksizSaldi2023,CarmonaLauriereTan2023MFMDP,GuGuoWeiXu2023MFCLearning}. Yet discrete-time mean-field recursions involve nonlinear one-step transition operators coupled with specific noise distributions, which rarely admit closed-form characterizations. By contrast, continuous-time mean-field models governed by conditional McKean--Vlasov SDEs enjoy a substantially richer analytical toolkit: Lions' differential calculus and It\^o's formula along flows of conditional measures localize multi-step transitions into differential operators \citep{PhamWei2017DynamicProgrammingMKV,CarmonaDelarue2018Vol1}, enabling tractable characterizations via HJB and master equations on the Wasserstein space \citep{CardaliaguetDelarueLasryLions2019,DjetePossamaiTan2022DPP}, and relaxed-control martingale methods \citep{Lacker2015ControlledMartingale,DjetePossamaiTan2022}. Demonstrating that discrete-time mean-field systems converge universally to conditional McKean--Vlasov diffusions therefore allows discrete algorithmic dynamics to inherit this continuous-time analytical tractability.

This continuous-time analytical machinery has likewise driven the rapid development of continuous-time reinforcement learning (RL) for unknown environments, initiated by \citet{wang2020reinforcement} and systematically advanced through martingale-based policy evaluation, policy gradient, actor--critic, and $q$-learning theories \citep{jia2022policy,jia2022policypgac,jia2023q}. Recently, this paradigm has been extended to mean-field games and controls without common noise \citep{FrikhaGermainLaurierePhamSong2023,WYY24,WY25} and further to mean-field control with controlled common noise \citep{RenWeiYuZhou2026,RenWeiYuZhou2026b}. A central tenet of these studies is the adoption of \emph{randomized feedback policies} to incentivize exploration, whose macroscopic state evolution is postulated via an ``exploratory'' SDE with policy-averaged drift and quadratic variation. While recent studies have sought to justify this exploratory formulation by analyzing discretely sampled policies along an underlying continuous-time Brownian diffusion \citep{JiaOuyangZhang2026Sampling,RenWeiYuZhou2026} or via Gaussian Euler discretizations with uncontrolled volatility \citep{CarmonaLauriere2026MixedPolicies}, our convergence and four-Brownian-motion representation theorems provide a rigorous discrete-time foundation for the exploratory conditional McKean--Vlasov dynamics with controlled idiosyncratic and common noises.
}

The rest of this paper is organized as follows. In Section~\ref{sec:examp}, we discuss several motivating examples from reinforcement learning, economics, and algorithmic trading. Section~\ref{sec:problem-formulation} introduces the scaled discrete-time mean-field MDP, its candidate limiting conditional McKean--Vlasov SDE, and the standing assumptions used throughout the paper. In Section~\ref{sec:main-results}, we present our main results, and apply these results to obtain diffusion approximations of the dynamics in motivating examples. All proofs are in Section~\ref{sec:proofs}. Appendix~\ref{sec:technical-formulation} includes some technical setups and notations, such as the canonical spaces and martingale problem formulations of weak solutions.

\section{Motivating Examples}\label{sec:examp}

Many practical algorithms take an incremental form to update the state variables or to update the policies. We give brief descriptions to a few motivating examples in this section and revisit them after presenting the main results.

\subsection{Mean-Field Reinforcement Learning}\label{sec:mfrl}

Mean-field reinforcement learning has been extensively
studied in discrete time, both for MFGs and MFCs,
particularly in settings with finite state and action
spaces (e.g., \citealt{GuoHuXuZhang2019MFGLearning,
GuGuoWeiXu2021}).
Of particular relevance to the diffusion approximation
studied in this paper are formulations allowing for
continuous state and action spaces
(e.g., \citealt{GuGuoWeiXu2023MFCLearning,Angiuli2025}).

Consider a discrete-time mean-field Markov decision
process (MDP) with common noise
(see, e.g., \citealt{MottePham2022MFMDP,
CarmonaLauriereTan2023MFMDP}).
Under a given randomized feedback policy $\pi$,
the state of a representative agent evolves according to
\[
    X_{k+1}
    = F(X_k,\mu_k,a_{k+1},
    \varepsilon_{k+1},\varepsilon_{k+1}^0),
\]
where $F$ is the state transition function,
$\varepsilon_{k+1}$ and $\varepsilon_{k+1}^0$ denote
the standardized idiosyncratic and common shocks, respectively,
and $\mu_k=\mathcal{L}(X_k\mid\mathcal{F}_k^0)$
is the conditional distribution of the state given
the history of common shocks
$\mathcal{F}_k^0=\sigma(\varepsilon_1^0,\ldots,\varepsilon_k^0)$.
At each decision step, the representative agent samples
an action $a_{k+1}\sim\pi(\cdot\mid X_k,\mu_k)$
and receives an instantaneous reward
$r(X_k,\mu_k,a_{k+1})$.

\begingroup
For the diffusion approximation studied here, we specialize $F$ by letting
the two shocks enter linearly,
\begin{equation}
F(x,\mu,a,\varepsilon,\varepsilon^0)
=x+b(x,\mu,a)+\sigma(x,\mu,a)\varepsilon
  +\sigma^0(x,\mu,a)\varepsilon^0.
\label{eq:mfrl-transition}
\end{equation}
\par\endgroup

A fundamental task in both MFGs and MFCs is to
characterize the population dynamics under a given
policy and evaluate the associated expected cumulative
reward
\[
    \mathbb{E}\left[
    \sum_{k=0}^{N-1}r(X_k,\mu_k,a_{k+1})
    +g(X_N,\mu_N)\right].
\]
In model-free reinforcement learning, such policy
evaluation is typically performed using sampled
trajectories without explicit knowledge of the
underlying transition dynamics.

In continuous-time mean-field reinforcement learning
with common noise, the state dynamics under randomized
policies are described by exploratory conditional
McKean--Vlasov SDEs
\citep{RenWeiYuZhou2026,RenWeiYuZhou2026b}.
A natural question is whether, under suitable time
scaling, the discrete-time dynamics generated by
sampled actions and the associated policy values
converge to their continuous-time counterparts
as the decision frequency increases.

\subsection{Public Goods Game}
The public goods game (cf. \citealt{fehr2000cooperation,levin2014public}) is a fundamental experimental prototype in the behavioral economics and psychology that studies the degree of altruism and cooperation between individuals. The game proceeds sequentially, and at every round $k$, the agent $i$ decides $a_k^i$ between contributing to the public good (C), which costs $c$, and not contributing to the public good (D), which costs nothing. The agent's reward is determined by joint total contribution to the public good less the individual cost. We describe its stochastic and large population version by assuming the reward to each individual from the public goods is subject to a common noise $\epsilon_{k+1}$ and there are $N$ agents.

Suppose every agent uses a Q-table-type  algorithm (cf. \citealt{sutton2018reinforcement}) to learn and update their strategy. That is, each agent records two quantities $C_{k}^i,D_{k}^i$, and
chooses the action based on a stochastic policy $\p(a_{k}^i = C{\mid C_k^i,D_k^i,\lambda^i}) = \pi_{k}^i$, receives the reward from the public good  $ U\left(\frac{1}{N}\sum_{j=1}^N
    \one_{\{a_k^j=C\}} \right) +\epsilon_{k+1}$, and finally updates the state variables by
\[\begin{aligned}
C_{k+1}^i = &  C_{k}^i + \ell \one_{\{ a_{k}^i = C\}} \left[ U\left( \frac{1}{N}\sum_{j=1}^N
    \one_{\{a_k^j=C\}} \right) +\epsilon_{k+1}   - c \right],
\\
D_{k+1}^i = & D_{k}^i + \ell \one_{\{ a_{k}^i = D\}} \left[ U\left( \frac{1}{N}\sum_{j=1}^N
    \one_{\{a_k^j=C\}} \right) + \epsilon_{k+1} \right] .
\end{aligned}  \]

In particular, the agent's stochastic policy is specified as the ``soft-max'' form:
\begin{equation}
\pi_k^i=\frac{\exp(C_k^i/\lambda^i)}
{\exp(C_k^i/\lambda^i)+\exp(D_k^i/\lambda^i)},
\end{equation}
where $\lambda^i$ is an exogenous individual type that is assumed to be identically and independently distributed across agents.

\subsection{Social Learning of Degroot Agents}\label{sec:social-learning}
Degroot agent is a learning paradigm often studied in the social networks (cf. \citealt{banerjee2021naive}), in which every agent recursively updates her own judgment by  taking the weighted average of others' views in the network, and dynamically changes their opinions. We describe a fully connected network in a large network with $N$ agents and in addition assume agents can observe a private signal about the common underlying state.

Suppose there is an unknown state $\theta$, and each agent receives
private information regarding the state every round, denoted by
$z_{k+1}^i=\theta+\xi^0_{k+1}+\xi_{k+1}^i$, where $\xi_{k+1}^0,\xi_{k+1}^i$ stand for the common and idiosyncratic error in the private information. Each agent reports an estimate of the state at each
round $Y_k^i$ that is available to the rest of the agents, and can update her estimate by incorporating the new private signal and the observed consensus $\bar Y_k^N=\frac{1}{N}\sum_{j=1}^N Y_k^j$ by a weighted average
\begin{equation}
Y_{k+1}^i= (1-\ell) Y_k^i + \ell a_{k}^i \bar Y_k^N
 + \ell (1 - a_k^i) z_{k+1}^i = (1-\ell) Y_k^i + \ell a_{k}^i \bar Y_k^N
 + \ell (1-a_k^i) (\theta + \xi^0_{k+1}+\xi_{k+1}^i),
\end{equation}
where $a_k^i$ represents agent $i$'s action that is assumed to follow a particular distribution $\pi_k$.
Agent $i$ draws $a_k^i$, the weight on the consensus, before observing $z_{k+1}^i$.

\subsection{Algorithmic Trading in Financial Markets}\label{sec:trading}
Algorithmic collusion may also arise in the financial market when traders use an algorithm to trade against each other. In contrast to the revenue management of sellers who quote the price, in a financial market, there is a common price that is determined by the traders' joint trading amount. We adopt the algorithmic trading framework in \citet{dou2025ai}.

Suppose there are $N$ speculators that use an algorithm to trade in the financial market. At every time $k$, these agents trade a short-lived asset whose fundamental value is $v_k$ and will settle this payoff. Agent $i$ observes a private signal $z_{k}^i = v_k+\epsilon_k^i$ about the fundamental value but faces price uncertainty. Here $\epsilon_k^i$ is the accumulated idiosyncratic noise. We assume that its increments $\epsilon_{k+1}^i-\epsilon_k^i$ are independent across periods. The price $p_k$ is determined by a market maker after every trader submits an order $q_{k}^i\sim \pi(\cdot|z_{k}^i;\theta_{k}^i)$, where the trading quantity is a random draw from a stochastic policy given the private signal $z_{k}^i$ and $\theta_k^i$ stands for the configuration of this policy. We assume that the price is determined by the market maker as $p_k = A_p \frac{1}{N}\sum_{j=1}^N q_k^j + u_k+B_p$, where $A_p,B_p$ are two constants and $u_k$ stands for the demand shock beyond the agents' trading. Therefore, the agent $i$ profits from this trade $q_{k}^i (v_k - p_k)$, and then updates the policy by a REINFORCE-type (cf. \citealt{sutton2018reinforcement}) algorithm:
\[ \theta_{k+1}^i = \theta_{k}^i + \ell \frac{\partial \log \pi(q_{k}^i|z_{k}^i;\theta)}{\partial \theta}\mid_{\theta = \theta_{k}^i}q_{k}^i (v_k - p_k)  . \]

{\normalcolor
\subsection{A Weak Signal Regime}\label{sec:example-scaling}

In the preceding algorithmic trading example, there is a consensus that, over a short trading interval,
the sign of expected net gains may be very hard to determine relative to fluctuations
caused by demand shocks. How do such weak signals accumulate over many
decisions? The same question arises for state increments in mean-field
reinforcement learning, payoffs in the public goods game, and private
observations in the DeGroot model. We index the updates by $t_k=kh$,
which need not measure elapsed physical time.

For bandits, \citet[Definition~3]{kuang2024weak} consider a weak signal
regime in which each arm's mean reward is of order $\sqrt h$ and its
reward variance stays of order one. The gaps between mean rewards
thus shrink as in \citet{fan2021diffusion}.
Over $1/h$ draws of an arm, multiplying the cumulative reward by $\sqrt h$
keeps both its mean and its standard deviation of order one.
More generally, let $S_k$ be the unscaled state after $k$ updates.
Suppose that, given the history and the chosen action, $S_{k+1}-S_k$
has mean $\sqrt h\,b$ and covariance of order one.
With idiosyncratic and common shocks, the scaled state
$\bar X_k^h=\sqrt h\,S_k$ evolves according to
\begin{equation}
\bar X_{k+1}^h-\bar X_k^h=
\sqrt h\big[\sqrt h\,b+\sigma\varepsilon_{k+1}
                   +\sigma^0\varepsilon_{k+1}^0\big]
=h b+\sqrt h\,\sigma\varepsilon_{k+1}
    +\sqrt h\,\sigma^0\varepsilon_{k+1}^0.
\end{equation}
The conditional mean and covariance of the scaled increment are both
of order $h$, as in \eqref{eq:discrete-time-h} below. See also Subsection \ref{sec:example-limits} for a discussion of the limiting dynamics in aforementioned examples.
}

\section{Problem Formulation and Assumptions}\label{sec:problem-formulation}

We first introduce the discrete-time model and its continuous-time
interpolation, followed by the averaged coefficients and candidate limit
problem. We collect the assumptions on the model data and sampling rule
in Section~\ref{sec:assumptions}. In Appendix~\ref{sec:technical-formulation},
we specify the discrete history and the conventions for conditional laws,
then introduce the canonical spaces and filtrations used to define weak
solutions of the limiting equation.

\subsection{Discrete Model and Time Scaling}\label{sec:discrete-model}

Fix a time step $h>0$ and define the grid $t_k = kh$. We work directly with a representative mean-field state process $(\bar X_k^h)_{k\ge0}$, where $\bar X_k^h\in\mathbb R^d$. With an initial condition $\bar X^h_0\equiv X_0$ of law $\lambda$, the discrete-time update is
\begin{equation}
\label{eq:discrete-time-h}
\bar X_{k+1}^{h}
= \bar X_k^{h}
+ h b\left( \bar X_k^{h}, \bar \mu_k^{h},a^h_{k+1}\right)
+ \sqrt{h}\,\sigma\left( \bar X_k^{h}, \bar \mu_k^{h}, a^h_{k+1}\right)\varepsilon_{k+1}
+ \sqrt{h}\,\sigma^0(\bar X^h_k,\bar \mu^h_k{,a_{k+1}^h})\varepsilon_{k+1}^{0}.
\end{equation}
Here $a_{k+1}^{h}\in U$ is sampled from a feedback policy
$\pi\!\left(\cdot\mid \bar X_k^{h},\bar \mu_k^{h}\right)$.
We consider the general case that the common noise is also controlled.
The variables $\varepsilon_{k+1}\in\mR^n$ and
$\varepsilon_{k+1}^{0}\in\mR^l$ denote the idiosyncratic noise and
common noise, respectively. We set
\[
\bar\mu_k^h := \law\left(\bar X_k^{h}\mid \mathcal{F}_k^0\right),
\]
where the common-noise filtration is
\[
\mathcal{F}_k^0 := \sigma\left(\varepsilon_\ell^0:\,1\leq\ell\leq k\right),
\qquad \mathcal F_0^0:=\{\varnothing,\Omega\}.
\]
We write $\mathcal H_k^h$ for the full discrete history through step $k$.
The precise history and conditional-law conventions are specified in
Appendix~\ref{sec:interpolation}.

\begin{rmk}
\begin{enumerate}[label=(\arabic*)]
\item We restrict \eqref{eq:discrete-time-h} to linear dependence on the
idiosyncratic and common noises,
while allowing the coefficients and the randomized policy to depend
nonlinearly on the state and the conditional law. Both noise laws may
be non-Gaussian. This form covers a broad class of discrete stochastic
models with nonlinear drift, multiplicative noise, and randomized feedback.
See motivating examples in Section \ref{sec:examp}.
\item As in Subsection~\ref{sec:example-scaling}, $h$ denotes an
interval of scaled time. Conditional on the history through step $k$
and the action sampled for the next update, the increment in
\eqref{eq:discrete-time-h} has mean $h b$ and covariance
$h\big(\sigma\sigma^\top+\sigma^0(\sigma^0)^\top\big)$.
A financial motivation for diffusion scaling comes from
\citet{ContDeLarrard2013}, who derive a price diffusion limit from
limit order book dynamics.
\end{enumerate}
\end{rmk}

Fix $T>0$ and write $\C^k:=C([0,T];\mR^k)$ with the uniform norm.
Set $N_h:=\floor{T/h}+1$ so that the grid through $t_{N_h}$ covers $[0,T]$.
For $t\in[t_k,t_{k+1})$, define the piecewise linear interpolation
\begin{equation}
X_t^{h}
= \bar X_k^{h} + \frac{t-t_k}{h}(\bar X_{k+1}^{h}-\bar X_k^{h}).
\end{equation}
Similarly, let $W^h$ and $B^h$ be the piecewise linear interpolations of
\begin{equation}
\bar W_k^h:=\sqrt h\sum_{j=1}^k\varepsilon_j,
\qquad
\bar B_k^h:=\sqrt h\sum_{j=1}^k\varepsilon_j^0.
\end{equation}
{To isolate the effect of common noise, we define the policy-averaged coefficient}
\begin{equation}
\bar\sigma^0(x,\mu):=\int_U\sigma^0(x,\mu,a)\,\pi(\dd a\mid x,\mu),
\end{equation}
and set
\begin{equation}
\bar Y_k^h:=\bar X_k^h-
\sum_{j=0}^{k-1}\sqrt h\,
\bar\sigma^0(\bar X_j^h,\bar\mu_j^h)\varepsilon_{j+1}^0,
\qquad \bar Y_0^h=X_0,
\label{eq:discrete-y-h}
\end{equation}
Let $Y^h$ be its piecewise linear interpolation on the same grid.

We fix a regular conditional law
\begin{equation}
\hat\bmu^h:=\law\big((X^h,Y^h,W^h)\mid\mathcal F_{N_h}^0\big)
\quad\text{on }\C^d\times\C^d\times\C^n,
\label{eq:conditional-path-law-h}
\end{equation}
and define $\mu_t^h$ as its state marginal at time $t$,
\begin{equation}
\mu_t^h:=(e_t^X)_\#\hat\bmu^h,
\qquad e_t^X(x,y,w):=x_t,\qquad 0\leq t\leq T.
\end{equation}
Under Assumption~\ref{ass:discrete}, $\mu_{t_k}^h=\bar\mu_k^h$ almost surely
at each grid time $t_k\leq T$, as shown in Appendix~\ref{sec:interpolation}.

Our goal is to prove that the joint law of $(X^h,Y^h,W^h,B^h,\hat\bmu^h)$ converges weakly,
as $h\downarrow0$,  to the solution of
McKean--Vlasov SDE \eqref{eq:limit-sde-relaxed} below.

\subsection{Policy Averaging and the Limiting Diffusion}\label{sec:limit-problem}

For the fixed policy $\pi$ and $(x,\mu)\in\mR^d\times\Pc_2(\mR^d)$,
define the averaged drift and idiosyncratic diffusion coefficient by
\begin{equation}
\bar b(x,\mu):=\int_U b(x,\mu,a)\,\pi(\dd a\mid x,\mu),
\qquad
\bar\sigma(x,\mu):=\int_U\sigma(x,\mu,a)\,\pi(\dd a\mid x,\mu).
\label{eq:averaged-coefficients}
\end{equation}
The growth bounds in Assumption~\ref{ass:discrete} ensure that these
integrals are finite.

Fix positive integers $m,m_0$ and Borel maps $\gamma$ and $\gamma^0$ on $\mR^d\times\Pc_2(\mR^d)$
with values in $\mR^{d\times m}$ and $\mR^{d\times m_0}$, respectively,
that factor the two policy covariances. Suppressing the coefficient
arguments at each $(x,\mu)$, we require
\begin{align}
\gamma\gamma^\trans
&=\int_U(\sigma-\bar\sigma)(\sigma-\bar\sigma)^\trans\,\pi(\dd a\mid x,\mu),\nonumber\\*
\gamma^0(\gamma^0)^\trans
&=\int_U(\sigma^0-\bar\sigma^0)(\sigma^0-\bar\sigma^0)^\trans\,\pi(\dd a\mid x,\mu).
\label{eq:residual-covariance-factor}
\end{align}
Under Assumption~\ref{ass:discrete}, both right-hand sides are Borel and
nonnegative definite, so their symmetric nonnegative square roots give a
choice with $m=m_0=d$.
Taking traces in \eqref{eq:residual-covariance-factor} and expanding the centered squares gives
\begin{align}
\|\gamma\|_{\mathrm{HS}}^2+\|\gamma^0\|_{\mathrm{HS}}^2
&=\int_U\big(\|\sigma\|_{\mathrm{HS}}^2+\|\sigma^0\|_{\mathrm{HS}}^2\big)
\,\pi(\dd a\mid x,\mu)-\|\bar\sigma\|_{\mathrm{HS}}^2-\|\bar\sigma^0\|_{\mathrm{HS}}^2\nonumber\\*
&\leq C\big(1+|x|^2+M_2(\mu)^2\big),
\end{align}
where the inequality follows from the diffusion growth bound in Assumption~\ref{ass:discrete}.

Our goal is to identify a limit satisfying the McKean--Vlasov SDE with common noise
\begin{align}
\dd X_t
&=\bar b(X_t,\mu_t)\,\dd t
+\bar\sigma(X_t,\mu_t)\,\dd W_t
+{\gamma(X_t,\mu_t)\,\dd W_t^\perp}\nonumber\\*
&\quad+{\bar\sigma^0(X_t,\mu_t)\,\dd B_t
+\gamma^0(X_t,\mu_t)\,\dd B_t^\perp},\nonumber\\*
\mu_t&=\law(X_t\mid\g_t)=\law(X_t\mid\g_T),
\qquad X_0\sim\lambda.
\label{eq:limit-sde-relaxed}
\end{align}
Here $(W,W^\perp,B^\perp,B)$ is a standard $(n+m+m_0+l)$-dimensional Brownian
motion in the ambient filtration, and the common filtration
$(\g_t)_{t\in[0,T]}$ contains $\sigma(B_s:s\leq t)$ at time $t$.
The fluctuations of $\sigma$ and $\sigma^0$ under the policy contribute
the terms driven by $W^\perp$ and $B^\perp$, respectively. The three
Brownian motions $(W,W^\perp,B^\perp)$ are jointly independent of $\g_T$.
Theorem~\ref{thm:conditional-sde-representation} realizes this
system for every weak solution in Definition~\ref{def:weak-solution}
in Appendix~\ref{sec:conditional-martingale-formulation}.

\subsection{Assumptions}\label{sec:assumptions}

We summarize the list of model assumptions used throughout the paper. The first
concerns the discrete dynamics for every $h>0$. Its linear growth
conditions are comparable to Assumption~A.1 of
\citet{DjetePossamaiTan2022}.

\begin{assumption}\phantomsection\label{ass:discrete}
\begin{enumerate}
\item The action space $U$ is Polish. The policy $\pi$ is a Borel stochastic
kernel on $U$ given $\mR^d\times\Pc_2(\mR^d)$, where
$\Pc_2(\mR^d)$ carries its $2$-Wasserstein Borel structure. The functions
\[
b:\mR^d\times\Pc_2(\mR^d)\times U\to\mR^d,\qquad
\sigma:\mR^d\times\Pc_2(\mR^d)\times U\to\mR^{d\times n},
\]
and
\[
\sigma^0:\mR^d\times\Pc_2(\mR^d){\times U}\to\mR^{d\times l}
\]
are Borel measurable.
\item $X_0\sim \lambda\in \Pc_2(\mR^d)$. Write $\nu:=\law(\varepsilon_1)$ and $ \nu^0:=\law(\varepsilon_1^0)$. The idiosyncratic and common noise laws satisfy
\[
\int_{\mR^n}y\,\nu(\dd y)=0,\quad
\int_{\mR^n}yy^\trans\,\nu(\dd y)=I_n,\qquad
\int_{\mR^l}y^0\,\nu^0(\dd y^0)=0,\quad
\int_{\mR^l}y^0(y^0)^\trans\,\nu^0(\dd y^0)=I_l.
\]
\item For each $h>0$ and every $k\geq0$, the next action,
idiosyncratic noise, and common noise
have the conditional law
\begin{equation}
\law\big(a_{k+1}^h,\varepsilon_{k+1},\varepsilon_{k+1}^0
          \mid\mathcal H_k^h\big)(\dd a,\dd y,\dd y^0)
=\pi\big(\dd a\mid\bar X_k^h,\bar\mu_k^h\big)
  \nu(\dd y)\nu^0(\dd y^0),\quad \p-\mathrm{a.s.}.
\label{eq:conditional-sampling}
\end{equation}
In particular, the policy is allowed to depend on the current state and
conditional law, whereas the idiosyncratic and common noises at step $k+1$
are independent of the past and, conditionally on $\mathcal H_k^h$,
independent of the action and of each other.
\item There exists a constant $C>0$ such that for any $(x,\mu,a)\in \mR^d\times \Pc_2(\mR^d)\times U$, we have
   \begin{align}
       &|b(x,\mu,a)|\leq C\big(1+|x|+M_2(\mu)\big),\\
       &\|\sigma(x,\mu,a)\|_{\mathrm{HS}}^2+\|\sigma^0(x,\mu,a)\|_{\mathrm{HS}}^2\leq C\big(1+|x|^2+M_2(\mu)^2\big),
   \end{align}
where $M_2(\mu):=(\int_{\mR^d}|x|^2\mu(dx))^{1/2}$ and
$\|\cdot\|_{\mathrm{HS}}$ denotes the Hilbert--Schmidt norm.
\end{enumerate}
\end{assumption}

\begin{assumption}\label{ass:averaged-continuity}
The maps $\bar b$, $\bar\sigma$, $\bar\sigma^0$, and
$\gamma\gamma^\trans+\gamma^0(\gamma^0)^\trans$ are continuous
on $\mR^d\times\Pc_2(\mR^d)$, where the state variable carries the
Euclidean topology and the measure variable carries the $2$-Wasserstein
topology.
\end{assumption}

Assumption~\ref{ass:discrete} suffices for the SDE representation of the limiting dynamics.
It also yields tightness of the discrete joint laws, and Theorem~\ref{thm:main-convergence}
uses the additional continuity in Assumption~\ref{ass:averaged-continuity} to identify
every subsequential limit as a weak solution of \eqref{eq:limit-sde-relaxed}.
Notice that the last map in
Assumption~\ref{ass:averaged-continuity} is, according to \eqref{eq:residual-covariance-factor}, the sum of the two policy covariances
and is independent of the choice of $\gamma$ and $\gamma^0$.
To address uniqueness, on the other hand, we need the following Lipschitz condition on each coefficient
in \eqref{eq:limit-sde-relaxed} (including $\gamma$ and $\gamma^0$).

\begin{assumption}\label{ass:uniqueness-lipschitz}
There exist factors $\gamma$ and $\gamma^0$ satisfying
\eqref{eq:residual-covariance-factor} and a constant $L<\infty$ such that
each $f\in\{\bar b,\bar\sigma,\gamma,\bar\sigma^0,\gamma^0\}$ satisfies
\begin{equation}
\|f(x,\mu)-f(x',\mu')\|
\leq L\bigl(|x-x'|+W_2(\mu,\mu')\bigr),
\label{eq:uniqueness-lipschitz}
\end{equation}
for all $x,x'\in\mR^d$ and $\mu,\mu'\in\Pc_2(\mR^d)$.
Here the norms are Euclidean for vectors and Hilbert--Schmidt for
matrices.
\end{assumption}

\section{Main Results}\label{sec:main-results}

As we consider the weak convergence from discrete to continuous-time model, it is convenient to first establish that the limit dynamics solves some McKean--Vlasov equations {\it weakly}, and then derive its SDE representation. We start with such a SDE representation theorem, and then prove the subsequential convergence via tightness techniques. We also
provide a sufficient condition for uniqueness of the complete joint law, and under this uniqueness condition, establish the convergence of
fixed policy values.

{\bf Notations and Conventions:} For the joint-law statements, we use the auxiliary process $Y^h$ and
conditional path law $\hat\bmu^h$ defined in
Subsection~\ref{sec:discrete-model}.
The auxiliary coordinate satisfies
$Y_t=X_t-\int_0^t{\bar\sigma^0}(X_s,\mu_s)\,\dd B_s$.
We write $\hat\bmu$ for the conditional path law of $(X,Y,W)$ given
the terminal common-noise $\sigma$-field $\bar\g_T$ and set
$\mu_t=(e_t^X)_\#\hat\bmu$, where $e_t^X(x,y,w):=x_t$.
The canonical coordinates on $\hat\Omega=\C^d\times\C^d\times\C^n$
and $\bar\Omega=\hat\Omega\times\C^l\times\Pc_2(\hat\Omega)$,
the filtrations, and the process $(\hat\mu_t)_{t\in[0,T]}$ are specified in
Appendix~\ref{sec:canonical-formulation}. As $h\to0$, we seek convergence of the joint law
\[
\law\left(X^h,Y^h,W^h,B^h,\hat\bmu^h\right)
\Rightarrow
\law\left(X,Y,W,B,\hat\bmu\right),
\]
with the uniform topology for each path coordinate and the
$2$-Wasserstein topology for the conditional path law. The limit is expected to solve \eqref{eq:limit-sde-relaxed} \emph{weakly}. The definition is adapted from \cite{DjetePossamaiTan2022} and we provide details in Appendix \ref{sec:conditional-martingale-formulation}. Denote by $R(\lambda, \pi)$ the set of weak solutions with initial distribution $\lambda$ and randomized policy $\pi$. We now present our main results, including the SDE characterization of $\bar\p \in R(\lambda,\pi)$ and its weak convergence from discrete time dynamics.

\subsection{SDE representation of limit dynamics}\label{sec:main-sde-representation}

\begin{thm}\label{thm:conditional-sde-representation}
Suppose Assumption~\ref{ass:discrete} holds. Fix integers $m,m_0\geq1$
and Borel factors $\gamma$ and $\gamma^0$ with $m$ and $m_0$ columns,
respectively, satisfying
\eqref{eq:residual-covariance-factor}. Denote the lifts of
$(X,Y,W,B,\hat\bmu)$ by
$(\tilde X,\tilde Y,\tilde W,\tilde B,\tilde\bmu)$ and set
$\tilde\mu_t=(e_t^X)_\#\tilde\bmu$. Then, for every $\bar\p\in R(\lambda,\pi)$, there exists an extension
$(\tilde\Omega,\tilde\f,\tilde\p)$ of the canonical probability space,
with filtrations $\tilde\mG\subset\tilde\mF$ and processes
$\tilde W^\perp$ and $\tilde B^\perp$ of dimensions $m$ and $m_0$,
respectively, such that the following hold:

\begin{enumerate}
\item  $(\tilde W,\tilde W^\perp,\tilde B^\perp,\tilde B)$ is a standard
$(n+m+m_0+l)$-dimensional $(\tilde\p,\tilde\mF)$-Brownian motion and
$\tilde B$ is $\tilde\mG$-adapted, where $\tilde\mG$ is the lift
of $\bar\mG$.

\item Writing $f_t=f(\tilde X_t,\tilde\mu_t)$ for $f\in \{\bar b, \bar\sigma, \bar\sigma^0,\gamma,\gamma^0\}$,
we have, $\tilde\p$-almost surely,
\begin{align}
\dd\tilde X_t
&=\bar b_t\,\dd t+\bar\sigma_t\,\dd\tilde W_t+\gamma_t\,\dd\tilde W_t^\perp
+\bar\sigma_t^0\,\dd\tilde B_t+\gamma_t^0\,\dd\tilde B_t^\perp,\nonumber\\*
\dd\tilde Y_t
&=\bar b_t\,\dd t+\bar\sigma_t\,\dd\tilde W_t+\gamma_t\,\dd\tilde W_t^\perp
+\gamma_t^0\,\dd\tilde B_t^\perp,\nonumber\\*
\tilde\mu_t
&=\law_{\tilde\p}(\tilde X_t\mid\tilde\g_t)
=\law_{\tilde\p}(\tilde X_t\mid\tilde\g_T),
\qquad 0\leq t\leq T.
\label{eq:brownian-representation}
\end{align}
Here $\tilde X_0=\tilde Y_0$.

\item The lifted coordinates satisfy
\begin{equation}
\law_{\tilde\p}(\tilde X,\tilde Y,\tilde W,\tilde B,\tilde\bmu)
=\bar\p
=\law_{\bar\p}(X,Y,W,B,\hat\bmu).
\label{eq:representation-joint-law}
\end{equation}
Moreover,
\begin{equation}
\law_{\tilde\p}\big((\tilde X_0,\tilde W,\tilde W^\perp,\tilde B^\perp)
\mid\tilde\g_T\big)
=\lambda\otimes\mathsf W_n\otimes\mathsf W_m\otimes\mathsf W_{m_0},
\label{eq:representation-independence}
\end{equation}
where $\mathsf W_k$ denotes Wiener measure on $\C^k$.
\end{enumerate}
\end{thm}

\begin{rmk}
\citet[Proposition~4.8 and Appendix~B.2]{DjetePossamaiTan2022}
represent relaxed control rules by conditional martingale measures
along with the idiosyncratic noise $W$.
In the present fixed-feedback setting,
Theorem~\ref{thm:conditional-sde-representation} further develops a
finite-dimensional Brownian realization.
It gives the joint-law identity \eqref{eq:representation-joint-law}
and the independence identity
\eqref{eq:representation-independence} for every admissible law and
every pair of Borel factors in \eqref{eq:residual-covariance-factor}.
Each factor might be degenerate.
\citet[Section~2.2 and Appendix~B]{RenWeiYuZhou2026}
derive the corresponding four Brownian terms in their equations
(2.7) and (B.4) by averaging the joint generator.
Theorem~\ref{thm:main-convergence} and the representation above justify
this decomposition for each sub-sequential limit of the discrete dynamics.
In particular, both additional Brownian motions are jointly independent
of the terminal common-noise $\sigma$-field $\tilde\g_T$.
\end{rmk}

The proof of Theorem~\ref{thm:conditional-sde-representation} is given
in Subsection~\ref{sec:sde-representation}.

\subsection{Convergence of dynamics}\label{sec:main-dynamics-convergence}

We next establish subsequential convergence to the weak-solution
class $R(\lambda,\pi)$. All weak convergence below is on
$\hat\Omega\times\C^l\times\Pc_2(\hat\Omega)$, with the uniform
topologies on the path coordinates and the $2$-Wasserstein topology on
the conditional-path-law coordinate, as in
Appendix~\ref{sec:canonical-formulation}.

\begin{thm}\label{thm:main-convergence}
Suppose Assumptions~\ref{ass:discrete} and~\ref{ass:averaged-continuity}
hold. Then the joint laws
\begin{equation}
\law(X^h,Y^h,W^h,B^h,\hat\bmu^h)
\end{equation}
are relatively compact as $h\downarrow0$, and every weak limit belongs
to $R(\lambda,\pi)$. In particular, every sequence $h_j\downarrow0$
admits a subsequence along which
\begin{equation}
\law(X^{h_j},Y^{h_j},W^{h_j},B^{h_j},\hat\bmu^{h_j})
\Rightarrow\bar\p
\end{equation}
for some $\bar\p\in R(\lambda,\pi)$, where the subsequence is still
indexed by $j$, and hence $R(\lambda,\pi)$ is nonempty.
\end{thm}

Theorem~\ref{thm:main-convergence} identifies all subsequential limits
without requiring uniqueness. The Brownian representation in
Theorem~\ref{thm:conditional-sde-representation} allows us to
establish uniqueness under Assumption~\ref{ass:uniqueness-lipschitz}.
This condition also ensures that the conditional path laws are
determined by the common Brownian motion.

\begin{thm}\label{thm:joint-uniqueness}
Suppose Assumptions~\ref{ass:discrete}, \ref{ass:averaged-continuity},
and~\ref{ass:uniqueness-lipschitz} hold. Then $R(\lambda,\pi)$ contains
at most one probability measure. For every $\bar\p\in R(\lambda,\pi)$,
the conditional path
laws admit versions satisfying, $\bar\p$-almost surely and
simultaneously for all $t\in[0,T]$,
\begin{equation}
\hat\mu_t
=\law_{\bar\p}\bigl((X_{\cdot\wedge t},Y_{\cdot\wedge t},W)
\mid\f_t^B\bigr),
\label{eq:conditional-law-natural-common-noise}
\end{equation}
where $(\f_t^B)_{t\in[0,T]}$ is the completed natural filtration of
$B$ under $\bar\p$. In particular, $\hat\bmu$ is a measurable
function of $B$ up to a $\bar\p$-null set.
\end{thm}

Combining the relative compactness and identification in
Theorem~\ref{thm:main-convergence} with the joint uniqueness in
Theorem~\ref{thm:joint-uniqueness} gives convergence of the entire family.

\begin{cor}\label{cor:full-convergence}
Suppose Assumptions~\ref{ass:discrete}, \ref{ass:averaged-continuity},
and~\ref{ass:uniqueness-lipschitz} hold.
Then $R(\lambda,\pi)$ has a unique element $\bar\p$, and
\begin{equation}
\law(X^h,Y^h,W^h,B^h,\hat\bmu^h)
\Rightarrow\bar\p,
\qquad h\downarrow0.
\end{equation}
\end{cor}

The proofs of
Theorems~\ref{thm:main-convergence} and~\ref{thm:joint-uniqueness}
and Corollary~\ref{cor:full-convergence} are given in
Subsection~\ref{sec:proof-main-results}.

\subsection{Convergence of fixed policy values}\label{sec:fixed-policy-values}

Throughout this subsection, Assumptions~\ref{ass:discrete},
\ref{ass:averaged-continuity}, and~\ref{ass:uniqueness-lipschitz} hold.
We fix the policy $\pi$, the coefficients $b,\sigma,\sigma^0$, the initial
law $\lambda$, and the horizon $T>0$. By
Corollary~\ref{cor:full-convergence}, $R(\lambda,\pi)$ has a unique
element $\bar\p$.

Let the running reward
$r:\mR^d\times\Pc_2(\mR^d)\times U\to\mR$ and the terminal
reward $g:\mR^d\times\Pc_2(\mR^d)\to\mR$ be Borel measurable.
We write
\begin{equation}
\bar r^\pi(x,\mu)
:=\int_U r(x,\mu,a)\,\pi(\dd a\mid x,\mu)
\end{equation}
for the policy-averaged running reward and impose the following conditions.

\begin{assumption}\label{ass:policy-rewards}
There exists $C>0$ such that
\begin{equation}
|g(x,\mu)|+\int_U|r(x,\mu,a)|\,\pi(\dd a\mid x,\mu)
\leq C\bigl(1+|x|^2+M_2(\mu)^2\bigr),
\end{equation}
for every $(x,\mu)\in\mR^d\times\Pc_2(\mR^d)$.
There exist $L_r,L_g\geq0$ such that
\begin{align}
|\bar r^\pi(x,\mu)-\bar r^\pi(x',\mu')|
&\leq L_r\bigl(|x-x'|+W_2(\mu,\mu')\bigr),\nonumber\\
|g(x,\mu)-g(x',\mu')|
&\leq L_g\bigl(|x-x'|+W_2(\mu,\mu')\bigr),
\end{align}
for all $(x,\mu),(x',\mu')\in\mR^d\times\Pc_2(\mR^d)$.
\end{assumption}

For $h=T/N$ with a positive integer $N$, define the discrete value
and its continuous-time counterpart by
\begin{align}
J_h^\pi
&:=\E\left[
h\sum_{k=0}^{N-1}r(\bar X_k^h,\bar\mu_k^h,a_{k+1}^h)
+g(\bar X_N^h,\bar\mu_N^h)\right],\nonumber\\
J^\pi
&:=\E^{\bar\p}\left[
\int_0^T\bar r^\pi(X_t,\mu_t)\,\dd t
+g(X_T,\mu_T)\right],
\qquad \bar \p\in R(\lambda,\pi).
\end{align}
Assumption~\ref{ass:policy-rewards},
Lemma~\ref{lemma:uniform-moment-localization}, and the moment condition
in Definition~\ref{def:weak-solution} ensure that these values are finite.

To quantify the effect of the dynamics on policy values, let us equip
$\C^d\times\Pc_2(\hat\Omega)$ with the metric
\begin{equation}
\mathsf d\bigl((x,q),(x',q')\bigr)
:=\|x-x'\|_\infty+W_{2,\hat\Omega}(q,q').
\end{equation}
Here $W_{2,\hat\Omega}$ is the $2$-Wasserstein distance for the
product uniform norm on $\hat\Omega$, as in
Proposition~\ref{prop:mu-tightness}. Write $W_{1,\mathsf d}$ for the
Wasserstein distance of order one induced by $\mathsf d$, and define
the Wasserstein approximation error
\begin{equation}
\mathcal E_W(h)
:=W_{1,\mathsf d}\bigl(
\law(X^h,\hat\bmu^h),\law_{\bar\p}(X,\hat\bmu)\bigr).
\end{equation}

The full convergence in Corollary~\ref{cor:full-convergence},
together with the uniform integrability in
Lemma~\ref{lemma:uniform-integrability} and the conditional-law
identity \eqref{eq:conditional-path-law-h}, ensures that
$\mathcal E_W(h)\to0$ as $h\downarrow0$.

\begin{thm}\label{cor:fixed-policy-values}
Let Assumptions~\ref{ass:discrete}, \ref{ass:averaged-continuity},
\ref{ass:uniqueness-lipschitz}, and~\ref{ass:policy-rewards} hold.
There exists some $C_T<\infty$, depending only on $T$, the growth bounds
in Assumption~\ref{ass:discrete}, and the second moment of $\lambda$,
such that, for $h=T/N\leq1$,
\begin{equation}
|J_h^\pi-J^\pi|
\leq(TL_r+L_g)\mathcal E_W(h)+C_TL_r\sqrt h.
\label{eq:fixed-policy-value-bounds}
\end{equation}
In particular, $J_h^\pi\to J^\pi$ as $h\downarrow0$.
\end{thm}

Theorem~\ref{cor:fixed-policy-values} separates the Wasserstein approximation error $\mathcal E_W(h)$
from the error in discretizing the running reward integral.
For fixed dynamics and policy, the bound holds uniformly over rewards
with prescribed Lipschitz constants $L_r,L_g$.

\begin{rmk}
For a fixed policy and initial law, the assumptions on the dynamics involve
the discrete coefficients and their policy averages. Under the conditional
sampling rule \eqref{eq:conditional-sampling}, the noise laws enter these
assumptions only through their means and covariances. This suggests using
Gaussian noise can approximate the policy value well when the original noise
distributions are unknown. We simulate \eqref{eq:discrete-time-h} by taking
$\nu=\mathcal N(0,I_n)$ and $\nu^0=\mathcal N(0,I_l)$ in the same sampling
rule. The two models then have the same averaged coefficients and hence the
same limiting value $J^\pi$ for the given rewards.
Let $J_{\delta,\mathrm G}^\pi$ and $\mathcal E_W^{\mathrm G}(\delta)$ denote
the value of the Gaussian recursion and its Wasserstein approximation error relative to the
same limiting law. For $h=T/N\leq1$ and $\delta=T/M\leq1$, applying
Theorem~\ref{cor:fixed-policy-values} to both recursions and using the
triangle inequality gives the nonasymptotic simulation error bound
\begin{equation}
|J_h^\pi-J_{\delta,\mathrm G}^\pi|
\leq (TL_r+L_g)\bigl(\mathcal E_W(h)+\mathcal E_W^{\mathrm G}(\delta)\bigr)
+C_TL_r\bigl(\sqrt h+\sqrt\delta\bigr).
\end{equation}
The right-hand side tends to zero as $h$ and $\delta$ tend to zero independently.
\end{rmk}

\begin{rmk}
Explicit rates for $\mathcal E_W(h)$ require stronger
regularity assumptions or more refined coupling arguments.
For random-walk approximations of Brownian motion, the KMT coupling
of \citet[Theorem~1]{KomlosMajorTusnady1976} gives an explicit
$O(\sqrt h\log(1/h))$ rate for the corresponding Wasserstein approximation error.
To keep the scope of this paper focused,
we leave these refinements for future research.
\end{rmk}

\begin{rmk}
The discrete sampling estimates of
\citet[Theorem~4.1 and Proposition~5.1]{JiaOuyangZhang2026Sampling}
and \citet[Proposition~3.3]{RenWeiYuZhou2026} rely on the
Brownian It\^o dynamics between sampling times. Their proofs use
It\^o's formula and the zero expectation of the resulting stochastic
integrals. For the general idiosyncratic and common noises considered
here, the discrete recursion \eqref{eq:discrete-time-h} and its linear
interpolation do not provide this Brownian It\^o representation,
so those arguments do not apply directly.
Instead, we derive \eqref{eq:fixed-policy-value-bounds} using couplings of path
laws and second-moment increment estimates.
\end{rmk}

The proof of Theorem~\ref{cor:fixed-policy-values} is given in
Subsection~\ref{sec:proof-fixed-policy-values}.

\subsection{Limiting dynamics in motivating examples}\label{sec:example-limits}
In this subsection, we employ the newly established convergence theory to examine the continuous-time limiting dynamics in those motivating examples in Section \ref{sec:examp}. Here, we consider the weak signal regime in Subsection \ref{sec:example-scaling} so that discrete-time dynamics has the time scaling required by \eqref{eq:discrete-time-h}.
For the examples involving $N$ interacting agents,
we consider their mean-field counterparts,
motivated by propagation of chaos and finite-population
approximation results for discrete-time systems
with common noise and mean-field interactions
through both states and actions
(see, e.g., \citealt{MottePham2022MFMDP, LauriereTalbi2026}). Specifically, we replace the empirical distributions
of state-action pairs by their corresponding
conditional laws given the common-noise history.

\paragraph{Mean-field reinforcement learning}
Consider the discrete-time mean-field MDP under a fixed
randomized feedback policy $\pi$.
For a time step $h=T/N$, let $S_k$ be the unscaled state and set
$\bar X_k^h=\sqrt h\,S_k$ with $\bar X_0^h=X_0$.
We evaluate the policy and the coefficients in \eqref{eq:mfrl-transition}
at the scaled state $x=\bar X_k^h$ and its conditional law $\mu=\bar\mu_k^h$.
Given action $a$, we take the mean increment of $S_k$ to be
$\sqrt h\,b(x,\mu,a)$ and leave the two noise terms in order one.
Multiplying the increment by $\sqrt h$ gives the transition function
\[
\begin{aligned}
    F_h(x,\mu,a,\varepsilon,\varepsilon^0)
    ={}&x+h b(x,\mu,a)
    +\sqrt{h}\,\sigma(x,\mu,a)\varepsilon +\sqrt{h}\,\sigma^0(x,\mu,a)\varepsilon^0.
\end{aligned}
\]
Taking $r$ to be the running reward rate, we set
$r_h(x,\mu,a)=h r(x,\mu,a)$.

Under Assumptions~\ref{ass:discrete}--\ref{ass:uniqueness-lipschitz},
Corollary~\ref{cor:full-convergence} establishes the joint
weak convergence of the discrete-time dynamics to the
exploratory conditional McKean--Vlasov SDE
\eqref{eq:limit-sde-relaxed}. Moreover, under Assumption~\ref{ass:policy-rewards},
Theorem~\ref{cor:fixed-policy-values} yields
\[
\begin{aligned}
    J_h^\pi
    &=
    \E\left[
    \sum_{k=0}^{N-1}
    r_h(\bar X_k^h,\bar\mu_k^h,a_{k+1}^h)
    +g(\bar X_N^h,\bar\mu_N^h)
    \right]\\
    &\longrightarrow
    \E\left[
    \int_0^T\int_U r(X_t,\mu_t,a)
    \pi(\dd a\mid X_t,\mu_t)\,\dd t
    +g(X_T,\mu_T)
    \right]
    =J^\pi,
\end{aligned}
\]
as $h\downarrow0$, where
$\mu_t=\law(X_t\mid\mathcal F_t^B)$.
This provides a discrete-time justification, with explicit policy sampling procedures, for the
exploratory formulation of continuous-time mean-field
reinforcement learning with common noise
\citep{RenWeiYuZhou2026,RenWeiYuZhou2026b}.

\paragraph{Public goods game}
We replace $U$ and $c$ by $\sqrt h\,U$ and $\sqrt h\,c$,
keeping the scale of the common payoff shock fixed. Take $\ell=\sqrt h$ and
$\epsilon_{k+1}=\eta\varepsilon_{k+1}^0$, where
$\E[\varepsilon_{k+1}^0]=0$ and $\E[(\varepsilon_{k+1}^0)^2]=1$.
The representative state is $\bar X_k^h=(C_k^i,D_k^i,\lambda^i)^\top\in\mathbb R^3$.
Let $p(x)$ denote the probability of contributing to the public good at state
$x=(x_1,x_2,x_3)$, where $x_3$ is the agent's type.
The randomized feedback policy on $\{C,D\}$ is given by
\begin{equation}
p(x)=\frac{\exp(x_1/x_3)}{\exp(x_1/x_3)+\exp(x_2/x_3)},\qquad
\pi(\dd a\mid x,\mu)=p(x)\delta_C(\dd a)+(1-p(x))\delta_D(\dd a).
\end{equation}
The population contribution rate is $G(\mu)=\int p(x)\,\mu(\dd x)$,
and the corresponding public benefit is $\sqrt h\,U(G(\mu))$.
Then the dynamics of $\bar X^h$ can be written as
\begin{equation}
\bar X_{k+1}^h = \bar X_k^h + h\,b(\bar X_k^h,\bar\mu_k^h,a_{k+1}^h)
+ \sqrt{h}\,\sigma^0(\bar X_k^h,\bar\mu_k^h,a_{k+1}^h)\varepsilon_{k+1}^0,
\end{equation}
where
\begin{equation}
b(x,\mu,a) = \begin{pmatrix}
 \one_{\{a=C\}}\bigl[U(G(\mu))-c\bigr] \\
 \one_{\{a=D\}}U(G(\mu)) \\
 0
\end{pmatrix},\qquad \sigma^0(x,\mu,a) = \eta \begin{pmatrix}
  \one_{\{a = C\}} \\
  \one_{\{a = D\}} \\
  0
\end{pmatrix}.
\end{equation}

Applying our results, as $h\to 0$, the limiting dynamics become the solution to the following McKean-Vlasov SDE:
\[ \dd X_t = \bar b(X_t,\mu_t)\dd t + \bar\sigma^0(X_t,\mu_t)\dd B_t + \gamma^0(X_t,\mu_t)\dd B_t^{\perp} , \]
where
\begin{equation}
\bar b(x,\mu) = \begin{pmatrix}
p(x)\bigl[U(G(\mu))-c\bigr] \\
(1-p(x))U(G(\mu)) \\
  0
\end{pmatrix},\ \bar\sigma^0(x,\mu) = \eta \begin{pmatrix}
p(x) \\
1-p(x) \\
0
\end{pmatrix},\ \gamma^0(x,\mu) = \eta \sqrt{p(x)(1-p(x))} \begin{pmatrix}
  1 \\
  -1\\
  0
\end{pmatrix}.
\end{equation}

\paragraph{Social learning of DeGroot agents}
The representative agent observes
$z_{k+1}^i=\sqrt h\,\theta+\eta\varepsilon_{k+1}+\eta^0\varepsilon_{k+1}^0$. We take $\ell=h$ and set $\bar X_k^h=Y_k^i/\sqrt h$.
Then the dynamics of $\bar X^h$ can be written as
\begin{equation}
\bar X_{k+1}^h = \bar X_k^h + h\,b(\bar X_k^h,\bar\mu_k^h,a_{k+1}^h)
+ \sqrt{h}\,\sigma(\bar X_k^h,\bar\mu_k^h,a_{k+1}^h)\varepsilon_{k+1}
+ \sqrt{h}\,\sigma^0(\bar X_k^h,\bar\mu_k^h,a_{k+1}^h)\varepsilon_{k+1}^0,
\end{equation}
where
\[ b(x,\mu,a) = a \left( G(\mu)-x \right) + (1-a) \left( \theta - x\right),\ \sigma(x,\mu,a) = (1-a)\eta,\ \sigma^0(x,\mu,a) = (1-a)\eta^0, \]
with $G(\mu) = \int x \mu(\dd x)$.

Applying our results, as $h\to 0$, the above dynamics become
\[ \dd X_t = \bar b(X_t,\mu_t)\dd t + \bar\sigma(X_t,\mu_t)\dd W_t + \gamma(X_t,\mu_t)\dd W_t^{\perp} + \bar\sigma^0(X_t,\mu_t)\dd B_t + \gamma^0(X_t,\mu_t)\dd B_t^{\perp}, \]
where
\begin{align*}
 &\bar b(x,\mu) = m \left( G(\mu)-x \right)  + (1-m) (\theta - x),\ \bar\sigma(x,\mu) = (1-m)\eta,\ \bar\sigma^0(x,\mu) =(1-m)\eta^0 \\ &\gamma(x,\mu) = \eta \sqrt{v},\  \gamma^0(x,\mu) = \eta^0 \sqrt{v} ,
\end{align*}
with $m = \int a \pi(\dd a)$ and $v = \int (a-m)^2\pi(\dd a)$ being the mean and variance of the weighting policy respectively.
Here $\pi(\dd a)$ denotes the distribution of the weight given the
normalized opinion $x$ and its conditional law $\mu$.

\paragraph{Algorithmic trading in financial markets}
We consider the regime indexed by $h$, under which the fundamental value evolves as $v^h_{k+1} = v^h_k + h \kappa (m_v - v_k^h) + \sqrt{h} \sigma_v \varepsilon^v_{k+1}$, and the individual private information is $z^{i,h}_{k+1} = z_k^{i,h} + h \kappa (m_v - v_k^{h}) + \sqrt{h} \sigma_{\epsilon}\varepsilon_{k+1}^i + \sqrt{h} \sigma_v \varepsilon^v_{k+1}$.
Here $v_k^h=\sqrt h\,v_k$, $z_k^{i,h}=\sqrt h\,z_k^i$, and
$\epsilon_{k+1}^i-\epsilon_k^i=\sigma_\epsilon\varepsilon_{k+1}^i$.
We note that the fundamental value $v_k^h = \int z_k^{i,h}\dd i$ {if this holds initially}.
For $q_k^i\sim\pi(\cdot\mid z_k^{i,h};\theta_k^i)$, we model the
net gain per unit from execution to settlement as
$R_{k+1}=\sqrt h\bigl(v_k^h-A_p\int q_k^i\,\dd i-B_p\bigr)-u_k$,
where $u_k=\eta\varepsilon^u_{k+1}$. At $h=1$, $R_{k+1}=v_k-p_k$ as in Subsection~\ref{sec:trading}.
The policy update uses profit $q_k^i R_{k+1}$ and learning rate $\ell=\sqrt h$.
The standardized noises are
$\varepsilon_{k+1}=\varepsilon^i_{k+1}$ and
$\varepsilon^0_{k+1}=(\varepsilon^v_{k+1},\varepsilon^u_{k+1})^\top$.
We denote the representative state as $\bar X^h_k = (z_k^{i,h},\theta_k^i)^\top \in \mathbb R^{L+1}$.
Thus, the dynamics of $\bar X^h$ can be written as
\begin{equation}
\bar X_{k+1}^h = \bar X_k^h + h\,b(\bar X_k^h,\bar\mu_k^h,a_{k+1}^h)
+ \sqrt{h}\,\sigma(\bar X_k^h,\bar\mu_k^h,a_{k+1}^h)\varepsilon_{k+1}
+ \sqrt{h}\,\sigma^0(\bar X_k^h,\bar\mu_k^h,a_{k+1}^h)\varepsilon_{k+1}^0,
\end{equation}
where
\[ b(x,\mu,a) = \begin{pmatrix}
\kappa (m_v - G_1(\mu)) \\
a G_2(\mu) \frac{\partial \log\pi(a|z,\theta)}{\partial \theta}\mid_{z=x_1,\theta = x_2}
\end{pmatrix},\ \sigma(x,\mu,a) = \begin{pmatrix}
\sigma_{\epsilon} \\
0
\end{pmatrix}, \]
and
\[ \sigma^0(x,\mu,a) = \begin{pmatrix}
 \sigma_v & 0 \\
 0 & -\eta a \frac{\partial \log\pi(a|z,\theta)}{\partial \theta}\mid_{z=x_1,\theta = x_2}
\end{pmatrix} ,\]
with $G_1(\mu) = \int z \mu(\dd z,\dd \theta)$, $G_2(\mu) = \int z \mu(\dd z,\dd \theta) - A_p \int a \pi(a|z,\theta)\dd a \mu(\dd z,\dd \theta) - B_p$.

Applying our results, as $h\to 0$, the above dynamics become
\[ \dd X_t = \bar b(X_t,\mu_t)\dd t + \bar\sigma(X_t,\mu_t)\dd W_t  + \bar\sigma^0(X_t,\mu_t)\dd B_t + \gamma^0(X_t,\mu_t)\dd B_t^{\perp}, \]
where
\[ \bar b(x,\mu) = \begin{pmatrix}
\kappa (m_v - G_1(\mu)) \\
G_2(\mu) \frac{\partial }{\partial \theta} m(z,\theta)\mid_{z=x_1,\theta = x_2}
\end{pmatrix},\ \bar\sigma(x,\mu) = \begin{pmatrix}
\sigma_{\epsilon} \\
0
\end{pmatrix},\
 \]
and
\[ \bar\sigma^0(x,\mu) = \begin{pmatrix}
 \sigma_v  & 0 \\
 0 & -\eta \frac{\partial }{\partial \theta} m(z,\theta)\mid_{z=x_1,\theta = x_2}
\end{pmatrix},\ \gamma^0(x,\mu) = \begin{pmatrix}
0 & 0 \\
0 & \eta \Sigma^0(x,\mu)^{1/2}
\end{pmatrix} , \]
with $m(z,\theta)=\int a\,\pi(a\mid z,\theta)\,\dd a$ and
\begin{align}
\Sigma^0(x,\mu)
&=\int a^2\,\nabla_\theta\log\pi(a\mid z,\theta)
  \bigl(\nabla_\theta\log\pi(a\mid z,\theta)\bigr)^\top
  \pi(a\mid z,\theta)\,\dd a\\*
&\quad-\nabla_\theta m(z,\theta)\bigl(\nabla_\theta m(z,\theta)\bigr)^\top,
\qquad x=(z,\theta).
\end{align}

\section{Proofs}\label{sec:proofs}

\subsection{Technical Lemmas}

\subsubsection{Tightness of the path coordinates}

Recall that $N_h=\floor{T/h}+1$. Throughout this section, we take
$0<h\leq1$, so that $N_hh\leq T+1$.
We write $C_T$ for a finite constant independent of $h$.

\begin{lemma}\label{lemma:uniform-moment-localization}
Under Assumption \ref{ass:discrete}, there exists some $C_T>0$ such that
\begin{equation}
\sup_{0<h\leq1}
\E\left[\max_{0\leq k\leq N_h}
\big(|\bar X_k^h|^2+|\bar Y_k^h|^2
+M_2(\bar\mu_k^h)^2\big)\right]\leq C_T.\label{eq:uniform-maximal-moment}
\end{equation}
\end{lemma}

\begin{proof}
Define
\begin{align}
G_k^h&:=1+|\bar X_k^h|^2+M_2(\bar\mu_k^h)^2,
\qquad 0\leq k\leq N_h,\nonumber\\
\bar b_k^h&:=\bar b(\bar X_k^h,\bar\mu_k^h),
\qquad 0\leq k<N_h.
\label{eq:grid-growth-and-drift}
\end{align}
The averaged drift $\bar b$ is defined in \eqref{eq:averaged-coefficients}.
For $0\leq k<N_h$, set
\begin{align}
\Delta\mathcal M_{k+1}^h
&:=h\Big(
b(\bar X_k^h,\bar\mu_k^h,a_{k+1}^h)-\bar b_k^h
\Big)\nonumber\\
&\quad+\sqrt h\,\sigma(\bar X_k^h,\bar\mu_k^h,a_{k+1}^h)\varepsilon_{k+1}
+\sqrt h\,\sigma^0(\bar X_k^h,\bar\mu_k^h,a_{k+1}^h)\varepsilon_{k+1}^0.
\end{align}
Jensen's inequality and the growth assumption on $b$ imply
\begin{equation}
|\bar b_k^h|^2\leq C G_k^h.
\label{eq:beta-bound}
\end{equation}
In view of the conditional sampling rule \eqref{eq:conditional-sampling} and the centered idiosyncratic and common noises in Assumption~\ref{ass:discrete}, it holds that
\begin{equation}
\E\big[\Delta\mathcal M_{k+1}^h\mid\mathcal H_k^h\big]=0.
\end{equation}
Moreover, using $h\leq1$, the covariance normalization, and the growth conditions, it follows that
\begin{align}
\E\left[
|\Delta\mathcal M_{k+1}^h|^2\mid\mathcal H_k^h
\right]
&\leq
3h^2\int_U
\left|b(\bar X_k^h,\bar\mu_k^h,a)-\bar b_k^h\right|^2
\pi(\dd a\mid\bar X_k^h,\bar\mu_k^h)\nonumber\\
&\quad +3h\int_U
\|\sigma(\bar X_k^h,\bar\mu_k^h,a)\|_{\mathrm{HS}}^2
\pi(\dd a\mid\bar X_k^h,\bar\mu_k^h)\nonumber\\
&\quad +3h{\int_U}\|\sigma^0(\bar X_k^h,\bar\mu_k^h,a)\|_{\mathrm{HS}}^2
{\pi(\dd a\mid\bar X_k^h,\bar\mu_k^h)}\nonumber\\
&\leq ChG_k^h.
\label{eq:martingale-increment-variance}
\end{align}
In particular, \eqref{eq:discrete-time-h} admits the predictable-drift decomposition
\begin{equation}
\bar X_{k+1}^h
=\bar X_k^h+h\bar b_k^h+\Delta\mathcal M_{k+1}^h.
\label{eq:discrete-semimartingale}
\end{equation}
Recall that $M_2(\bar\mu_k^h)^2=\E[|\bar X_k^h|^2\mid\mathcal F_k^0]$,
where $\mathcal F_k^0$ is the common-noise history through step $k$.
Thus $\E[M_2(\bar\mu_k^h)^2]=\E[|\bar X_k^h|^2]$.
This identity, the growth bounds, and the conditional sampling rule imply by induction
that each grid state and each martingale increment is square-integrable.
Set
\begin{equation}
\mathcal A_k^h:=\sum_{j=0}^{k-1}h\bar b_j^h,
\qquad
\mathcal M_k^h:=\sum_{j=0}^{k-1}\Delta\mathcal M_{j+1}^h.
\label{eq:grid-drift-martingale}
\end{equation}
Then $\bar X_k^h=X_0+\mathcal A_k^h+\mathcal M_k^h$, and
$(\mathcal M_k^h,\mathcal H_k^h)_{k\geq0}$ is a square-integrable martingale.
For $m\leq N_h$, thanks to Cauchy--Schwarz, \eqref{eq:beta-bound}, and
$mh\leq T+1$, it holds that
\begin{equation}
\E\left[\max_{0\leq k\leq m}|\mathcal A_k^h|^2\right]
\leq (mh)\sum_{j=0}^{m-1}h\,\E[|\bar b_j^h|^2]
\leq C_T\sum_{j=0}^{m-1}h\,\E[G_j^h].
\label{eq:drift-maximal-bound}
\end{equation}
Doob's $L^2$ inequality, orthogonality of martingale differences, and
\eqref{eq:martingale-increment-variance} yield
\begin{equation}
\E\left[\max_{0\leq k\leq m}|\mathcal M_k^h|^2\right]
\leq4\E[|\mathcal M_m^h|^2]
=4\sum_{j=0}^{m-1}
\E[|\Delta\mathcal M_{j+1}^h|^2]
\leq C\sum_{j=0}^{m-1}h\,\E[G_j^h].
\label{eq:martingale-maximal-bound}
\end{equation}
As $\E G_k^h=1+2\E|\bar X_k^h|^2$, the decomposition
\eqref{eq:discrete-semimartingale} and
\eqref{eq:drift-maximal-bound}--\eqref{eq:martingale-maximal-bound} yield
\begin{equation}
\E\left[\max_{0\leq j\leq m}|\bar X_j^h|^2\right]
\leq 3\E|X_0|^2+C_T\sum_{k=0}^{m-1}h\left(1+2\E\left[\max_{0\leq j\leq k}|\bar X_j^h|^2\right]\right).
\end{equation}
It then follows from the discrete Gronwall inequality that $\E[\max_{0\leq j\leq N_h}|\bar X_j^h|^2]\leq C_T$, uniformly in $h$.

For $\bar Y^h$, \eqref{eq:discrete-y-h} leads to
\begin{align}
\bar Y_m^h
&=X_0+\mathcal A_m^h
+\sum_{k=0}^{m-1}\Delta\mathcal M_{k+1}^{Y,h},\nonumber\\
\Delta\mathcal M_{k+1}^{Y,h}
&:=\Delta\mathcal M_{k+1}^h
-\sqrt h\,{\bar\sigma^0}(\bar X_k^h,\bar\mu_k^h)\varepsilon_{k+1}^0.
\end{align}
The coefficient of $\varepsilon_{k+1}^0$ in this increment is
$\sqrt h\,(\sigma^0(\bar X_k^h,\bar\mu_k^h,a_{k+1}^h)
-\bar\sigma^0(\bar X_k^h,\bar\mu_k^h))$.
Thanks to the growth bound and Jensen's inequality, its squared norm is bounded by $ChG_k^h$ uniformly over the sampled action.
The conditional sampling rule shows that these increments are conditionally
centered given $\mathcal H_k^h$ and satisfy the same conditional variance bound as
\eqref{eq:martingale-increment-variance}. By a similar argument,
$\E\max_{m\leq N_h}|\bar Y_m^h|^2\leq C_T$.
It remains to control the random conditional moments uniformly over the grid.
Let $S_h^X:=\max_{0\leq j\leq N_h}|\bar X_j^h|^2$.
As shown in Appendix~\ref{sec:interpolation}, the future common noises
are independent of the full history $\mathcal H_k^h$, so conditioning
on $\mathcal F_{N_h}^0$ gives
\begin{equation}
M_2(\bar\mu_k^h)^2
=\E[|\bar X_k^h|^2\mid\mathcal F_{N_h}^0]
\leq \E[S_h^X\mid\mathcal F_{N_h}^0],
\qquad 0\leq k\leq N_h.
\end{equation}
Consequently,
\begin{equation}
\max_{0\leq k\leq N_h}G_k^h\leq 1+S_h^X+\E[S_h^X\mid\mathcal F_{N_h}^0],
\qquad\p\text{-a.s.}
\label{eq:terminal-growth-bound}
\end{equation}
Noting $\E[\E[S_h^X\mid\mathcal F_{N_h}^0]]=\E[S_h^X]\leq C_T$ by the maximal estimate for
$\bar X^h$, we obtain
\begin{equation}
\sup_{0<h\leq1}\E\max_{0\leq k\leq N_h}G_k^h\leq C_T.
\label{eq:uniform-growth-bound}
\end{equation}
Combining this bound with the maximal estimate for $\bar Y^h$ proves
\eqref{eq:uniform-maximal-moment}.
\end{proof}

\begin{lemma}\label{lemma:maximal-grid-jump}
For $\mathrm{Z}^h\in\{X^h,Y^h\}$, let $\bar{\mathrm{Z}}^h$ denote
its grid process and set
\[
J_T^{\mathrm{Z},h}:=
\max_{0\leq k<N_h}
|\bar{\mathrm{Z}}_{k+1}^h-\bar{\mathrm{Z}}_k^h|.
\]
Then
\[
J_T^{\mathrm{Z},h}\xrightarrow{\p}0
\qquad\text{as }h\downarrow0.
\]
\end{lemma}

\begin{proof}
Set $\zeta_j:=1+|\varepsilon_j|^2+|\varepsilon_j^0|^2$ for $j\geq1$.
By \eqref{eq:discrete-time-h}, \eqref{eq:discrete-y-h}, and the growth
conditions, for $0\leq k<N_h$, it holds that
\begin{equation}
|\bar{\mathrm{Z}}_{k+1}^h-\bar{\mathrm{Z}}_k^h|^2\leq ChG_k^h\zeta_{k+1}.
\end{equation}
Fix $R,\eta>0$. On $\{\max_{k\leq N_h}G_k^h\leq R\}$, an increment
larger than $\eta$ requires $\zeta_{k+1}>\eta^2/(ChR)$.
Markov's inequality, \eqref{eq:uniform-growth-bound}, and the union
bound then yield
\begin{align}
\p(J_T^{\mathrm{Z},h}>\eta)
&\leq\frac{C_T}{R}
+N_h\p\left(\zeta_1>\frac{\eta^2}{ChR}\right)\nonumber\\
&\leq\frac{C_T}{R}
+\frac{C(T+1)R}{\eta^2}
\E\left[\zeta_1\one_{\{\zeta_1>\eta^2/(ChR)\}}\right].
\end{align}
The last expectation tends to zero as $h\downarrow0$ due to
$\E\zeta_1<\infty$. Sending first $h\downarrow0$ and then
$R\uparrow\infty$ completes the proof.
\end{proof}

\begin{prop}\label{prop:X-tightness}
Under Assumption~\ref{ass:discrete}, the joint laws of
$(X^h,Y^h,W^h,B^h)$ are tight on
$\C^d\times\C^d\times\C^n\times\C^l$, with the uniform topologies,
as $h\downarrow0$.
\end{prop}

\begin{proof}
Fix $\mathrm{Z}^h\in\{X^h,Y^h\}$ and write
$\Delta\mathcal M_{k+1}^{X,h}:=\Delta\mathcal M_{k+1}^h$.
Also write $\Delta\mathcal M_{k+1}^{\mathrm{Z},h}$ for the martingale
increments of the selected process.
We use $G_k^h$ and $\bar b_k^h$ evaluated along
$(\bar X^h,\bar\mu^h)$ and first work with the adapted càdlàg step interpolation
\begin{equation}
\widehat{\mathrm{Z}}_t^h:=\bar{\mathrm{Z}}_{\floor{t/h}}^h,
\qquad 0\leq t\leq T,
\end{equation}
and its filtration
\begin{equation}
\widehat{\mathcal H}_t^h:=\mathcal H_{\floor{t/h}}^h,
\qquad t\geq0,
\end{equation}
with the usual augmentation. We use the stopping-time tightness criterion
introduced by \citet{Aldous1978}, in the formulation of
\citet[Theorem VI.4.5, p.~356]{JacodShiryaev2003}.

Let $K_h\leq L_h\leq N_h$ be $(\mathcal H_k^h)$-stopping times
such that $h(L_h-K_h)\leq r$ for a deterministic $r>0$.
By \eqref{eq:discrete-semimartingale} and \eqref{eq:discrete-y-h},
\begin{equation}
\bar{\mathrm{Z}}_{L_h}^h-\bar{\mathrm{Z}}_{K_h}^h
=\sum_{j=K_h}^{L_h-1}h\bar b_j^h
+\sum_{j=K_h}^{L_h-1}\Delta\mathcal M_{j+1}^{\mathrm{Z},h}.
\end{equation}
By virtue of drift bound \eqref{eq:beta-bound} and
\eqref{eq:uniform-growth-bound}, it holds that
\begin{equation}
\E\left|\sum_{j=K_h}^{L_h-1}h\bar b_j^h\right|^2
\leq Cr^2\E\max_{j\leq N_h}G_j^h\leq C_Tr^2.
\end{equation}
As $\one_{\{K_h\leq j<L_h\}}$ is $\mathcal H_j^h$-measurable,
orthogonality of martingale differences and the conditional variance
bounds established in Lemma~\ref{lemma:uniform-moment-localization} yield
\begin{align}
\E\left|\sum_{j=K_h}^{L_h-1}\Delta\mathcal M_{j+1}^{\mathrm{Z},h}\right|^2
&=\sum_{j=0}^{N_h-1}\E\left[
\one_{\{K_h\leq j<L_h\}}
\E\big[|\Delta\mathcal M_{j+1}^{\mathrm{Z},h}|^2\mid\mathcal H_j^h\big]
\right]\nonumber\\
&\leq Cr\E\max_{j\leq N_h}G_j^h\leq C_Tr.
\end{align}
Consequently,
\begin{equation}
\E|\bar{\mathrm{Z}}_{L_h}^h-\bar{\mathrm{Z}}_{K_h}^h|^2\leq C_T(r^2+r).
\label{eq:stopping-time-increment}
\end{equation}

Let $\tau_h\leq\sigma_h\leq(\tau_h+\delta)\wedge T$ be
$(\widehat{\mathcal H}_t^h)$-stopping times and set
$K_h:=\floor{\tau_h/h}$ and $L_h:=\floor{\sigma_h/h}$.
The filtration is constant on each half-open grid interval, so these
are $(\mathcal H_k^h)$-stopping times. Indeed,
\begin{equation}
\{K_h\leq k\}=\{\tau_h<(k+1)h\}
=\bigcup_{\substack{u\in\mathbb Q_+\\u<(k+1)h}}
\{\tau_h\leq u\}\in\mathcal H_k^h,
\end{equation}
and the same argument applies to $L_h$.
Moreover, $h(L_h-K_h)\leq\delta+h$.
Since $\widehat{\mathrm{Z}}_{\tau_h}^h=\bar{\mathrm{Z}}_{K_h}^h$ and
$\widehat{\mathrm{Z}}_{\sigma_h}^h=\bar{\mathrm{Z}}_{L_h}^h$, Markov's inequality and
\eqref{eq:stopping-time-increment} imply
\begin{equation}
\sup_{\substack{\tau_h,\sigma_h\\
0\leq\tau_h\leq\sigma_h\leq(\tau_h+\delta)\wedge T}}
\p\left(|\widehat{\mathrm{Z}}_{\sigma_h}^h-\widehat{\mathrm{Z}}_{\tau_h}^h|>\eta\right)
\leq\frac{C_T\big((\delta+h)^2+\delta+h\big)}{\eta^2}.
\end{equation}
Taking first $\limsup_{h\downarrow0}$ and then $\delta\downarrow0$
verifies the Aldous condition. In addition,
\eqref{eq:uniform-maximal-moment} and Markov's inequality give
\begin{equation}
\lim_{K\uparrow\infty}\limsup_{h\downarrow0}
\p\left(\sup_{0\leq t\leq T}|\widehat{\mathrm{Z}}_t^h|>K\right)=0.
\end{equation}
This verifies condition VI.3.21(i) of \citet{JacodShiryaev2003}.
Theorem VI.4.5 of the same reference then ensures the tightness of
$\widehat{\mathrm{Z}}^h$ in $D([0,T];\mR^d)$ as $h\downarrow0$.

It remains to transfer this conclusion to the continuous interpolation.
Lemma \ref{lemma:maximal-grid-jump} implies that
\[
\sup_{0\leq t\leq T}|\Delta\widehat{\mathrm{Z}}_t^h|
\leq J_T^{\mathrm{Z},h}\xrightarrow{\p}0.
\]
As a result, the preceding tightness is $C$-tight, i.e., every weak limit is supported on
continuous paths; see \citet[Proposition VI.3.26, p.~351]{JacodShiryaev2003}.
Finally, thanks to the definitions of the step and linear interpolations, it holds that
\begin{equation}
\|\mathrm{Z}^h-\widehat{\mathrm{Z}}^h\|_{\infty,[0,T]}
\leq J_T^{\mathrm{Z},h}\xrightarrow{\p}0.
\end{equation}
It follows from \citet[Theorem 3.1, p.~27]{Billingsley1999} that the linear
interpolations have the same weak limit points as the step interpolations in
the Skorokhod $J_1$ topology. Because those
limit points are continuous and the $J_1$ topology restricted to continuous
paths agrees with the uniform topology, the laws of $\mathrm{Z}^h$ are tight in
$C([0,T];\mR^d)$ as $h\downarrow0$.

Finally, by the Donsker's invariance principle, $(W^h,B^h)$ converges weakly in
$\C^n\times\C^l$ to a pair of independent standard Brownian motions.
Their laws are thus tight, which, together with tightness of
$X^h$ and $Y^h$, leads to the conclusion.
\end{proof}

\begin{rmk}
\citet[Lemma~3.6]{CarmonaDelarueLacker2016CommonNoise} establish the relative
compactness of the joint laws associated with their time--space discretized
equilibria. Their approximation discretizes the common-noise information
used for conditioning and takes delayed interpolations of Brownian SDE
solutions. The proof first obtains tightness of the underlying It\^o states
using their Proposition~B.1. The continuous martingale parts have quadratic
variation given by time integrals of the diffusion covariance matrices,
which allows the Burkholder--Davis--Gundy inequality to control
stopping-time increments. Compactness then transfers to the interpolated
states through uniform approximation on compact sets of continuous paths.
Here we establish tightness directly from the discrete recursion
\eqref{eq:discrete-time-h}. The conditional sampling rule yields martingale
differences that include the centered fluctuation of the sampled drift.
The conditional variance bound \eqref{eq:martingale-increment-variance}
and the maximal growth bound \eqref{eq:uniform-growth-bound} give the
stopping-time estimate \eqref{eq:stopping-time-increment} for the adapted
step processes. Lemma~\ref{lemma:maximal-grid-jump} then uses the tails
of the idiosyncratic and common noises to eliminate grid jumps in the
limit and transfer tightness to the continuous linear interpolations.
\end{rmk}

\subsubsection{\texorpdfstring{Tightness of the $\hat{\bmu}$-marginal}{Tightness of the conditional-law marginal}}\label{sec:conditional-law-tightness}

We first strengthen the maximal moment bound to uniform integrability.
This provides the second-moment tail control needed for compactness in
the $2$-Wasserstein topology.

Write $\Xi^h:=(X^h,Y^h,W^h)$ and recall
from \eqref{eq:conditional-path-law-h} that
$\hat\bmu^h=\law(\Xi^h\mid\mathcal F_{N_h}^0)$.
We equip $\hat\Omega:=\C^d\times\C^d\times\C^n$ with the product norm
\begin{equation}
\|\xi\|_{\hat\Omega}^2
:=\|x\|_\infty^2+\|y\|_\infty^2+\|w\|_\infty^2,
\qquad \xi=(x,y,w)\in\hat\Omega.
\end{equation}
The processes $W^h$ and $B^h$ are the piecewise linear interpolations
of the scaled random walks
\begin{equation}
\bar W_k^h=\sqrt h\sum_{j=1}^k\varepsilon_j,
\qquad
\bar B_k^h=\sqrt h\sum_{j=1}^k\varepsilon_j^0.
\end{equation}

\begin{lemma}\label{lemma:uniform-integrability}
Under Assumption~\ref{ass:discrete}, the family
\begin{equation}
\left\{\max_{0\leq k\leq N_h}
\big(|\bar X_k^h|^2+|\bar Y_k^h|^2+|\bar W_k^h|^2\big):
0<h\leq1\right\}
\end{equation}
is uniformly integrable. In particular,
\begin{equation}
\lim_{R\uparrow\infty}\sup_{0<h\leq1}
\E\left[\|\Xi^h\|_{\hat\Omega}^2
\one_{\{\|\Xi^h\|_{\hat\Omega}>R\}}\right]=0.
\label{eq:uniform-path-second-tail}
\end{equation}
\end{lemma}

\begin{proof}
We first approximate the $X$ grid process under the maximal $L^2$ norm by
auxiliary processes with uniformly bounded fourth moments. Recall
$G_k^h$ and $\bar b_k^h$ in \eqref{eq:grid-growth-and-drift}, and
$\mathcal A^h$ and $\mathcal M^h$ in \eqref{eq:grid-drift-martingale}.
The additional superscript $L$ is used for their truncated counterparts.

For $L\geq1$, define the centered truncations of the idiosyncratic and
common noises by
\begin{align}
\varepsilon_j^L
&:=\varepsilon_j\one_{\{|\varepsilon_j|\leq L\}}
-\E[\varepsilon_1\one_{\{|\varepsilon_1|\leq L\}}],\nonumber\\
(\varepsilon_j^0)^L
&:=\varepsilon_j^0\one_{\{|\varepsilon_j^0|\leq L\}}
-\E[\varepsilon_1^0\one_{\{|\varepsilon_1^0|\leq L\}}].
\label{eq:centered-truncated-noises}
\end{align}
Their second moments satisfy
\begin{equation}
\E|\varepsilon_1^L|^2\leq\E|\varepsilon_1|^2=n,
\qquad
\E|(\varepsilon_1^0)^L|^2\leq\E|\varepsilon_1^0|^2=l,
\end{equation}
and
\begin{equation}
\delta_L:=\E|\varepsilon_1-\varepsilon_1^L|^2
+\E|\varepsilon_1^0-(\varepsilon_1^0)^L|^2
\longrightarrow0.
\label{eq:noise-truncation-error}
\end{equation}
Starting from $\bar X_0^{h,L}:=X_0\one_{\{|X_0|\leq L\}}$, define recursively
\begin{align}
G_k^{h,L}
&:=1+|\bar X_k^{h,L}|^2
+\E[|\bar X_k^{h,L}|^2\mid\mathcal F_k^0],\nonumber\\
\bar b_k^{h,L}
&:=\sqrt{\frac{G_k^{h,L}}{G_k^h}}\,\bar b_k^h,\nonumber\\
\Delta\mathcal M_{k+1}^{h,L}
&:=\sqrt{\frac{G_k^{h,L}}{G_k^h}}\Big[
h\big(b(\bar X_k^h,\bar\mu_k^h,a_{k+1}^h)-\bar b_k^h\big)\nonumber\\
&\qquad+\sqrt h\,\sigma(\bar X_k^h,\bar\mu_k^h,a_{k+1}^h)\varepsilon_{k+1}^L
+\sqrt h\,\sigma^0(\bar X_k^h,\bar\mu_k^h{,a_{k+1}^h})(\varepsilon_{k+1}^0)^L\Big],\nonumber\\
\bar X_{k+1}^{h,L}
&:=\bar X_k^{h,L}+h\bar b_k^{h,L}+\Delta\mathcal M_{k+1}^{h,L}.
\label{eq:auxiliary-truncated-process}
\end{align}
In \eqref{eq:auxiliary-truncated-process}, the coefficients
$b,\sigma,\sigma^0$ and the policy are evaluated along the original pair
$(\bar X^h,\bar\mu^h)$, and the conditional second moment of
$\bar X_k^{h,L}$ is taken relative to $\mathcal F_k^0$.
For every $a\in U$ and $0\leq k<N_h$, the growth conditions give
\begin{equation}
\frac{|b(\bar X_k^h,\bar\mu_k^h,a)|^2
+\|\sigma(\bar X_k^h,\bar\mu_k^h,a)\|_{\mathrm{HS}}^2
+\|\sigma^0(\bar X_k^h,\bar\mu_k^h{,a})\|_{\mathrm{HS}}^2}{G_k^h}
\leq C,
\end{equation}
where $C$ is independent of $h,L,k$, and $a$.
As in \eqref{eq:grid-drift-martingale}, set
\begin{equation}
\mathcal A_m^{h,L}:=\sum_{k=0}^{m-1}h\bar b_k^{h,L},
\qquad
\mathcal M_m^{h,L}:=\sum_{k=0}^{m-1}\Delta\mathcal M_{k+1}^{h,L}.
\end{equation}
Then $\bar X_m^{h,L}=\bar X_0^{h,L}+\mathcal A_m^{h,L}+\mathcal M_m^{h,L}$.
For each fixed $h$ and $L$, we first verify that $\bar X_k^{h,L}$ is
$\mathcal H_k^h$-measurable and $\E|\bar X_k^{h,L}|^4<\infty$ for
$0\leq k\leq N_h$. It holds by conditional Jensen's inequality that
\begin{align}
\E[(G_k^{h,L})^2]
&\leq 3\left(1+\E|\bar X_k^{h,L}|^4
+\E\left[\big(\E[|\bar X_k^{h,L}|^2\mid\mathcal F_k^0]\big)^2\right]\right)\nonumber\\
&\leq 3+6\E|\bar X_k^{h,L}|^4.
\label{eq:auxiliary-conditional-fourth}
\end{align}
By virtue of $|\varepsilon_{k+1}^L|\vee|(\varepsilon_{k+1}^0)^L|\leq2L$ and
$h\leq1$, it follows from \eqref{eq:auxiliary-truncated-process} that
\begin{equation}
\E|\bar X_{k+1}^{h,L}|^4
\leq8\E|\bar X_k^{h,L}|^4+C_Lh^2\E[(G_k^{h,L})^2]
\leq C_L\big(1+\E|\bar X_k^{h,L}|^4\big).
\end{equation}
Starting from $|\bar X_0^{h,L}|\leq L$, the desired
integrability holds by induction. Measurability then follows from the same recursion
and $\mathcal F_k^0\subseteq\mathcal H_k^h$.
The conditional sampling rule \eqref{eq:conditional-sampling} implies $\E[\Delta\mathcal M_{k+1}^{h,L}\mid\mathcal H_k^h]=0$, so $\mathcal M^{h,L}$ is a square-integrable
$(\mathcal H_k^h)$-martingale.

Next, we prove a maximal fourth-moment bound
uniform in $h$. Let us estimate the approximation error. The reverse triangle inequalities for Euclidean and conditional $L^2$
norms yield
\begin{align}
\big|\sqrt{G_k^h}-\sqrt{G_k^{h,L}}\big|^2
&\leq |\bar X_k^h-\bar X_k^{h,L}|^2
+\left|M_2(\bar\mu_k^h)
-\big(\E[|\bar X_k^{h,L}|^2\mid\mathcal F_k^0]\big)^{1/2}\right|^2\nonumber\\
&\leq |\bar X_k^h-\bar X_k^{h,L}|^2
+\E[|\bar X_k^h-\bar X_k^{h,L}|^2\mid\mathcal F_k^0].
\label{eq:conditional-scale-difference}
\end{align}
Subtracting \eqref{eq:auxiliary-truncated-process} from
\eqref{eq:discrete-semimartingale}, we obtain
\begin{equation}
\bar X_{k+1}^h-\bar X_{k+1}^{h,L}=\bar X_k^h-\bar X_k^{h,L}
+h(\bar b_k^h-\bar b_k^{h,L})
+\Delta\mathcal M_{k+1}^h-\Delta\mathcal M_{k+1}^{h,L}.
\end{equation}
Thanks to \eqref{eq:beta-bound}, we get
\begin{equation}
|\bar b_k^h-\bar b_k^{h,L}|^2
\leq C\big|\sqrt{G_k^h}-\sqrt{G_k^{h,L}}\big|^2.
\end{equation}
By \eqref{eq:conditional-sampling},
\eqref{eq:centered-truncated-noises}--\eqref{eq:noise-truncation-error},
and the growth conditions in Assumption~\ref{ass:discrete}, it holds that
\begin{align}
\E\big[|\Delta\mathcal M_{k+1}^h-\Delta\mathcal M_{k+1}^{h,L}|^2
\mid\mathcal H_k^h\big]
&\leq Ch^2\big|\sqrt{G_k^h}-\sqrt{G_k^{h,L}}\big|^2\nonumber\\
&\quad +Ch\big|\sqrt{G_k^h}-\sqrt{G_k^{h,L}}\big|^2
\left(\E|\varepsilon_1^L|^2+\E|(\varepsilon_1^0)^L|^2\right)
+Ch\delta_LG_k^h\nonumber\\
&\leq Ch\left(
\big|\sqrt{G_k^h}-\sqrt{G_k^{h,L}}\big|^2+\delta_L G_k^h\right),
\label{eq:truncation-difference-variance}
\end{align}
where $C$ is independent of $h$ and $L$.
Applying Cauchy--Schwarz to $\mathcal A^h-\mathcal A^{h,L}$ and Doob's
inequality to $\mathcal M^h-\mathcal M^{h,L}$, as in
\eqref{eq:drift-maximal-bound}--\eqref{eq:martingale-maximal-bound}, gives
\begin{equation}
\E\max_{0\leq j\leq m}|\bar X_j^h-\bar X_j^{h,L}|^2
\leq C_T\big(\E|\bar X_0^h-\bar X_0^{h,L}|^2+\delta_L\big)
+C_T\sum_{k=0}^{m-1}h\,\E\max_{0\leq j\leq k}|\bar X_j^h-\bar X_j^{h,L}|^2.
\end{equation}
Here we used \eqref{eq:conditional-scale-difference},
\eqref{eq:truncation-difference-variance}, and the bound
$\sup_{0<h\leq1}\max_{k<N_h}\E G_k^h\leq C_T$ from
Lemma~\ref{lemma:uniform-moment-localization}.
Discrete Gronwall then implies
\begin{equation}
\sup_{0<h\leq1}\E\max_{0\leq k\leq N_h}|\bar X_k^h-\bar X_k^{h,L}|^2
\leq C_T\left(
\E[|X_0|^2\one_{\{|X_0|>L\}}]+\delta_L\right)
=:\eta_L\longrightarrow0.
\label{eq:uniform-truncation-approximation}
\end{equation}

Next, let us derive the bound of the maximal fourth moment of $\bar X^{h,L}$ for fixed $L$. In view of the growth conditions and boundedness of the truncated noises, we deduce that
\begin{equation}
|\bar b_k^{h,L}|^2\leq CG_k^{h,L},
\qquad
|\Delta\mathcal M_{k+1}^{h,L}|^2\leq C_LhG_k^{h,L}.
\end{equation}
The discrete Burkholder--Davis--Gundy inequality and H\"older's inequality
give, for $m\leq N_h$,
\begin{align}
\E\max_{0\leq j\leq m}|\mathcal M_j^{h,L}|^4
&\leq C\E\left(\sum_{k=0}^{m-1}|\Delta\mathcal M_{k+1}^{h,L}|^2\right)^2
\leq C_{T,L}\sum_{k=0}^{m-1}h\,\E[(G_k^{h,L})^2],\nonumber\\
\E\max_{0\leq j\leq m}|\mathcal A_j^{h,L}|^4
&\leq C_T\sum_{k=0}^{m-1}h\,\E[(G_k^{h,L})^2].
\end{align}
By virtue of $|\bar X_0^{h,L}|\leq L$, it follows from \eqref{eq:auxiliary-conditional-fourth} that
\begin{equation}
\E\max_{0\leq j\leq m}|\bar X_j^{h,L}|^4
\leq C_{T,L}
+C_{T,L}\sum_{k=0}^{m-1}h\,\E\max_{0\leq j\leq k}|\bar X_j^{h,L}|^4.
\end{equation}
Another application of discrete Gronwall leads to
\begin{equation}
\sup_{0<h\leq1}\E\max_{0\leq k\leq N_h}|\bar X_k^{h,L}|^4\leq C_{T,L}.
\label{eq:auxiliary-maximal-fourth}
\end{equation}

Recall $S_h^X=\max_{0\leq k\leq N_h}|\bar X_k^h|^2$ from the proof of
Lemma~\ref{lemma:uniform-moment-localization}. For any event $A$,
Cauchy--Schwarz inequality and
\eqref{eq:uniform-truncation-approximation}--\eqref{eq:auxiliary-maximal-fourth}
imply
\begin{equation}
\E[S_h^X\one_A]
\leq2\eta_L+2C_{T,L}^{1/2}\p(A)^{1/2}.
\end{equation}
First choosing $L$ large and then $\p(A)$ small induces the uniform absolute
continuity of these expectations. Together with
\eqref{eq:uniform-maximal-moment}, this proves uniform integrability
of $\{S_h^X:0<h\leq1\}$.

For $\bar Y^h$, set
\begin{equation}
\bar Y_m^{h,L}:=\bar X_m^{h,L}
-\sum_{k=0}^{m-1}\sqrt h\,\sqrt{\frac{G_k^{h,L}}{G_k^h}}\,
\bar\sigma^0(\bar X_k^h,\bar\mu_k^h)(\varepsilon_{k+1}^0)^L.
\end{equation}
This process has the same drift and scale $G^{h,L}$ as $\bar X^{h,L}$,
with $\sigma^0(\bar X_k^h,\bar\mu_k^h,a_{k+1}^h)
-\bar\sigma^0(\bar X_k^h,\bar\mu_k^h)$ multiplying the scaled, truncated common noise.
This difference satisfies the same uniform growth bound as $\sigma^0$, so the conditional variance estimate
\eqref{eq:truncation-difference-variance} applies to the corresponding martingale increments of $\bar Y^h-\bar Y^{h,L}$.
By a similar argument, using
\eqref{eq:conditional-scale-difference},
\eqref{eq:uniform-truncation-approximation}, and
\eqref{eq:auxiliary-maximal-fourth}, we arrive at
\begin{align}
\sup_{0<h\leq1}\E\max_{0\leq m\leq N_h}|\bar Y_m^h-\bar Y_m^{h,L}|^2
&\leq C_T\eta_L,\nonumber\\
\sup_{0<h\leq1}\E\max_{0\leq m\leq N_h}|\bar Y_m^{h,L}|^4
&\leq C_{T,L}.
\end{align}
Thus the same event estimate verifies uniform integrability of
$\{\max_{0\leq m\leq N_h}|\bar Y_m^h|^2:0<h\leq1\}$.

Finally, set $\bar W_m^{h,L}:=\sqrt h\sum_{j=1}^m\varepsilon_j^L$. By
Doob's inequality and the discrete Burkholder--Davis--Gundy inequality, it holds that
\begin{align}
\sup_{0<h\leq1}\E\max_{0\leq m\leq N_h}
|\bar W_m^h-\bar W_m^{h,L}|^2
&\leq4(T+1)\E|\varepsilon_1-\varepsilon_1^L|^2
\longrightarrow0,\nonumber\\
\sup_{0<h\leq1}\E\max_{0\leq m\leq N_h}|\bar W_m^{h,L}|^4
&\leq C_{T,L}.
\end{align}
The same argument ensures the uniform integrability of the maximal square
of $\bar W^h$. The sum of these three uniformly integrable families
dominates both the joint grid maximum and $\|\Xi^h\|_{\hat\Omega}^2$.
This proves the lemma and \eqref{eq:uniform-path-second-tail}.
\end{proof}

\begin{rmk}
For the random conditional-law coordinate,
\citet[Lemma~3.6]{CarmonaDelarueLacker2016CommonNoise} combine the
It\^o moment estimate of their Lemma~2.4 with Proposition~A.2, which uses
a moment of order $p'>p$ to obtain relative compactness in the $p$-Wasserstein
topology. Assumption~\ref{ass:discrete} assumes no such higher-order moment condition with $p'>2$. For example, with only square-integrable idiosyncratic and common noises,
bounded coefficients do not ensure fourth moments for the discrete noise
increments, whereas a Brownian integral
with bounded integrand has a fourth-moment bound through its quadratic
variation. In Lemma~\ref{lemma:uniform-integrability}, we truncate the
initial condition, center the truncated noises, and rescale the coefficients by $\sqrt{G_k^{h,L}/G_k^h}$. For each fixed truncation level, the auxiliary fourth-moment
bound \eqref{eq:auxiliary-maximal-fourth} and the uniform maximal $L^2$
approximation \eqref{eq:uniform-truncation-approximation} give uniform
integrability of the original squared path norms. Together with path
tightness, this provides the input for
Proposition~\ref{prop:mu-tightness}.
\end{rmk}

Let $W_{2,\hat\Omega}$ denote the $2$-Wasserstein distance on $\Pc_2(\hat\Omega)$
induced by $\|\cdot\|_{\hat\Omega}$.

\begin{prop}\label{prop:mu-tightness}
Under Assumption~\ref{ass:discrete}, the conditional path law
$\hat\bmu^h$ is a $\Pc_2(\hat\Omega)$-valued random variable, and its laws are tight on
$(\Pc_2(\hat\Omega),W_{2,\hat\Omega})$ as $h\downarrow0$.

Moreover, the joint laws of $(X^h,Y^h,W^h,B^h,\hat\bmu^h)$ are tight
on $\hat\Omega\times\C^l\times\Pc_2(\hat\Omega)$, with the uniform
topologies on the path coordinates and $W_{2,\hat\Omega}$ on the
measure coordinate.
\end{prop}

\begin{proof}
By \eqref{eq:conditional-path-law-h} and
Lemma~\ref{lemma:uniform-integrability},
\begin{equation}
\E\int_{\hat\Omega}\|\xi\|_{\hat\Omega}^2\hat\bmu^h(\dd\xi)
=\E\|\Xi^h\|_{\hat\Omega}^2\leq C_T.
\end{equation}
Thus $\hat\bmu^h\in\Pc_2(\hat\Omega)$ almost surely. We may define it arbitrarily
in $\Pc_2(\hat\Omega)$ on the exceptional null set. The Borel sigma-field of
$\Pc_2(\hat\Omega)$ under $W_{2,\hat\Omega}$ is the restriction of the weak Borel
sigma-field on $\Pc(\hat\Omega)$, so $\hat\bmu^h$ is measurable as a
$\Pc_2(\hat\Omega)$-valued random variable.

We prove tightness along an arbitrary sequence $h_i\downarrow0$ with
$h_i\leq1$. Set $Q_i:=\law(\hat\bmu^{h_i})$. Its barycenter is
\begin{equation}
\int_{\Pc_2(\hat\Omega)}q(\cdot)\,Q_i(\dd q)
=\law(\Xi^{h_i}),
\end{equation}
by \eqref{eq:conditional-path-law-h}.
Proposition~\ref{prop:X-tightness} gives tightness of these barycenters
on $\hat\Omega$, and Lemma~\ref{lemma:uniform-integrability} gives
uniformly vanishing second-moment tails. Hence the barycenters are
relatively compact in $(\Pc_2(\hat\Omega),W_{2,\hat\Omega})$.

The random second moments satisfy
\begin{equation}
M_{2,\hat\Omega}(\hat\bmu^{h_i})^2:=\int_{\hat\Omega}\|\xi\|_{\hat\Omega}^2
\hat\bmu^{h_i}(\dd\xi)
=\E[\|\Xi^{h_i}\|_{\hat\Omega}^2\mid\mathcal F_{N_{h_i}}^0].
\end{equation}
For $R>0$, splitting the conditional expectation at $R/2$ gives
\begin{equation}
\E\left[M_{2,\hat\Omega}(\hat\bmu^{h_i})^2\one_{\{M_{2,\hat\Omega}(\hat\bmu^{h_i})^2>R\}}\right]
\leq2\E\left[\|\Xi^{h_i}\|_{\hat\Omega}^2
\one_{\{\|\Xi^{h_i}\|_{\hat\Omega}^2>R/2\}}\right].
\end{equation}
Thus $(M_{2,\hat\Omega}(\hat\bmu^{h_i})^2)$ is uniformly integrable by
Lemma~\ref{lemma:uniform-integrability}.
Moreover, $W_{2,\hat\Omega}(q,\delta_0)^2
=\int\|\xi\|_{\hat\Omega}^2q(\dd\xi)$, where $0$ denotes the zero
path, so $Q_i\in\Pc_2(\Pc_2(\hat\Omega))$.
Applying \citet[Proposition~B.1]{Lacker2015ControlledMartingale}
with $E=\hat\Omega$ and $p=2$, we conclude that $(Q_i)$ is relatively
compact in $\Pc_2(\Pc_2(\hat\Omega))$, and hence tight on
$(\Pc_2(\hat\Omega),W_{2,\hat\Omega})$.
Since the sequence was arbitrary, this proves the claimed tightness
of the laws of $\hat\bmu^h$ as $h\downarrow0$.
Proposition~\ref{prop:X-tightness} then gives the claimed tightness
of the joint laws of $(X^h,Y^h,W^h,B^h,\hat\bmu^h)$.
\end{proof}

\subsubsection{Identifying the limit distribution}

In this subsection, we identify every joint weak limit from
Proposition~\ref{prop:mu-tightness} as a weak solution to
\eqref{eq:limit-sde-relaxed} in the sense of
Definition~\ref{def:weak-solution}. Together with tightness, this gives
the subsequential conclusion of Theorem~\ref{thm:main-convergence}.
Corollary~\ref{cor:full-convergence} then yields the convergence of the
entire family when the joint weak solution is unique.

Let us first record the conditional
sampling identities and the discrete generator estimates, and then
formulate the continuity and martingale properties needed at the limit.
We use the conditional-law
coordinate $\hat\mu_t$ introduced in Appendix~\ref{sec:canonical-formulation},
evaluated at $\hat\bmu^h$:
\begin{equation}
\hat\mu_t^h
=(\hat X_{\cdot\wedge t},\hat Y_{\cdot\wedge t},\hat W)_\#\hat\bmu^h.
\end{equation}
For martingale tests, define the stopped individual path
\begin{equation}
p_t\xi:=(x_{\cdot\wedge t},y_{\cdot\wedge t},w_{\cdot\wedge t}),
\qquad\xi=(x,y,w)\in\hat\Omega.
\end{equation}

The first lemma allows us to condition on the terminal common-noise $\sigma$-field $\mathcal F_{N_h}^0$
when testing the idiosyncratic dynamics, and to recover the adaptedness of the
conditional-law coordinate at grid times.

\begin{lemma}\label{lemma:grid-conditional-compatibility}
Under Assumption~\ref{ass:discrete}, set
$\mathcal K_k^h:=\mathcal H_k^h\vee\mathcal F_{N_h}^0$ for
$0\leq k\leq N_h$. For $0\leq k<N_h$,
\begin{equation}
\law(a_{k+1}^h,\varepsilon_{k+1}\mid\mathcal K_k^h)
(\dd a,\dd y)
=\pi(\dd a\mid\bar X_k^h,\bar\mu_k^h)\nu(\dd y),
\qquad\p\text{-a.s.}
\end{equation}
Moreover, for every grid time $t_k\leq T$,
\begin{equation}
\hat\mu_{t_k}^h
=\law\big(X_{\cdot\wedge t_k}^h,Y_{\cdot\wedge t_k}^h,W^h
\mid\mathcal F_k^0\big),
\qquad\p\text{-a.s.},
\end{equation}
and hence $\hat\mu_{t_k}^h$ is $\mathcal F_k^0$-measurable. Finally, it holds that
\begin{equation}
(\hat X_0,\hat W)_\#\hat\bmu^h
=\lambda\otimes\law(W^h),\qquad\p\text{-a.s.}
\end{equation}
\end{lemma}

\begin{proof}
Iterating \eqref{eq:conditional-sampling} and integrating over
action, we get that
\begin{equation}
\law\big((\varepsilon_j,\varepsilon_j^0)_{j=k+1}^{N_h}
\mid\mathcal H_k^h\big)
=\bigotimes_{j=k+1}^{N_h}(\nu\otimes\nu^0).
\label{eq:grid-future-noise-product-law}
\end{equation}
For a bounded Borel function $\Phi$ on $U\times\mR^n$, a bounded $\mathcal H_k^h$-measurable random variable $\chi$, and bounded Borel functions $g_j$ on $\mR^l$, conditioning first on $\mathcal H_{k+1}^h$ and then on $\mathcal H_k^h$ via \eqref{eq:grid-future-noise-product-law} and \eqref{eq:conditional-sampling} yields
\begin{align}
&\E\left[\chi\Phi(a_{k+1}^h,\varepsilon_{k+1})
\prod_{j=k+1}^{N_h}g_j(\varepsilon_j^0)\right]\nonumber\\
&\quad=\E\left[\chi\int_U\int_{\mR^n}\Phi(a,y)\nu(\dd y)\pi(\dd a\mid\bar X_k^h,\bar\mu_k^h)\right]
\prod_{j=k+1}^{N_h}\int g_j\,\dd\nu^0\nonumber\\
&\quad=\E\left[\chi\int_U\int_{\mR^n}\Phi(a,y)\nu(\dd y)\pi(\dd a\mid\bar X_k^h,\bar\mu_k^h)
\prod_{j=k+1}^{N_h}g_j(\varepsilon_j^0)\right].
\end{align}
In light of $\mathcal F_k^0\subseteq\mathcal H_k^h$, these product
multipliers generate $\mathcal K_k^h$. A monotone-class argument readily proves the first conditional-law identity.

For $t_k\leq T$, the stopped paths
$(X_{\cdot\wedge t_k}^h,Y_{\cdot\wedge t_k}^h)$ and the noise path
$W_{\cdot\wedge t_k}^h$ are $\mathcal H_k^h$-measurable. The remaining
part of $W^h$ is a deterministic function of its value at $t_k$ and
$(\varepsilon_j)_{j=k+1}^{N_h}$. By
\eqref{eq:grid-future-noise-product-law}, these
future idiosyncratic noises are independent of
$\mathcal H_k^h\vee\mathcal F_{N_h}^0$. Therefore, for any bounded
Borel function $F$ on $\hat\Omega$, the tower property and the independence of $(\varepsilon_j,\varepsilon_j^0)_{j=k+1}^{N_h}$ from $\mathcal H_k^h$ yield
\begin{align}
\E\big[F(X_{\cdot\wedge t_k}^h,Y_{\cdot\wedge t_k}^h,W^h)
\mid\mathcal F_{N_h}^0\big]
&=\E\Big[\E\big[F(X_{\cdot\wedge t_k}^h,Y_{\cdot\wedge t_k}^h,W^h)\mid\mathcal H_k^h\big]\,\Big|\,\mathcal F_{N_h}^0\Big]\nonumber\\
&=\E\Big[\E\big[F(X_{\cdot\wedge t_k}^h,Y_{\cdot\wedge t_k}^h,W^h)\mid\mathcal H_k^h\big]\,\Big|\,\mathcal F_k^0\Big]\nonumber\\
&=\E\big[F(X_{\cdot\wedge t_k}^h,Y_{\cdot\wedge t_k}^h,W^h)
\mid\mathcal F_k^0\big].
\end{align}
The middle equality uses independence of the future common noises from
$\mathcal H_k^h$. A countable determining class on $\hat\Omega$ yields
the conditional-law identity and its measurability assertion.
Finally, \eqref{eq:grid-future-noise-product-law} at $k=0$ shows that $X_0$, the full
idiosyncratic noise sequence, and the full common noise sequence are
independent. As $W^h$ is a function of the idiosyncratic noises, the last assertion holds.
\end{proof}

The next lemma combines the second-moment tail estimate in
Lemma~\ref{lemma:uniform-integrability} with the growth bound on the
coefficients. It provides the Lindeberg condition used in the generator
expansions.

\begin{lemma}\label{lemma:growth-ui-lindeberg}
With the notation $G_k^h=1+|\bar X_k^h|^2+M_2(\bar\mu_k^h)^2$, the families
\begin{equation}
\left\{\max_{0\leq k\leq N_h}G_k^h:0<h\leq1\right\},
\qquad
\left\{\sum_{k=0}^{N_h-1}hG_k^h:0<h\leq1\right\}
\end{equation}
are uniformly integrable. Moreover, denoting
$\bar V_k^h:=(\bar Y_k^h,\bar W_k^h,\bar X^h_k-\bar Y^h_k,\bar B^h_k)$
and $\Delta\bar V_{k+1}^h:=\bar V_{k+1}^h-\bar V_k^h$,
we have, for every $\eta>0$,
\begin{equation}\label{eq:lindeberg-condition}
\lim_{h\downarrow0}\sum_{k=0}^{N_h-1}
\E\left[
|\Delta\bar V_{k+1}^h|^2
\one_{\{|\Delta\bar V_{k+1}^h|>\eta\}}
\right]=0.
\end{equation}
\end{lemma}

\begin{proof}
Recall $S_h^X$ from the proof of
Lemma~\ref{lemma:uniform-moment-localization}.
By Lemma~\ref{lemma:uniform-integrability}, the family $(S_h^X)$ is
uniformly integrable. Choose an increasing convex function
$\Phi:[0,\infty)\to[0,\infty)$ with $\Phi(r)/r\to\infty$ and
$\sup_{0<h\leq1}\E\Phi(S_h^X)<\infty$. Conditional Jensen's inequality
gives
\begin{equation}
\sup_{0<h\leq1}\E\Phi\big(\E[S_h^X\mid\mathcal F_{N_h}^0]\big)
\leq\sup_{0<h\leq1}\E\Phi(S_h^X)<\infty.
\end{equation}
Thus $(\E[S_h^X\mid\mathcal F_{N_h}^0])$ is uniformly integrable. The bound
\eqref{eq:terminal-growth-bound} and
$\sum_{k<N_h}hG_k^h\leq(T+1)\max_{k\leq N_h}G_k^h$ prove both
uniform-integrability assertions.

Recall $\zeta_j=1+|\varepsilon_j|^2+|\varepsilon_j^0|^2$ from the proof
of Lemma~\ref{lemma:maximal-grid-jump}. The increments in
\eqref{eq:discrete-time-h} and \eqref{eq:discrete-y-h}, together with
the growth assumptions, give, for $h\leq1$,
\begin{equation}
|\Delta\bar V_{k+1}^h|^2\leq ChG_k^h\zeta_{k+1}.
\end{equation}
The variable $\zeta_{k+1}$ is independent of $\mathcal H_k^h$ and has
the same integrable law as $\zeta_1$. For $K\geq1$ and $\eta>0$, we
split according to $G_k^h>K$ and obtain
\begin{align}
\sum_{k<N_h}\E\left[
|\Delta\bar V_{k+1}^h|^2
\one_{\{|\Delta\bar V_{k+1}^h|>\eta\}}\right]
&\leq C\E[\zeta_1]\sum_{k<N_h}h\,
\E[G_k^h\one_{\{G_k^h>K\}}]\nonumber\\
&\quad +C(T+1)K\,
\E\left[\zeta_1\one_{\{\zeta_1>\eta^2/(ChK)\}}\right].
\end{align}
For fixed $K$, the last term tends to zero as $h\downarrow0$.
The first term is bounded uniformly in $h$ by
\begin{equation}
C_T\E\left[\max_{k\leq N_h}G_k^h\,
\one_{\{\max_{k\leq N_h}G_k^h>K\}}\right].
\end{equation}
Letting $K\uparrow\infty$ proves \eqref{eq:lindeberg-condition}.
\end{proof}

Recall from Definition~\ref{def:weak-solution} in
Appendix~\ref{sec:conditional-martingale-formulation} the covariance matrices
$\hat a$ for $(Y,W)$ at action $u$ and $a_0$ for $(Z,B)$, where $Z=X-Y$.
Suppressing $(x,\mu)$ in the diffusion coefficients, we have
\begin{align}
\hat a(x,\mu,u)
=
\begin{pmatrix}
\sigma(u)\sigma(u)^\trans
+(\sigma^0(u)-\bar\sigma^0)(\sigma^0(u)-\bar\sigma^0)^\trans
&\sigma(u)\\
\sigma(u)^\trans&I_n
\end{pmatrix},
a_0(x,\mu)
=\binom{{\bar\sigma^0}}{I_l}\binom{{\bar\sigma^0}}{I_l}^{\!\trans}.
\label{eq:martingale-covariances}
\end{align}

Lemma~\ref{lemma:discrete-generator-consistency} uses a second-order Taylor
expansion to compare the discrete and limiting generators. The policy
average of $\hat a$ and the matrix $a_0$ in \eqref{eq:martingale-covariances}
give the respective second-order terms. The resulting estimates isolate the
fluctuation due to the observed common innovation and are used to verify
the two martingale conditions in Definition~\ref{def:weak-solution}.

\begin{lemma}\label{lemma:discrete-generator-consistency}
Under Assumption~\ref{ass:discrete}, let
$\varphi\in C_c^\infty(\mR^d\times\mR^n)$ and
$f\in C_c^\infty(\mR^d\times\mR^l)$. Set
$\bar Z_k^h:=\bar X_k^h-\bar Y_k^h$ and let $\mathcal K^h$ be the
filtration in Lemma~\ref{lemma:grid-conditional-compatibility}.
For each $k$, suppress the arguments
$(\bar X_k^h,\bar\mu_k^h)$ in the coefficients and the policy, and set
\begin{equation}
H_k^{h,\varphi}
:=\frac12\int_U
  (\sigma^0(a)-\bar\sigma^0)^\trans
  D^2_{yy}\varphi(\bar Y_k^h,\bar W_k^h)
  (\sigma^0(a)-\bar\sigma^0)\,\pi(\dd a).
\end{equation}
Then $H_k^{h,\varphi}$ is $\mathcal H_k^h$-measurable and
$\|H_k^{h,\varphi}\|_{\mathrm{HS}}\leq C_\varphi G_k^h$.
For $0\leq k<N_h$, there exist
integrable remainders $e_{k+1}^{h,\varphi}$ and $e_{k+1}^{h,f}$ such that
\begin{align}
&\E\big[\varphi(\bar Y_{k+1}^h,\bar W_{k+1}^h)
-\varphi(\bar Y_k^h,\bar W_k^h)\mid\mathcal K_k^h\big]\nonumber\\
&\quad=h\bar b\cdot\nabla_y\varphi(\bar Y_k^h,\bar W_k^h)
+\frac h2\int_U\operatorname{Tr}\!\left[
\hat a(u)D^2\varphi(\bar Y_k^h,\bar W_k^h)\right]\pi(\dd u)\nonumber\\
&\qquad{+h\operatorname{Tr}\!\left[
H_k^{h,\varphi}\big(\varepsilon_{k+1}^0(\varepsilon_{k+1}^0)^\trans-I_l\big)
\right]}+e_{k+1}^{h,\varphi},\nonumber\\
&\E\big[f(\bar Z_{k+1}^h,\bar B_{k+1}^h)
-f(\bar Z_k^h,\bar B_k^h)\mid\mathcal H_k^h\big]\nonumber\\
&\quad=\frac h2\operatorname{Tr}
\big[a_0 D^2f(\bar Z_k^h,\bar B_k^h)\big]
+e_{k+1}^{h,f},
\end{align}
and
\begin{equation}
\lim_{h\downarrow0}\sum_{k=0}^{N_h-1}
\E\big[|e_{k+1}^{h,\varphi}|+|e_{k+1}^{h,f}|\big]=0.
\end{equation}
\end{lemma}

\begin{proof}
For $g\in\{\varphi,f\}$, Taylor's formula gives
\begin{align}
g(v+\delta)-g(v)
&=Dg(v)\cdot\delta+\frac12\delta^\trans D^2g(v)\delta+r_g(v,\delta),\nonumber\\
|r_g(v,\delta)|&\leq\frac12|\delta|^2\omega_g(|\delta|),
\end{align}
where $\omega_g$ is a bounded modulus of continuity of $D^2g$.
Take $\delta$ to be the grid increment from $k$ to $k+1$.
The linear and quadratic terms for $\varphi$ require the first two
moments of the increment of $(\bar Y^h,\bar W^h)$ given $\mathcal K_k^h$.
For $f$, we need the same moments for $(\bar Z^h,\bar B^h)$ given $\mathcal H_k^h$.

By Lemma~\ref{lemma:grid-conditional-compatibility}, given
$\mathcal K_k^h$, the next action and idiosyncratic innovation have law
$\pi\otimes\nu$, and $\varepsilon_{k+1}^0$ is known.
The policy average of $\sigma^0(a)-\bar\sigma^0$ is zero.
For the other coordinate pair, $\Delta\bar Z_{k+1}^h=\bar\sigma^0\Delta\bar B_{k+1}^h$
by \eqref{eq:discrete-y-h}. These identities give
\begin{align}
\E\big[(\Delta\bar Y_{k+1}^h,\Delta\bar W_{k+1}^h)
  \mid\mathcal K_k^h\big]
&=h\big(\bar b(\bar X_k^h,\bar\mu_k^h),0_n\big),\nonumber\\
{\E[\Delta\bar Y_{k+1}^h(\Delta\bar W_{k+1}^h)^\trans\mid\mathcal K_k^h]}
&{=h\bar\sigma(\bar X_k^h,\bar\mu_k^h),}\nonumber\\
{\E[\Delta\bar W_{k+1}^h(\Delta\bar W_{k+1}^h)^\trans\mid\mathcal K_k^h]}
&{=hI_n,}\nonumber\\
\E\big[(\Delta\bar Z_{k+1}^h,\Delta\bar B_{k+1}^h)
  \mid\mathcal H_k^h\big]&=0,\nonumber\\
\E\!\left[
  \binom{\Delta\bar Z_{k+1}^h}{\Delta\bar B_{k+1}^h}
  \binom{\Delta\bar Z_{k+1}^h}{\Delta\bar B_{k+1}^h}^{\!\trans}
  \,\middle|\,\mathcal H_k^h\right]
&=h a_0(\bar X_k^h,\bar\mu_k^h).
\label{eq:generator-increment-moments}
\end{align}
It remains to compute the $YY$ block. Given $\mathcal K_k^h$
and the action $a$, the increment $\Delta\bar Y_{k+1}^h$ has mean
$h b(a)+\sqrt h\,(\sigma^0(a)-\bar\sigma^0)\varepsilon_{k+1}^0$
and covariance $h\sigma(a)\sigma(a)^\trans$. Integrating its second
moment over $a$ gives
\begin{align}
\E[\Delta\bar Y_{k+1}^h(\Delta\bar Y_{k+1}^h)^\trans
             \mid\mathcal K_k^h]
&= h\int_U\sigma(a)\sigma(a)^\trans\,\pi(\dd a)\nonumber\\
&\quad+\int_U
  \big[h b(a)+\sqrt h\,(\sigma^0(a)-\bar\sigma^0)\varepsilon_{k+1}^0\big]
  \nonumber\\
&\qquad\quad\times
  \big[h b(a)+\sqrt h\,(\sigma^0(a)-\bar\sigma^0)\varepsilon_{k+1}^0\big]^\trans
  \,\pi(\dd a).
\label{eq:generator-yy-moment}
\end{align}
In the product of the two common-noise terms in \eqref{eq:generator-yy-moment}, write
$\varepsilon_{k+1}^0(\varepsilon_{k+1}^0)^\trans
=I_l+(\varepsilon_{k+1}^0(\varepsilon_{k+1}^0)^\trans-I_l)$.
The identity matrix contributes
$h\int_U(\sigma^0(a)-\bar\sigma^0)(\sigma^0(a)-\bar\sigma^0)^\trans
\,\pi(\dd a)$ to the averaged covariance.
Contracting the centered matrix term with
$\tfrac12 D_{yy}^2\varphi(\bar Y_k^h,\bar W_k^h)$ gives the trace term
with $H_k^{h,\varphi}$ in the statement. This matrix is
$\mathcal H_k^h$-measurable by its definition. The growth bound on
$\sigma^0$, Jensen's inequality for $\bar\sigma^0$, and the bounded
Hessian together imply $\|H_k^{h,\varphi}\|_{\mathrm{HS}}\le C_\varphi G_k^h$.

Substituting \eqref{eq:generator-increment-moments}
and \eqref{eq:generator-yy-moment} into the Taylor expansions yields
the two conditional increment identities with remainders
\begin{align}
e_{k+1}^{h,\varphi}
&:=\frac{h^2}{2}\int_U
\hat b(a)^\trans D^2\varphi(\bar Y_k^h,\bar W_k^h)\hat b(a)\,\pi(\dd a)\nonumber\\
&\quad{+h^{3/2}\int_U b(a)^\trans D_{yy}^2\varphi(\bar Y_k^h,\bar W_k^h)
   (\sigma^0(a)-\bar\sigma^0)\varepsilon_{k+1}^0\,\pi(\dd a)}\nonumber\\
&\quad+\E\!\left[r_\varphi\big((\bar Y_k^h,\bar W_k^h),
   (\Delta\bar Y_{k+1}^h,\Delta\bar W_{k+1}^h)\big)
   \,\middle|\,\mathcal K_k^h\right],\nonumber\\
e_{k+1}^{h,f}
&:=\E\!\left[r_f\big((\bar Z_k^h,\bar B_k^h),
   (\Delta\bar Z_{k+1}^h,\Delta\bar B_{k+1}^h)\big)
   \,\middle|\,\mathcal H_k^h\right].
\label{eq:generator-error-definitions}
\end{align}
On each interval $[t_k,t_{k+1}]$, both coordinate increments in
\eqref{eq:generator-error-definitions} have norm at most
$|\Delta\bar V_{k+1}^h|$ from Lemma~\ref{lemma:growth-ui-lindeberg}.
Write $\omega:=\omega_\varphi+\omega_f$ and fix $\eta>0$.
Conditional Jensen's inequality and the Taylor and coefficient bounds give,
after splitting the sum according to whether $|\Delta\bar V_{k+1}^h|\leq\eta$ or $|\Delta\bar V_{k+1}^h|>\eta$,
\begin{align*}
&\sum_{k=0}^{N_h-1}\E\big[|e_{k+1}^{h,\varphi}|+|e_{k+1}^{h,f}|\big]
 \leq C_\varphi\sum_{k<N_h}\E\!\left[
   h^2G_k^h{+h^{3/2}G_k^h|\varepsilon_{k+1}^0|}\right]
   +\frac12\sum_{k<N_h}\E\!\left[|\Delta\bar V_{k+1}^h|^2\omega(|\Delta\bar V_{k+1}^h|)\right]\\
&\quad\leq C_\varphi\big(h{+\sqrt h\,\E|\varepsilon_1^0|}\big)
   \sum_{k<N_h}h\,\E[G_k^h]\\
&\qquad\quad
   +\frac{\omega(\eta)}{2}\,\E\!\sum_{\substack{0\leq k<N_h\\ |\Delta\bar V_{k+1}^h|\leq\eta}}|\Delta\bar V_{k+1}^h|^2
   +\frac{\|\omega\|_\infty}{2}\,\E\!\sum_{\substack{0\leq k<N_h\\ |\Delta\bar V_{k+1}^h|>\eta}}|\Delta\bar V_{k+1}^h|^2\\
&\quad\leq C_{T,\varphi}\big(h{+\sqrt h}\big)+C_T\omega(\eta)
   +\frac{\|\omega\|_\infty}{2}\sum_{k<N_h}
      \E\!\left[|\Delta\bar V_{k+1}^h|^2\one_{\{|\Delta\bar V_{k+1}^h|>\eta\}}\right].
\end{align*}
The second inequality comes from the independence of $\varepsilon_{k+1}^0$
from the $\mathcal H_k^h$-measurable variable $G_k^h$.
For the last inequality, \eqref{eq:uniform-growth-bound} and $hN_h\leq T+1$
give $\sum_{k<N_h}h\,\E[G_k^h]\leq C_T$, and the increment bound in the
proof of Lemma~\ref{lemma:growth-ui-lindeberg} gives
$\sum_{k<N_h}\E[|\Delta\bar V_{k+1}^h|^2]\leq C_T$.
For fixed $\eta>0$, the last sum over $\{|\Delta\bar V_{k+1}^h|>\eta\}$ tends to zero
as $h\downarrow0$ by \eqref{eq:lindeberg-condition}. Thus
\begin{equation*}
0\leq\limsup_{h\downarrow0}\sum_{k=0}^{N_h-1}
\E\big[|e_{k+1}^{h,\varphi}|+|e_{k+1}^{h,f}|\big]
\leq C_T\omega(\eta)\xrightarrow[\eta\downarrow0]{}0. \qedhere
\end{equation*}
\end{proof}

To pass the conditional martingale identities to the limit, we express
them as functions of a probability measure on path space. Recall the
state evaluation map $e_u^X$ from Subsection~\ref{sec:discrete-model} and the
process $\hat M^\varphi$ from Definition~\ref{def:weak-solution}.
By \eqref{eq:martingale-covariances} and \eqref{eq:residual-covariance-factor},
the $YY$ block of the policy-averaged covariance matrix of $(Y,W)$ is
\begin{equation}
\bar a:=\bar\sigma\bar\sigma^\trans+\gamma\gamma^\trans+\gamma^0(\gamma^0)^\trans.
\label{eq:averaged-y-covariance}
\end{equation}
For $\varphi\in C_b^2(\mR^d\times\mR^n)$, the policy average of
the generator $\hat\Lc$ in that definition is
\begin{align}
\hat\Lc^\pi\varphi(x,y,w,\mu)
&:=\int_U\hat\Lc\varphi(x,y,w,\mu,u)\,\pi(\dd u\mid x,\mu)\nonumber\\
&=\bar b(x,\mu)\cdot\nabla_y\varphi(y,w)
+\frac12\operatorname{Tr}\left[
\begin{pmatrix}
\bar a(x,\mu)&\bar\sigma(x,\mu)\\
\bar\sigma(x,\mu)^\trans&I_n
\end{pmatrix}D^2\varphi(y,w)\right].
\label{eq:averaged-limit-generators}
\end{align}
For a fixed $q\in\Pc_2(\hat\Omega)$, we write
$\mu_u(q)=(e_u^X)_\#q$ for the same marginal map evaluated at $q$.
In particular, $\mu_u(\hat\bmu)=\mu_u$ and
$\mu_u(\hat\bmu^h)=\mu_u^h$.
Making the path and conditional-law arguments of $\hat M^\varphi$
explicit gives
\begin{equation}
\hat M_t^{\varphi}(\xi;q)
=\varphi(y_t,w_t)-\varphi(y_0,w_0)
-\int_0^t\hat\Lc^\pi\varphi
(x_u,y_u,w_u,\mu_u(q))\,\dd u,
\qquad\xi=(x,y,w).
\label{eq:conditional-limit-martingale}
\end{equation}
With the notation $p_s\xi=(x_{\cdot\wedge s},y_{\cdot\wedge s},w_{\cdot\wedge s})$,
for $0\leq s<t\leq T$ and $\psi\in C_b(\hat\Omega)$, define
\begin{equation}
\mathcal R_{s,t}^{\varphi,\psi}(q)
:=\int_{\hat\Omega}\psi(p_s\xi)
\big[\hat M_t^{\varphi}(\xi;q)-\hat M_s^{\varphi}(\xi;q)\big]q(\dd\xi).
\label{eq:conditional-martingale-residual}
\end{equation}
Its grid approximation uses $s_h:=h\floor{s/h}$ and $t_h:=h\floor{t/h}$:
\begin{align}
\mathcal R_{s,t}^{h,\varphi,\psi}(q)
:={}&\int_{\hat\Omega}\psi(p_{s_h}\xi)
\Big[\varphi(y_{t_h},w_{t_h})-\varphi(y_{s_h},w_{s_h})\nonumber\\
&\qquad-\sum_{k=\floor{s/h}}^{\floor{t/h}-1}
h\hat\Lc^\pi\varphi(x_{t_k},y_{t_k},w_{t_k},\mu_{t_k}(q))
\Big]q(\dd\xi).
\label{eq:grid-conditional-martingale-residual}
\end{align}
The next lemma provides a key results regarding both continuous and discrete time martingale residual, which will be used when verifying the limit conditional martingale problem in Proposition \ref{prop:limit-conditional-martingale}.

\begin{lemma}\label{lemma:conditional-residual-continuity}
Under Assumptions~\ref{ass:discrete} and~\ref{ass:averaged-continuity},
fix $0\leq s<t\leq T$,
$\varphi\in C_c^\infty(\mR^d\times\mR^n)$, and
$\psi\in C_b(\hat\Omega)$. The map
$q\mapsto\mathcal R_{s,t}^{\varphi,\psi}(q)$ in
\eqref{eq:conditional-martingale-residual} is continuous on
$(\Pc_2(\hat\Omega),W_{2,\hat\Omega})$ and satisfies
\begin{equation}
|\mathcal R_{s,t}^{\varphi,\psi}(q)|
\leq C_{\varphi,\psi,T}
\left(1+\int_{\hat\Omega}\|\xi\|_{\hat\Omega}^2q(\dd\xi)\right).
\end{equation}
Moreover, whenever $h_j\downarrow0$ and
$W_{2,\hat\Omega}(q_j,q)\to0$,
\begin{equation}
\mathcal R_{s,t}^{h_j,\varphi,\psi}(q_j)
\longrightarrow\mathcal R_{s,t}^{\varphi,\psi}(q),
\end{equation}
where the grid residual is defined by
\eqref{eq:grid-conditional-martingale-residual}.
\end{lemma}

\begin{proof}
Denote the integrands in
\eqref{eq:conditional-martingale-residual} and
\eqref{eq:grid-conditional-martingale-residual} by $\Phi_{s,t}(q,\xi)$ and
$\Phi_{s,t}^h(q,\xi)$, respectively. The growth conditions give
\begin{equation}
|\hat\Lc^\pi\varphi(x,y,w,\mu)|
\leq C_\varphi(1+|x|^2+M_2(\mu)^2).
\end{equation}
Since $M_2(\mu_u(q))^2\leq\int\|\tilde\xi\|_{\hat\Omega}^2q(\dd\tilde\xi)$,
we obtain, uniformly for $0<h\leq1$,
\begin{equation}
|\Phi_{s,t}(q,\xi)|+|\Phi_{s,t}^h(q,\xi)|\leq C_{\varphi,\psi,T}\left(
1+\|\xi\|_{\hat\Omega}^2
+\int_{\hat\Omega}\|\tilde\xi\|_{\hat\Omega}^2q(\dd\tilde\xi)\right).
\label{eq:residual-integrand-growth}
\end{equation}
Integration proves the asserted growth bound.

Fix $h_j\downarrow0$, $q_j\to q$ in $W_{2,\hat\Omega}$, and
$\xi_j=(x_j,y_j,w_j)\to\xi=(x,y,w)$ uniformly.
By the definition of the pushforward marginal $\mu_u(q)=(e_u^X)_\#q$,
\begin{align}
\sup_{u\leq T}W_2(\mu_u(q_j),\mu_u(q))
&\leq W_{2,\hat\Omega}(q_j,q)\longrightarrow0,\nonumber\\
W_2(\mu_v(q),\mu_u(q))^2
&\leq\int_{\hat\Omega}|x_v-x_u|^2q(\dd\xi)
\longrightarrow0\quad\text{as }v\to u,
\end{align}
where the second limit follows by dominated convergence.
Thus the curves $u\mapsto(\xi_j(u),\mu_u(q_j))$ converge uniformly on $[0,T]$
to $u\mapsto(\xi(u),\mu_u(q))$, and the union of their ranges has compact closure.
Assumption~\ref{ass:averaged-continuity} gives continuity of $\bar a$ in
\eqref{eq:averaged-y-covariance}. Hence $\hat\Lc^\pi\varphi$ in
\eqref{eq:averaged-limit-generators} is uniformly continuous on this compact set, so
\begin{equation}
\hat\Lc^\pi\varphi(x_j(u),y_j(u),w_j(u),\mu_u(q_j)) \longrightarrow
\hat\Lc^\pi\varphi(x(u),y(u),w(u),\mu_u(q))
\end{equation}
uniformly in $u\in[0,T]$. The limiting integrand is continuous in $u$, which gives
\begin{equation}
\sum_{k=\floor{s/h_j}}^{\floor{t/h_j}-1}h_j
\hat\Lc^\pi\varphi(x_j(t_k),y_j(t_k),w_j(t_k),\mu_{t_k}(q_j))
\longrightarrow\int_s^t\hat\Lc^\pi\varphi(x(u),y(u),w(u),\mu_u(q))\,\dd u.
\end{equation}
Also, $p_{s_{h_j}}\xi_j\to p_s\xi$ uniformly, and the evaluations
at $s_{h_j},t_{h_j}$ converge to those at $s,t$.
Together with continuity of $\varphi$ and $\psi$, this proves
\begin{equation}
\Phi_{s,t}^{h_j}(q_j,\xi_j)\longrightarrow \Phi_{s,t}(q,\xi),
\qquad \Phi_{s,t}(q_j,\xi_j)\longrightarrow \Phi_{s,t}(q,\xi).
\end{equation}

Finally, choose a coupling $(\tilde\xi_j,\tilde\xi)$ with laws $(q_j,q)$ and
$\E\|\tilde\xi_j-\tilde\xi\|_{\hat\Omega}^2\to0$. The preceding sequential
convergence, applied along almost surely convergent subsequences,
gives both $\Phi_{s,t}^{h_j}(q_j,\tilde\xi_j)\to \Phi_{s,t}(q,\tilde\xi)$ and
$\Phi_{s,t}(q_j,\tilde\xi_j)\to \Phi_{s,t}(q,\tilde\xi)$ in probability.
The $L^2$ convergence makes $\{\|\tilde\xi_j\|_{\hat\Omega}^2\}$ uniformly
integrable and gives
$\E\|\tilde\xi_j\|_{\hat\Omega}^2\to\E\|\tilde\xi\|_{\hat\Omega}^2$.
Thus \eqref{eq:residual-integrand-growth} makes both families of
integrands uniformly integrable. Vitali's theorem yields
\begin{align}
\mathcal R_{s,t}^{h_j,\varphi,\psi}(q_j)
&=\E[\Phi_{s,t}^{h_j}(q_j,\tilde\xi_j)]
\longrightarrow\E[\Phi_{s,t}(q,\tilde\xi)]
=\mathcal R_{s,t}^{\varphi,\psi}(q),\nonumber\\
\mathcal R_{s,t}^{\varphi,\psi}(q_j)
&=\E[\Phi_{s,t}(q_j,\tilde\xi_j)]
\longrightarrow\E[\Phi_{s,t}(q,\tilde\xi)]
=\mathcal R_{s,t}^{\varphi,\psi}(q).
\end{align}
These complete the proof of the lemma.
\end{proof}

Using the joint-law notation $\bar\p$ from
Appendix~\ref{sec:canonical-formulation}, we now fix a subsequence $h_j\downarrow0$
such that
\begin{equation}
\law(X^{h_j},Y^{h_j},W^{h_j},B^{h_j},\hat\bmu^{h_j})
\Rightarrow\bar\p
\label{eq:identification-subsequence}
\end{equation}
on $\hat\Omega\times\C^l\times\Pc_2(\hat\Omega)$, with the topology
specified in Proposition~\ref{prop:mu-tightness}. The next proposition
identifies the initial distribution and establishes the consistency condition in Definition~\ref{def:weak-solution}.

\begin{prop}\label{prop:limit-conditional-consistency}
Under Assumption~\ref{ass:discrete}, every limit $\bar\p$ in
\eqref{eq:identification-subsequence} satisfies
\begin{equation}
\bar\p\big((\hat X_0)_\#\hat\bmu=\lambda,
X_0=Y_0,W_0=0,B_0=0\big)=1
\end{equation}
and
\begin{equation}
\E^{\bar\p}\left[
\|X\|_\infty^2+\|Y\|_\infty^2+\|W\|_\infty^2+\|B\|_\infty^2
+\int_{\hat\Omega}\|\xi\|_{\hat\Omega}^2\hat\bmu(\dd\xi)
\right]<\infty.
\end{equation}
There exist versions of the conditional laws such that, outside one
$\bar\p$-null set, for every $t\in[0,T]$,
\begin{align}
\hat\mu_t
&=\law_{\bar\p}(X_{\cdot\wedge t},Y_{\cdot\wedge t},W
\mid\bar\g_T)
=\law_{\bar\p}(X_{\cdot\wedge t},Y_{\cdot\wedge t},W
\mid\bar\g_t),\nonumber\\
\mu_t
&=\law_{\bar\p}(X_t\mid\bar\g_T)
=\law_{\bar\p}(X_t\mid\bar\g_t).
\end{align}
Moreover,
\begin{equation}
(\hat X_0,\hat W)_\#\hat\bmu
=\lambda\otimes\mathsf W_n,\qquad\bar\p\text{-a.s.},
\end{equation}
where $\mathsf W_n$ is a Wiener measure on $\C^n$.
In particular, $(X_0,W)$ is independent of $\bar\g_T$ under $\bar\p$.
\end{prop}

\begin{proof}
Recall $\Xi^h$ from Section~\ref{sec:conditional-law-tightness} and set
$\Xi:=(X,Y,W)$. The initial identities hold for every $h$ by
Lemma~\ref{lemma:grid-conditional-compatibility} and the interpolation
definitions. They pass to $\bar\p$ because evaluation at time zero
and the corresponding pushforward maps are continuous.
Moreover, \eqref{eq:conditional-path-law-h} gives
\begin{equation}
\E\int_{\hat\Omega}\|\xi\|_{\hat\Omega}^2\hat\bmu^h(\dd\xi)
=\E\|\Xi^h\|_{\hat\Omega}^2.
\end{equation}
Portmanteau's theorem, Lemma~\ref{lemma:uniform-moment-localization},
and Doob's inequality therefore yield
\begin{equation}
\E^{\bar\p}\left[\|\Xi\|_{\hat\Omega}^2+\|B\|_\infty^2
+\int_{\hat\Omega}\|\xi\|_{\hat\Omega}^2\hat\bmu(\dd\xi)\right]
\leq\liminf_{j\to\infty}
\E\left[2\|\Xi^{h_j}\|_{\hat\Omega}^2+\|B^{h_j}\|_\infty^2\right]
\leq C_T.
\end{equation}

For $F\in C_b(\C^l\times\Pc_2(\hat\Omega))$ and
$g\in C_b(\hat\Omega)$, the conditional-law definition and
$\mathcal F_{N_h}^0$-measurability of $(B^h,\hat\bmu^h)$ give
\begin{equation}
\E\big[F(B^h,\hat\bmu^h)g(\Xi^h)\big]
=\E\big[F(B^h,\hat\bmu^h)\langle\hat\bmu^h,g\rangle\big].
\end{equation}
Both sides involve bounded continuous functions of the joint
coordinates, so \eqref{eq:identification-subsequence} implies
\begin{equation}
\E^{\bar\p}\big[F(B,\hat\bmu)g(\Xi)\big]
=\E^{\bar\p}\big[F(B,\hat\bmu)\langle\hat\bmu,g\rangle\big].
\end{equation}
A monotone-class argument extends this identity to bounded Borel
$F$ and $g$. Since $\bar\g_T=\sigma(B,\hat\bmu)$, it identifies
\begin{equation}
\hat\bmu=\law_{\bar\p}(\Xi\mid\bar\g_T),
\qquad\bar\p\text{-a.s.}
\label{eq:limit-full-conditional-law}
\end{equation}
A countable determining class identifies $\hat\bmu(\bar\omega)$ with
the $\Xi$-marginal of the fixed kernel
$\bar\p^{\bar\g_T}_{\bar\omega}$ outside one null set.
Pushing this marginal forward by
$\xi\mapsto(x_{\cdot\wedge t},y_{\cdot\wedge t},w)$ and
$\xi\mapsto x_t$ gives the two asserted $\bar\g_T$ identities
simultaneously for every $t$.
Since $\hat\mu_t$ is $\bar\g_t$-measurable, the tower property gives,
for every bounded Borel $g$,
\begin{equation}
\E^{\bar\p}\big[g(X_{\cdot\wedge t},Y_{\cdot\wedge t},W)
\mid\bar\g_t\big]
=\E^{\bar\p}\big[\langle\hat\mu_t,g\rangle
\mid\bar\g_t\big]
=\langle\hat\mu_t,g\rangle.
\end{equation}
Thus $\hat\mu_t$, and likewise its state marginal $\mu_t$, provide
the claimed $\bar\g_t$ versions for all $t$.

Finally, Lemma~\ref{lemma:grid-conditional-compatibility} and the
functional central limit theorem for the centered, unit-covariance
idiosyncratic noises give
\begin{equation}
(\hat X_0,\hat W)_\#\hat\bmu^{h_j}
=\lambda\otimes\law(W^{h_j}),\qquad\p\text{-a.s.},
\qquad\law(W^{h_j})\Rightarrow\mathsf W_n.
\end{equation}
The map $q\mapsto(\hat X_0,\hat W)_\#q$ is continuous into
$\Pc(\mR^d\times\C^n)$ with its weak topology. The continuous
mapping theorem and \eqref{eq:limit-full-conditional-law} therefore give
\begin{equation}
\law_{\bar\p}((X_0,W)\mid\bar\g_T)
=(\hat X_0,\hat W)_\#\hat\bmu
=\lambda\otimes\mathsf W_n,\qquad\bar\p\text{-a.s.}
\end{equation}
This proves the product-law and independence assertions.
\end{proof}

Set $Z=X-Y$ and recall $a_0$ from \eqref{eq:martingale-covariances}.
For $f\in C_b^2(\mR^d\times\mR^l)$, the process in the common-noise
martingale condition of Definition~\ref{def:weak-solution} is
\begin{equation}
M_t^f
=f(Z_t,B_t)-f(Z_0,B_0)
-\frac12\int_0^t\operatorname{Tr}\!\left[
a_0(X_u,\mu_u)D^2f(Z_u,B_u)\right]\,\dd u,
\qquad t\in[0,T].
\label{eq:common-limit-martingale}
\end{equation}

\begin{prop}\label{prop:limit-common-martingale}
Under Assumptions~\ref{ass:discrete} and~\ref{ass:averaged-continuity},
let $\bar\p$ satisfy \eqref{eq:identification-subsequence}.
For every $f\in C_b^2(\mR^d\times\mR^l)$, the process $M^f$ in
\eqref{eq:common-limit-martingale} is a $(\bar\p,\bar\mF)$-martingale.
\end{prop}

\begin{proof}
Fix $f\in C_c^\infty(\mR^d\times\mR^l)$ and $0\leq s<t\leq T$.
For every $u\leq s$, the conditional law $\hat\mu_u$ is a pushforward of $\hat\mu_s$,
so the raw canonical sigma-field satisfies $\bar\f_s=\sigma\big(p_s(X,Y,W),B_{\cdot\wedge s},\hat\mu_s\big)$.

For $\Psi\in C_b(\hat\Omega\times\C^l\times\Pc_2(\hat\Omega))$, set
\begin{align}
\Psi_s^h:=\Psi\big(p_{s_h}(X^h,Y^h,W^h),
B^h_{\cdot\wedge s_h},\hat\mu_{s_h}^h\big),\quad \text{and}\
\Psi_s:=\Psi\big(p_s(X,Y,W),B_{\cdot\wedge s},\hat\mu_s\big).
\end{align}
Lemma~\ref{lemma:grid-conditional-compatibility} implies that $\Psi_s^h$
is $\mathcal H_{\floor{s/h}}^h$-measurable. Define
\begin{equation}
M_{s,t}^{h,f}
:=f(\bar Z_{\floor{t/h}}^h,\bar B_{\floor{t/h}}^h)
-f(\bar Z_{\floor{s/h}}^h,\bar B_{\floor{s/h}}^h)
-\sum_{k=\floor{s/h}}^{\floor{t/h}-1}
\frac h2\operatorname{Tr}\big[
a_0(\bar X_k^h,\bar\mu_k^h)
D^2f(\bar Z_k^h,\bar B_k^h)\big].
\end{equation}
Summing the conditional identities in
Lemma~\ref{lemma:discrete-generator-consistency} gives
\begin{align}
\E[\Psi_s^hM_{s,t}^{h,f}]
&=\sum_{k=\floor{s/h}}^{\floor{t/h}-1}
\E[\Psi_s^h e_{k+1}^{h,f}],\nonumber\\
\big|\E[\Psi_s^hM_{s,t}^{h,f}]\big|
&\leq\|\Psi\|_\infty\sum_{k<N_h}\E|e_{k+1}^{h,f}|
\longrightarrow0.
\label{eq:common-grid-martingale-error}
\end{align}

Applying the same coupling and
Riemann-sum arguments as in the proof of
Lemma~\ref{lemma:conditional-residual-continuity} to the
conditional laws $\hat\mu_{s_{h_j}}^{h_j},\hat\mu_s$ and the continuous functions $a_0$ and $D^2f$,
we obtain
\begin{equation}
\Psi_s^{h_j}\longrightarrow \Psi_s,\qquad
M_{s,t}^{h_j,f}\longrightarrow M_t^f-M_s^f
\quad\text{almost surely}.
\end{equation}
The growth bound on $a_0$ also gives
\begin{equation}
|\Psi_s^hM_{s,t}^{h,f}|
\leq C_{f,\Psi,T}\left(1+\sum_{k<N_h}hG_k^h\right).
\end{equation}
Lemma~\ref{lemma:growth-ui-lindeberg} therefore makes these products
uniformly integrable. Vitali's theorem and
\eqref{eq:common-grid-martingale-error} imply
\begin{equation}
\E^{\bar\p}[\Psi_s(M_t^f-M_s^f)]
=\lim_{j\to\infty}\E[\Psi_s^{h_j}M_{s,t}^{h_j,f}]=0.
\end{equation}
The growth bound and Proposition~\ref{prop:limit-conditional-consistency}
ensure integrability of $M^f$. A monotone-class argument extends the
identity to every bounded $\bar\f_s$-measurable multiplier, proving
the martingale property, also for the completed filtration.

For $f\in C_b^2$, smooth cutoffs and mollification provide
$f_m\in C_c^\infty$ with
\begin{equation}
f_m\longrightarrow f\quad\text{in }C^2_{\mathrm{loc}},
\qquad\sup_m\|f_m\|_{C_b^2}<\infty.
\end{equation}
The growth bound on $a_0$ and the moment estimate in
Proposition~\ref{prop:limit-conditional-consistency} allow dominated
convergence, yielding
\begin{equation}
\E^{\bar\p}\left[\sup_{u\leq T}|M_u^{f_m}-M_u^f|\right]
\longrightarrow0.
\end{equation}
Passing to the limit in the martingale identities for $f_m$ proves
the assertion for $f$.
\end{proof}

Finally, we identify the idiosyncratic martingale problem under almost
every conditional path law.

\begin{prop}\label{prop:limit-conditional-martingale}
Under Assumptions~\ref{ass:discrete} and~\ref{ass:averaged-continuity},
let $\bar\p$ be a subsequential limit as in \eqref{eq:identification-subsequence}.
There exists a $\bar\p$-null set $N$ such that, for every $\bar\omega\notin N$
and every $\varphi\in C_b^2(\mR^d\times\mR^n)$, the process $\hat M^\varphi$
in \eqref{eq:conditional-limit-martingale} with $q=\hat\bmu(\bar\omega)$
is a $(q,\hat\mF)$-martingale.
\end{prop}

\begin{proof}
Fix $0\leq s<t\leq T$, $\varphi\in C_c^\infty(\mR^d\times\mR^n)$,
and $\psi\in C_b(\hat\Omega)$. We first show that the grid residual
$\mathcal R_{s,t}^{h,\varphi,\psi}(\hat\bmu^h)$ in
\eqref{eq:grid-conditional-martingale-residual} tends to zero in $L^1$.
Recall from Lemma~\ref{lemma:grid-conditional-compatibility} that
$\mathcal K_k^h=\mathcal H_k^h\vee\mathcal F_{N_h}^0$.
For $\floor{s/h}\leq k<\floor{t/h}$, $\psi(p_{s_h}\Xi^h)$ is $\mathcal K_k^h$-measurable and $\mathcal F_{N_h}^0\subseteq\mathcal K_k^h$. Also, $\bar\mu_k^h=\mu_{t_k}(\hat\bmu^h)$ is $\mathcal F_{N_h}^0$-measurable. Write $\Delta_j^0:=\varepsilon_j^0(\varepsilon_j^0)^\trans-I_l$. In view of Lemma~\ref{lemma:discrete-generator-consistency}, the tower property, and \eqref{eq:conditional-path-law-h}, summing over $\floor{s/h}\leq k<\floor{t/h}$ gives
\begin{equation}
\mathcal R_{s,t}^{h,\varphi,\psi}(\hat\bmu^h)
=\E\left[\psi(p_{s_h}\Xi^h)\sum_{k=\floor{s/h}}^{\floor{t/h}-1}
\Big(h\operatorname{Tr}\big[H_k^{h,\varphi}\Delta_{k+1}^0\big]+e_{k+1}^{h,\varphi}\Big)
\,\middle|\,\mathcal F_{N_h}^0\right].
\end{equation}
Under \eqref{eq:conditional-sampling}, $\Delta_{k+1}^0$ is independent of $\mathcal H_k^h$, has mean zero, and satisfies $\E\|\Delta_1^0\|_{\mathrm{HS}}<\infty$, while $H_k^{h,\varphi}$ is $\mathcal H_k^h$-measurable with $\|H_k^{h,\varphi}\|_{\mathrm{HS}}\leq C_\varphi G_k^h$. For $K,L\geq1$, set
\begin{equation}
H_k^{h,\varphi,K}:=H_k^{h,\varphi}\one_{\{G_k^h\leq K\}},\qquad
\Delta_j^{0,L}:=\Delta_j^0\one_{\{\|\Delta_j^0\|_{\mathrm{HS}}\leq L\}}
-\E\big[\Delta_j^0\one_{\{\|\Delta_j^0\|_{\mathrm{HS}}\leq L\}}\big].
\end{equation}
The truncated increments $h\operatorname{Tr}[H_k^{h,\varphi,K}\Delta_{k+1}^{0,L}]$ are orthogonal $(\mathcal H_k^h)$-martingale differences bounded by $2C_\varphi hKL$, so their sum over $\floor{s/h}\leq k<\floor{t/h}$ has $L^2$ norm at most $C_{T,\varphi}KL\sqrt h$. Factoring the expectations of the tail products by independence from $\mathcal H_k^h$ and using $\E\|\Delta_1^0-\Delta_1^{0,L}\|_{\mathrm{HS}}\leq 2\E[\|\Delta_1^0\|_{\mathrm{HS}}\one_{\{\|\Delta_1^0\|_{\mathrm{HS}}>L\}}]$, we obtain
\begin{align}
\E\left|\sum_{k=\floor{s/h}}^{\floor{t/h}-1}h\operatorname{Tr}\big[H_k^{h,\varphi}\Delta_{k+1}^0\big]\right|
&\leq C_{T,\varphi}\Big(
KL\sqrt h+\E\|\Delta_1^0\|_{\mathrm{HS}}\,
\E\big[\max_{k\leq N_h}G_k^h\,\one_{\{\max_{k\leq N_h}G_k^h>K\}}\big]\nonumber\\
&\qquad
+K\E\big[\|\Delta_1^0\|_{\mathrm{HS}}\one_{\{\|\Delta_1^0\|_{\mathrm{HS}}>L\}}\big]\Big),
\end{align}
which tends to zero as $h\downarrow0$, then $L\uparrow\infty$, and finally $K\uparrow\infty$ by Lemma~\ref{lemma:growth-ui-lindeberg}.
The $L^1$ contraction of conditional expectation and
Lemma~\ref{lemma:discrete-generator-consistency} now yield
\begin{equation}
\E\left|\mathcal R_{s,t}^{h,\varphi,\psi}(\hat\bmu^h)\right|
\leq\|\psi\|_\infty\left(
\E\left|\sum_{k=\floor{s/h}}^{\floor{t/h}-1}h\operatorname{Tr}\big[H_k^{h,\varphi}\Delta_{k+1}^0\big]\right|
+\sum_{k<N_h}\E|e_{k+1}^{h,\varphi}|\right)
\longrightarrow0.
\label{eq:conditional-grid-residual-bound}
\end{equation}

On a Skorokhod representation of the measure-coordinate convergence
in \eqref{eq:identification-subsequence}, we have
$\hat\bmu^{h_j}\to\hat\bmu$ almost surely in $W_{2,\hat\Omega}$.
Lemma~\ref{lemma:conditional-residual-continuity} yields
\begin{equation}
\mathcal R_{s,t}^{h_j,\varphi,\psi}(\hat\bmu^{h_j})
\longrightarrow\mathcal R_{s,t}^{\varphi,\psi}(\hat\bmu)
\quad\text{almost surely}.
\end{equation}
Fatou's lemma and \eqref{eq:conditional-grid-residual-bound} imply
\begin{equation}
\E^{\bar\p}\left|\mathcal R_{s,t}^{\varphi,\psi}(\hat\bmu)\right|
\leq\liminf_{j\to\infty}
\E\left|\mathcal R_{s,t}^{h_j,\varphi,\psi}(\hat\bmu^{h_j})\right|=0.
\label{eq:conditional-limit-residual-zero}
\end{equation}

Let $D=(\mathbb Q\cap[0,T])\cup\{0,T\}$, and choose a countable
$\mathcal D\subset C_c^\infty(\mR^{d+n})$ dense in $C_c^\infty$
under the uniform $C^2$ norm. Choose a countable multiplicative class
$\mathcal A\subset C_b(\hat\Omega)$ containing $1$ and generating
its Borel sigma-field. Then
$\sigma(\psi\circ p_s:\psi\in\mathcal A)=\hat\f_s$.
By countability and \eqref{eq:conditional-limit-residual-zero},
there exists a single $\bar\p$-null set $N$ outside which
\begin{equation}
\mathcal R_{s,t}^{\varphi,\psi}(\hat\bmu)=0,
\qquad s,t\in D,\ s<t,\quad
\varphi\in\mathcal D,\quad\psi\in\mathcal A.
\end{equation}

Fix $\bar\omega\notin N$ and set $q=\hat\bmu(\bar\omega)$.
The generator growth bound used in
Lemma~\ref{lemma:conditional-residual-continuity} gives, for
$\varphi\in C_b^2$,
\begin{equation}
\E^q\left[\sup_{u\leq T}|\hat M_u^\varphi|\right]
\leq C_T\|\varphi\|_{C_b^2}
\left(1+\int_{\hat\Omega}\|\xi\|_{\hat\Omega}^2q(\dd\xi)\right)
<\infty.
\label{eq:conditional-martingale-supremum-bound}
\end{equation}
The monotone-class theorem extends the residual identities to every
bounded $\hat\f_s$-measurable multiplier. The $C^2$ density of
$\mathcal D$ and \eqref{eq:conditional-martingale-supremum-bound}
then extend them to every $\varphi\in C_c^\infty$, still for $s,t\in D$.
For arbitrary $s<t$, choose $s_m,t_m\in D$ with $s_m\downarrow s$,
$t_m\to t$, and $s_m<t_m$. If $\chi$ is bounded and
$\hat\f_s$-measurable, it is also $\hat\f_{s_m}$-measurable.
By continuity of $\hat M^\varphi$ and dominated convergence theorem, it holds that
\begin{equation}
\E^q[\chi(\hat M_t^\varphi-\hat M_s^\varphi)]
=\lim_{m\to\infty}
\E^q[\chi(\hat M_{t_m}^\varphi-\hat M_{s_m}^\varphi)]=0.
\end{equation}

For $\varphi\in C_b^2$, take the local $C^2$ approximations
$\varphi_m\in C_c^\infty$ with uniformly bounded $C_b^2$ norms
used in the proof of Proposition~\ref{prop:limit-common-martingale}.
The generator growth bound permits the same dominated-convergence
argument under $q$, giving
\begin{equation}
\E^q\left[\sup_{u\leq T}
|\hat M_u^{\varphi_m}-\hat M_u^\varphi|\right]\longrightarrow0.
\end{equation}
Passing to the limit in the martingale identities proves the claim
for $\varphi$. All extensions are made under each fixed $q$ outside
$N$, so the exceptional set remains independent of $s,t,\varphi$.
\end{proof}

\subsection{Proof of Theorem~\ref{thm:conditional-sde-representation}}\label{sec:sde-representation}

\begin{proof}
Fix a weak solution $\bar\p\in R(\lambda,\pi)$ in the sense of
Definition~\ref{def:weak-solution}. All filtrations below are completed under the relevant measure.
We first enlarge the canonical filtration by the terminal common-noise
$\sigma$-field $\bar\g_T$. This will give both the martingale representation and
the independence in \eqref{eq:representation-independence}.
For a coefficient $f$, write $f_s=f(X_s,\mu_s)$.
These coefficient processes are predictable because $(X,\mu)$ is
continuous and adapted and the coefficients are Borel measurable.
Set $\mathbb H=(\mathcal H_t)_{t\in[0,T]}$, where
\begin{align}
\mathcal H_t
&:=\bar\f_t\vee\bar\g_T
=\sigma(X_s,Y_s,W_s:s\leq t)\vee\bar\g_T,\nonumber\\
N_t&:=Y_t-X_0-\int_0^t\bar b_s\,\dd s.
\end{align}
For $\varphi\in C_b^2(\mR^d\times\mR^n)$, let
$\mathcal M^\varphi$ be the process in item~4 of
Definition~\ref{def:weak-solution} with the hatted coordinates
replaced by $(X,Y,W)$.
Fix $s<t$, a bounded $\bar\g_T$-measurable random variable $\eta$,
and a bounded $\hat\f_s$-measurable function $\psi$ on $\hat\Omega$.
Item~2 at time $T$, followed by item~4, gives
\begin{equation}
\E^{\bar\p}\big[
\eta\,\psi(X,Y,W)(\mathcal M_t^\varphi-\mathcal M_s^\varphi)\big]
=\E^{\bar\p}\Big[
\eta\,\E^{\hat\bmu}\big[
\psi\,(\hat M_t^\varphi-\hat M_s^\varphi)\big]\Big]=0.
\end{equation}
In the inner expectation, the flow $\mu$ in $\hat M^\varphi$ is
fixed at the outer canonical point. The growth and moment bounds
ensure integrability. In view of
$\mathcal H_s=\sigma(X_u,Y_u,W_u:u\leq s)\vee\bar\g_T$,
a monotone-class argument over these products shows that
$\mathcal M^\varphi$ is an $\mathbb H$-martingale.

We then use the linear and quadratic test-function argument in
\citet[proof of Proposition~5.1, Step~4]{LackerShkolnikovZhang2023}.
More specifically, set $\tau_R:=\inf\{t\geq0:|(Y_t,W_t)|\geq R\}\wedge T$, apply the martingale identities of $\mathcal M^\varphi$ to smooth bounded cutoffs agreeing
with $y_i,w_j,y_i y_k,y_iw_j,w_jw_k$ on $\{|(y,w)|\leq R\}$,
and stop at $\tau_R$.
As $\tau_R\uparrow T$, testing with the coordinate functions $y_i$ and $w_j$ identifies $N,W$ as
continuous local $\mathbb H$-martingales starting at zero.
Recall from \eqref{eq:averaged-y-covariance} that the $YY$ block of the
policy-averaged covariance matrix of $(Y,W)$ is
$\bar a=\bar\sigma\bar\sigma^\trans+\gamma\gamma^\trans+\gamma^0(\gamma^0)^\trans$.
Testing with the quadratic functions $y_iy_k,y_iw_j,w_jw_k$ and applying integration by parts yield
\begin{equation}
\dd\langle N\rangle_t=\bar a_t\,\dd t,
\qquad
\dd\langle N,W\rangle_t=\bar\sigma_t\,\dd t,
\qquad
\dd\langle W\rangle_t=I_n\,\dd t.
\end{equation}
Thanks to the growth bounds and the moment requirement in
Definition~\ref{def:weak-solution}, it holds that
\begin{equation}
\E^{\bar\p}\int_0^T
\big(|\bar b_s|^2+\operatorname{Tr}\bar a_s
+\|{\bar\sigma_s^0}\|_{\mathrm{HS}}^2\big)\,\dd s<\infty.
\end{equation}
Hence $N,W$ are square-integrable martingales in $\mathbb H$ and hence in $\bar\mF$ by their adaptedness.

Item~3 of Definition~\ref{def:weak-solution} similarly shows that $B$
is a $\bar\mF$-Brownian motion and $Z=X-Y$ is a continuous local
martingale satisfying
\begin{equation}
\dd\langle Z\rangle_t
=\bar\sigma_t^0(\bar\sigma_t^0)^\trans\,\dd t,
\qquad
\dd\langle Z,B\rangle_t={\bar\sigma_t^0}\,\dd t.
\end{equation}
As a result, $Z-\int_0^\cdot{\bar\sigma_s^0}\,\dd B_s$ starts at zero and has
zero quadratic variation, which yields
\begin{equation}
X_t-Y_t=\int_0^t{\bar\sigma_s^0}\,\dd B_s.
\label{eq:representation-common-part}
\end{equation}
For a component $L$ of $N$ or $W$, the inclusion
$\sigma(B_t)\subset\mathcal H_s$ for $s\leq t$ gives
\begin{equation}
\E^{\bar\p}[L_tB_t^j\mid\bar\f_s]
=\E^{\bar\p}\big[
B_t^j\E^{\bar\p}[L_t\mid\mathcal H_s]
\mid\bar\f_s\big]
=L_sB_s^j.
\end{equation}
Square integrability justifies these products, and the product
formula yields $\langle N,B\rangle=\langle W,B\rangle=0$.
Set $N_t^\perp:=N_t-\int_0^t\bar\sigma_s\,\dd W_s$.
The bracket identities and the expression for $\bar a$ give
\begin{equation}
\dd\langle N^\perp\rangle_t
={\big(\gamma_t\gamma_t^\trans+\gamma_t^0(\gamma_t^0)^\trans\big)}\,\dd t,
\qquad
\langle N^\perp,W\rangle=0,
\qquad
\langle N^\perp,B\rangle=0.
\label{eq:representation-residual-brackets}
\end{equation}

Since the factors $\gamma$ and $\gamma^0$ in
\eqref{eq:residual-covariance-factor} have $m$ and $m_0$ columns respectively,
we extend the canonical space $\bar\Omega$ of Appendix~\ref{sec:canonical-formulation}
to $\tilde\Omega=\bar\Omega\times\C^{m+m_0}$ with measure
$\tilde\p=\bar\p\otimes{\mathsf W_{m+m_0}}$.
Let $\rho:\tilde\Omega\to\bar\Omega$ be the first-coordinate
projection and $\tilde V$ the independent Wiener coordinate.
Use tildes for the lifts through $\rho$, with
$\tilde\bmu:=\hat\bmu\circ\rho$. In particular,
$\tilde\mu_t=(e_t^X)_\#\tilde\bmu=\mu_t\circ\rho$ and
$\tilde N_t^\perp=N_t^\perp\circ\rho$.
Since $\rho_\#\tilde\p=\bar\p$, the joint-law identity
\eqref{eq:representation-joint-law} holds.
Let $\tilde\mF$ be the product filtration, $\tilde\mG$ the lift of
$\bar\mG$, and
$\tilde{\mathbb H}=(\tilde{\mathcal H}_t)_{t\in[0,T]}$, where
$\tilde{\mathcal H}_t:=\tilde\f_t\vee\tilde\g_T$.
Independence of $\tilde V$ preserves the martingale properties of
$(\tilde N^\perp,\tilde W)$ in $\tilde{\mathbb H}$ and of
$\tilde B$ in $\tilde\mF$, with the same brackets.
Also, $\tilde B$ is $\tilde\mG$-adapted.

Set ${\tilde\Gamma_s:=(\tilde\gamma_s\ \tilde\gamma_s^0)}\in\mR^{d\times(m+m_0)}$, so that $\dd\langle\tilde N^\perp\rangle_s=\tilde\Gamma_s\tilde\Gamma_s^\trans\,\dd s$,
and let
${\tilde\Gamma_s^\dagger}$ be its Moore--Penrose inverse.
Then $\tilde\Pi_s:={\tilde\Gamma_s^\dagger\tilde\Gamma_s}$ is the
orthogonal projection onto the range of ${\tilde\Gamma_s^\trans}$.
The Borel measurability of the pseudo-inverse map makes these matrix
processes predictable in both $\tilde\mF$ and $\tilde{\mathbb H}$.
Define
\begin{equation}
{\tilde U_t}
:=\int_0^t{\tilde\Gamma_s^\dagger}\,\dd\tilde N_s^\perp
+\int_0^t({I_{m+m_0}}-\tilde\Pi_s)\,\dd\tilde V_s.
\label{eq:representation-extra-brownian}
\end{equation}
The projection ${I_{m+m_0}}-\tilde\Pi_s$ is bounded, and
\begin{equation}
\E^{\tilde\p}\int_0^T\operatorname{Tr}\big[
{\tilde\Gamma_s^\dagger\tilde\Gamma_s\tilde\Gamma_s^\trans
(\tilde\Gamma_s^\dagger)^\trans}\big]\,\dd s
=\E^{\tilde\p}\int_0^T\operatorname{Tr}\tilde\Pi_s\,\dd s
\leq {(m+m_0)T}.
\end{equation}
Thus both integrals are well defined in the two filtrations.
The same $\tilde\mF$-predictable simple approximations, with their
common quadratic-variation norm, identify each stochastic integral
in the two filtrations.
It follows from the lifted identities in \eqref{eq:representation-residual-brackets}
and the independence of $\tilde V$ that
\begin{equation}
\dd\langle\tilde U\rangle_t
=\big(\tilde\Pi_t+I_{m+m_0}-\tilde\Pi_t\big)\,\dd t
=I_{m+m_0}\,\dd t,
\qquad \langle\tilde U,\tilde W\rangle=0.
\end{equation}
These brackets hold in both filtrations. In $\tilde\mF$ we also have
$\langle\tilde U,\tilde B\rangle=0$.
Write $\tilde W^\perp$ and $\tilde B^\perp$ for the first $m$ and
last $m_0$ coordinates of $\tilde U$, respectively.
L\'evy's characterization shows that $(\tilde W,\tilde W^\perp{,\tilde B^\perp})$
is a $\tilde{\mathbb H}$-Brownian motion and
$(\tilde W,\tilde W^\perp,{\tilde B^\perp,}\tilde B)$ is a
$\tilde\mF$-Brownian motion.
As ${\tilde\Gamma_s(I_{m+m_0}-\tilde\Pi_s)}=0$,
\eqref{eq:representation-extra-brownian} also yields
\begin{equation}
\tilde N_t^\perp-\int_0^t{\tilde\Gamma_s\,\dd\tilde U_s}
=\int_0^t(I_d-{\tilde\Gamma_s\tilde\Gamma_s^\dagger})
\,\dd\tilde N_s^\perp.
\end{equation}
This residual starts at zero and has zero quadratic variation in view that
$(I_d-{\tilde\Gamma_s\tilde\Gamma_s^\dagger}){\tilde\Gamma_s}=0$,
and hence vanishes.
Consequently,
\begin{equation}
\tilde N_t^\perp
=\int_0^t\tilde\gamma_s\,\dd\tilde W_s^\perp
 +\int_0^t\tilde\gamma_s^0\,\dd\tilde B_s^\perp.
\end{equation}
The definition of $\tilde N^\perp$ and the lifted identity
\eqref{eq:representation-common-part} then give the two SDEs in
\eqref{eq:brownian-representation}.

Finally, items~1 and~2 of Definition~\ref{def:weak-solution}, lifted
through $\rho$, lead to $\tilde X_0=\tilde Y_0$ and
\begin{equation}
\law_{\tilde\p}(\tilde X_0\mid\tilde\g_T)=\lambda,
\qquad
\law_{\tilde\p}(\tilde X_t\mid\tilde\g_T)=\tilde\mu_t.
\end{equation}
In view that $\tilde\mu_t$ is $\tilde\g_t$-measurable, the tower property
gives the remaining conditional-law identity in
\eqref{eq:brownian-representation}.
Moreover, $\sigma(\tilde X_0)\vee\tilde\g_T$ is contained in
$\tilde{\mathcal H}_0$. The complete paths of the
$\tilde{\mathbb H}$-Brownian motion $(\tilde W,\tilde W^\perp{,\tilde B^\perp})$
are consequently independent of this sigma-field.
Together with the initial conditional law, this gives
$\lambda\otimes\mathsf W_n\otimes\mathsf W_m\otimes\mathsf W_{m_0}$ as the
conditional law of $(\tilde X_0,\tilde W,\tilde W^\perp,\tilde B^\perp)$
given $\tilde\g_T$, as claimed in \eqref{eq:representation-independence}.
\end{proof}

\subsection{Proofs for Subsection~\ref{sec:main-dynamics-convergence}}\label{sec:proof-main-results}

\begin{proof}[Proof of Theorem~\ref{thm:main-convergence}]
The space
$\hat\Omega\times\C^l\times\Pc_2(\hat\Omega)$ is Polish.
Proposition~\ref{prop:mu-tightness} and Prokhorov's theorem therefore
give relative compactness of the joint laws. Fix any subsequential
limit $\bar\p$ as in \eqref{eq:identification-subsequence}.
Proposition~\ref{prop:limit-conditional-consistency} establishes
the moment requirement and items~1 and~2 of
Definition~\ref{def:weak-solution}, including a
single version of the conditional-law identity for all times.
Proposition~\ref{prop:limit-common-martingale} establishes item~3
with respect to the full canonical filtration $\bar\mF$.
Proposition~\ref{prop:limit-conditional-martingale} establishes
item~4 outside a single $\bar\p$-null set, for every test function
in $C_b^2$. Hence $\bar\p\in R(\lambda,\pi)$.
Applying this argument to any sequence $h_j\downarrow0$ proves
the theorem, including nonemptiness of $R(\lambda,\pi)$.
\end{proof}

\begin{proof}[Proof of Theorem~\ref{thm:joint-uniqueness}]
Fix a pair of Lipschitz factors $(\gamma,\gamma^0)$ from
Assumption~\ref{ass:uniqueness-lipschitz}, and use the same pair
in Theorem~\ref{thm:conditional-sde-representation} for every
$\bar\p\in R(\lambda,\pi)$.
The augmented state $(\tilde X,\tilde Y)$ starts from
$(\tilde X_0,\tilde X_0)$, with $\tilde X_0\sim\lambda$.
Evaluated at $(x,\mu)$, its drift, diffusion matrix for
$(\tilde W,\tilde W^\perp,\tilde B^\perp)$, and diffusion matrix for $\tilde B$ are, respectively,
\begin{equation}
\begin{pmatrix}{\bar b}\\{\bar b}\end{pmatrix},
\qquad
\begin{pmatrix}
{\bar\sigma}&{\gamma}&{\gamma^0}\\
{\bar\sigma}&{\gamma}&{\gamma^0}
\end{pmatrix},
\qquad
\begin{pmatrix}{\bar\sigma^0}\\0_{d\times l}\end{pmatrix}.
\end{equation}
The current first-coordinate marginal projection is $1$-Lipschitz
in $W_2$. Hence Assumption~\ref{ass:discrete} and
\eqref{eq:uniqueness-lipschitz} give the required growth and
Lipschitz bounds for these coefficients.
Theorem~\ref{thm:conditional-sde-representation} and
Definition~\ref{def:weak-solution} provide the Brownian, independence,
and moment conditions. Since $\pi$ is fixed, we take a singleton
control space. Applying
\citet[Theorem~A.3(i)]{DjetePossamaiTan2022DPP} at initial time zero
with $p=2$ therefore gives a unique strong solution for the given
initial state, Brownian motions, and common filtration.

By \eqref{eq:representation-independence}, the initial state and
the three Brownian motions $(\tilde W,\tilde W^\perp,\tilde B^\perp)$ are jointly independent of $\tilde\g_T$.
The common Brownian motion $\tilde B$ is $\tilde\mG$-adapted.
Part~(ii) of the same theorem gives continuous versions satisfying
\begin{align}
&\law_{\tilde\p}\bigl(
(\tilde X_{\cdot\wedge t},\tilde Y_{\cdot\wedge t},
\tilde W,\tilde W^\perp{,\tilde B^\perp})\mid\tilde\g_T\bigr)\nonumber\\
&\quad=\law_{\tilde\p}\bigl(
(\tilde X_{\cdot\wedge t},\tilde Y_{\cdot\wedge t},
\tilde W,\tilde W^\perp{,\tilde B^\perp})\mid\f_t^{\tilde B}\bigr),
\qquad 0\leq t\leq T,
\end{align}
where $\f_t^{\tilde B}$ is the completed natural filtration of
$\tilde B$. Projection, item~2 of
Definition~\ref{def:weak-solution}, and
\eqref{eq:representation-joint-law} yield
\eqref{eq:conditional-law-natural-common-noise}, simultaneously for
all $t$ by continuity. Thus we may use $(\f_t^{\tilde B})_{t\in[0,T]}$ as the
common filtration.

We now pass to the joint uniqueness in law. By \eqref{eq:representation-independence}, the driving tuple $(\tilde X_0,\tilde W,\tilde W^\perp,\tilde B^\perp,\tilde B)$ has the fixed product law $\lambda\otimes\mathsf W_n\otimes\mathsf W_m\otimes\mathsf W_{m_0}\otimes\mathsf W_l$, and the Brownian property ensures temporal compatibility of $(\tilde X,\tilde Y)$ with this tuple. In any jointly compatible coupling of two solutions sharing the same driving tuple, each solution's conditional law given $\tilde B$ is preserved, so the pathwise uniqueness just established applies with common filtration $(\f_t^{\tilde B})_{t\in[0,T]}$. Weak existence follows from Theorems~\ref{thm:main-convergence} and~\ref{thm:conditional-sde-representation}. The general Yamada--Watanabe theorem \citep[Theorem~1.5 and Lemma~2.10]{Kurtz2014WeakStrong} therefore gives uniqueness of $\law_{\tilde\p}(\tilde X,\tilde Y,\tilde X_0,\tilde W,\tilde W^\perp,\tilde B^\perp,\tilde B)$.
Projecting out $\tilde W^\perp$ {and $\tilde B^\perp$} and using
\eqref{eq:representation-joint-law}, we obtain
\begin{equation}
\law_{\bar\p_1}(X,Y,W,B)=\law_{\bar\p_2}(X,Y,W,B),
\qquad \bar\p_1,\bar\p_2\in R(\lambda,\pi).
\end{equation}
Finally, \eqref{eq:conditional-law-natural-common-noise} at $t=T$ gives
\begin{equation}
\hat\bmu=\law_{\bar\p_i}\bigl((X,Y,W)\mid B\bigr),
\qquad \bar\p_i\text{-a.s.},\quad i=1,2.
\end{equation}
The common law of $(X,Y,W,B)$ determines this kernel up to Wiener-null
sets. Hence $\bar\p_1=\bar\p_2$.
\end{proof}

\begin{proof}[Proof of Corollary~\ref{cor:full-convergence}]
Theorem~\ref{thm:main-convergence} implies that
$R(\lambda,\pi)$ is nonempty, while Theorem~\ref{thm:joint-uniqueness} shows
that it contains at most one probability measure. Consequently, it is a singleton.
If the full family failed to converge
to this element, there exists a sequence $h_j\downarrow0$ whose
joint laws stay outside some neighborhood of it. Nevertheless, relative compactness ensures a convergent subsequence, whose limit lies in
$R(\lambda,\pi)$ by Theorem~\ref{thm:main-convergence}, a contradiction.
\end{proof}

\subsection{Proof of Theorem~\ref{cor:fixed-policy-values}}\label{sec:proof-fixed-policy-values}

\begin{proof}
Fix $h=T/N\leq1$. The integrability of
the rewards comes from Assumption~\ref{ass:policy-rewards} and
Lemma~\ref{lemma:uniform-moment-localization}. The conditional sampling rule
\eqref{eq:conditional-sampling} thus yields
\begin{equation}
\E\big[r(\bar X_k^h,\bar\mu_k^h,a_{k+1}^h)
\mid\mathcal H_k^h\big]
=\bar r^\pi(\bar X_k^h,\bar\mu_k^h),
\qquad 0\leq k<N.
\end{equation}
For $(x,q)\in\C^d\times\Pc_2(\hat\Omega)$, recall
$\mu_t(q)=(e_t^X)_\#q$ and define
\begin{align}
F_h(x,q)
&:=h\sum_{k=0}^{N-1}\bar r^\pi(x_{kh},\mu_{kh}(q))
+g(x_T,\mu_T(q)),\nonumber\\
F(x,q)
&:=\int_0^T\bar r^\pi(x_t,\mu_t(q))\,\dd t
+g(x_T,\mu_T(q)).
\end{align}
Noting $X_{kh}^h=\bar X_k^h$ and
$\mu_{kh}(\hat\bmu^h)=\bar\mu_k^h$ for $0\leq k\leq N$ taking expectations, we deduce that
\begin{equation}
J_h^\pi=\E[F_h(X^h,\hat\bmu^h)],
\qquad
J^\pi=\E^{\bar\p}[F(X,\hat\bmu)].
\label{eq:policy-values-as-functionals}
\end{equation}

By the definition of the pushforward marginal $\mu_t(q)=(e_t^X)_\#q$,
\begin{equation}
\sup_{t\leq T}W_2(\mu_t(q),\mu_t(q'))
\leq W_{2,\hat\Omega}(q,q').
\end{equation}
Recall that $\mathsf d((x,q),(x',q'))=\|x-x'\|_\infty+W_{2,\hat\Omega}(q,q')$.
Assumption~\ref{ass:policy-rewards} therefore gives
\begin{equation}
|F(x,q)-F(x',q')|
\leq(TL_r+L_g)\mathsf d\bigl((x,q),(x',q')\bigr).
\end{equation}
Because $\mathcal E_W(h)=W_{1,\mathsf d}\bigl(
\law(X^h,\hat\bmu^h),\law_{\bar\p}(X,\hat\bmu)\bigr)$
(see Subsection~\ref{sec:fixed-policy-values}), Kantorovich--Rubinstein duality gives
\begin{equation}
\left|\E[F(X^h,\hat\bmu^h)]
-\E^{\bar\p}[F(X,\hat\bmu)]\right|
\leq(TL_r+L_g)\mathcal E_W(h).
\label{eq:policy-transport-bound}
\end{equation}

It remains to derive the bound of the time discretization error in the running
reward. In light of the grid increment estimate \eqref{eq:stopping-time-increment}
with deterministic indices $k,k+1$, together with linear interpolation, we obtain that, for $kh\leq t\leq(k+1)h$ and $0\leq k<N$,
\begin{equation}
\E|X_t^h-X_{kh}^h|^2
\leq\E|\bar X_{k+1}^h-\bar X_k^h|^2
\leq C_Th.
\end{equation}
The two time evaluations under $\hat\bmu^h$ then provide a coupling
of $\mu_t^h$ and $\mu_{kh}^h$. Taking expectations and using
\eqref{eq:conditional-path-law-h}, we get that
\begin{equation}
\E W_2(\mu_t^h,\mu_{kh}^h)^2
\leq\E\int_{\hat\Omega}|x_t-x_{kh}|^2
\hat\bmu^h(\dd x,\dd y,\dd w)
=\E|X_t^h-X_{kh}^h|^2
\leq C_Th.
\end{equation}
The terminal rewards in $F_h$ and $F$ coincide. The Lipschitz bound
on $\bar r^\pi$ and Cauchy--Schwarz therefore yield
\begin{align}
&\left|\E[F_h(X^h,\hat\bmu^h)-F(X^h,\hat\bmu^h)]\right|\nonumber\\
&\quad\leq L_r\sum_{k=0}^{N-1}\int_{kh}^{(k+1)h}
\left(\E|X_{kh}^h-X_t^h|
+\E W_2(\mu_{kh}^h,\mu_t^h)\right)\,\dd t
\leq C_TL_r\sqrt h.
\label{eq:policy-quadrature-bound}
\end{align}
Combining \eqref{eq:policy-values-as-functionals},
\eqref{eq:policy-transport-bound} and
\eqref{eq:policy-quadrature-bound} gives \eqref{eq:fixed-policy-value-bounds}. To conclude that $J_h^\pi\to J^\pi$, it suffices to show that $\mathcal E_W(h)\to0$.

Now, by Corollary~\ref{cor:full-convergence}, the joint law
$\law(X^h,\hat\bmu^h)$ converges weakly to $\law_{\bar\p}(X,\hat\bmu)$
as $h\downarrow0$. Moreover, the family of distances from $(0,\delta_0)$,
\begin{equation}
\left\{\|X^h\|_\infty+W_{2,\hat\Omega}(\hat\bmu^h,\delta_0):0<h\leq1\right\},
\end{equation}
is uniformly integrable (see Lemma~\ref{lemma:uniform-integrability}
and the proof of Proposition~\ref{prop:mu-tightness}).
Hence the joint laws also converge in the Wasserstein metric $W_{1,\mathsf d}$,
i.e., $\mathcal E_W(h)\to0$.
\end{proof}

\appendix

\section{Technical Setup of Discrete and Limiting Systems}\label{sec:technical-formulation}

\subsection{Discrete histories and conditional laws}\label{sec:interpolation}

The full discrete history is
\[
\mathcal H_k^h
:=\sigma\big(X_0,a_j^h,\varepsilon_j,\varepsilon_j^0:\,1\leq j\leq k\big),
\qquad \mathcal H_0^h:=\sigma(X_0).
\]
Recall from Subsection~\ref{sec:discrete-model} that $N_h=\floor{T/h}+1$
and that the common-noise history through step $k$ is
$\mathcal F_k^0=\sigma(\varepsilon_j^0:1\leq j\leq k)$.
All filtrations of the discrete model are understood to be completed
with the $\p$-null sets. For each $k$, we fix an $\mathcal F_k^0$-measurable
version of the regular conditional law
$\bar\mu_k^h=\law(\bar X_k^h\mid\mathcal F_k^0)$.

Under Assumption~\ref{ass:discrete}, iterating the sampling rule
\eqref{eq:conditional-sampling} shows that the common noise sequence
after step $k$ is independent of $\mathcal H_k^h$. Consequently,
\begin{equation}
\law\big(\bar X_k^h\mid\mathcal F_{N_h}^0\big)=\bar\mu_k^h,
\qquad 0\leq k\leq N_h,
\end{equation}
and hence \eqref{eq:conditional-path-law-h} gives
$\mu_{t_k}^h=\bar\mu_k^h$ almost surely whenever $t_k\leq T$.
For each $t\in[0,T]$, the same independence and the
$\mathcal H_{\ceil{t/h}}^h$-measurability of $X_t^h$ give
\begin{equation}
\mu_t^h
=\law\big(X_t^h\mid\mathcal F_{N_h}^0\big)
=\law\big(X_t^h\mid\mathcal F_{\ceil{t/h}}^0\big)
\quad\text{$\p$-a.s.}
\end{equation}
We establish tightness of $(X^h,Y^h,W^h,B^h)$ in
Proposition~\ref{prop:X-tightness}. Lemma~\ref{lemma:uniform-integrability}
provides the second-moment tail control used to prove tightness of
$\hat\bmu^h$ in Proposition~\ref{prop:mu-tightness}.

\subsection{Canonical spaces and filtrations}\label{sec:canonical-formulation}

We characterize the joint law
\begin{equation}
\bar\p:=\law(X,Y,W,B,\hat\bmu)
\end{equation}
by adopting the relaxed formulation of
\citet[Section~2.3]{DjetePossamaiTan2022}.
As $\pi$ is fixed, the relaxed control
$\Lambda_t(\dd u):=\pi(\dd u\mid X_t,\mu_t)$ is determined by the
state and its conditional law. Thus the canonical joint law also
determines the law of $(X,Y,\Lambda,W,B,\hat\bmu)$.

For convenience, we work on the following two canonical spaces
(see Section 2.3 of \cite{DjetePossamaiTan2022}):
\begin{equation}
\hat\Omega=\C^d\times\C^d\times\C^n,\qquad
\bar\Omega=\hat\Omega\times\C^l\times\Pc_2(\hat\Omega).
\end{equation}
We use the uniform topologies on the path coordinates and the
$2$-Wasserstein topology on $\Pc_2(\hat\Omega)$, and denote the
corresponding Borel sigma-fields by $\hat\f$ and $\bar\f$.
The canonical coordinates are $(\hat X,\hat Y,\hat W)$ and
$(X,Y,W,B,\hat\bmu)$, respectively. On $\hat\Omega$, we consider
the natural filtration $\hat\mF=\{\hat\f_t\}_{t\in[0,T]}$
generated by $(\hat X,\hat Y,\hat W)$, namely,
\begin{equation}
\hat \f_t:=\sigma\big((\hat X_s,\hat Y_s,\hat W_s): s\leq t\big), \quad t\in [0,T].
\end{equation}
On $\bar\Omega$, we denote by $\bar\mF=\{\bar\f_t\}_{t\in[0,T]}$
the filtration generated by $(X,Y,W,B)$ and the process
$(\hat\mu_t)_{t\in[0,T]}$, namely,
\begin{equation}
\bar \f_t:=\sigma\big((  X_s,  Y_s,  W_s,  B_s,\langle \hat\mu_s,\phi\rangle ): \phi\in C_b(\hat\Omega), s\leq t\big), \quad t\in [0,T],
\end{equation}
where $\hat\mu_t=(\hat X_{\cdot\wedge t},\hat Y_{\cdot\wedge t},\hat W)_\#\hat\bmu$.
To encode the common noise information, let
$\bar\mG:=\{\bar\g_t\}_{t\in[0,T]}$ be the filtration generated
by $B$ and the process $(\hat\mu_t)_{t\in[0,T]}$, namely,
\begin{equation}
\bar \g_t:=\sigma\big((  B_s,\langle \hat\mu_s,\phi\rangle ): \phi\in C_b(\hat\Omega), s\leq t\big), \quad t\in [0,T].
\end{equation}
These components constitute the raw canonical filtrations. For a probability
measure $\bar\p$ on $(\bar\Omega,\bar\f)$, we write
$\bar\p^{\bar\g_T}_{\bar\omega}$ for a regular conditional
probability kernel given the raw sigma-field $\bar\g_T$.
When integrated over $\hat\Omega$, this notation denotes its
$(X,Y,W)$-marginal. We use analogous notation on extensions of the
canonical space. Martingale statements use the completion under the
probability measure appearing in that statement.

\subsection{Weak formulation for limit dynamics}\label{sec:conditional-martingale-formulation}

We apply the two martingale conditions of
\citet[Proposition~B.1]{DjetePossamaiTan2022} to the action-dependent
common-noise coefficient. Propositions~\ref{prop:limit-common-martingale}
and~\ref{prop:limit-conditional-martingale} show that every
subsequential limit of the discrete system satisfies both.

\begin{defi}\label{def:weak-solution}
    Fix $\lambda\in\Pc_2(\mR^d)$ and a Borel stochastic kernel $\pi$
    on $U$ given $\mR^d\times\Pc_2(\mR^d)$.
    A probability measure $\bar\p$ on $(\bar\Omega,\bar\f)$ is a weak
    solution to \eqref{eq:limit-sde-relaxed} with randomized policy
    $\pi$ and initial distribution $\lambda$ if it satisfies
    \begin{equation}
\E^{\bar\p}\Big[\|X\|_\infty^2+\|Y\|_\infty^2
    +\|W\|_\infty^2+\|B\|_\infty^2
+\int_{\hat\Omega}
    \big(\|x\|_\infty^2+\|y\|_\infty^2+\|w\|_\infty^2\big)
    \hat\bmu(\dd x,\dd y,\dd w)\Big]<\infty
\end{equation}
    and the following four conditions hold:
    \begin{enumerate}
        \item $\bar\p((\hat X_0)_\#\hat\bmu = \lambda, X_0=Y_0,W_0=0,B_0=0)=1$;
        \item For $\bar\p$-a.s. $\bar\omega\in \bar\Omega$,
        \begin{equation}
\hat\mu_t(\bar\omega) = (  X_{\cdot\wedge t},  Y_{\cdot\wedge t},  W)_\#\bar\p^{\bar\g_T}_{\bar\omega},\quad \forall t\in [0,T].
\end{equation}
        \item For all $f \in C^2_b(\mR^d\times \mR^l)$,
        \begin{equation}
M^f_t: = f(  Z_t,  B_t)   -f(Z_0,B_0)-\int_0^t \frac{1}{2}{\rm Tr}[a_0(X_s,\mu_s)\nabla^2f(Z_s,B_s)]ds, \quad t\in [0,T]
\end{equation}
        is a $(\bar\p,\bar\mF)$-martingale, where $Z_t:=X_t-Y_t$.
        Recall that $\mu_t$ is the state marginal of $\hat\bmu$, and set
        \begin{equation}
a_0(x,\mu) = \left(\begin{array}{c}
{\bar\sigma^0(x,\mu)}\\
I_{l}
           \end{array}\right)\left(\begin{array}{c}
{\bar\sigma^0(x,\mu)}\\
I_{l}
           \end{array}\right)^\trans,\quad \forall (x,\mu)\in \mR^d\times \Pc_2(\mR^d).
\end{equation}
    \item For $\bar\p$-a.s. $\bar\omega\in \bar\Omega$,
    \begin{align}
        \hat M^\varphi_t
        &:=\varphi(\hat Y_t,\hat W_t)-\varphi(\hat Y_0,\hat W_0)\nonumber\\
        &\quad-\int_0^t\int_U\hat\Lc\varphi(\hat X_s,\hat Y_s,\hat W_s,\mu_s(\bar\omega),u)
        \pi(\dd u\mid\hat X_s,\mu_s(\bar\omega))\,\dd s,
        \quad t\in[0,T],
    \end{align}
    is a $(\hat \bmu(\bar\omega),\hat \mF)$-martingale for any $\varphi\in C^2_b(\mR^d\times \mR^n)$. With $\hat b(x,\mu,u):=(b(x,\mu,u),0_n)$, the generator $\hat \Lc$ is defined via
    \begin{align}
        &\hat\Lc\varphi(x,y,w,\mu,u) = \nabla\varphi(y,w)\cdot\hat b(x,\mu,u) + \frac{1}{2}{\rm Tr}[\hat a(x,\mu,u) \nabla^2\varphi(y,w) ],\\
        &\hat a(x,\mu,u) = \left(\begin{array}{c}
\sigma(x,\mu,u)\\
I_{n}
           \end{array}\right)\left(\begin{array}{c}
\sigma(x,\mu,u)\\
I_{n}
           \end{array}\right)^\trans\nonumber\\
        &\hspace{4.2em}{+
        \begin{pmatrix}
        \big(\sigma^0(x,\mu,u)-\bar\sigma^0(x,\mu)\big)
        \big(\sigma^0(x,\mu,u)-\bar\sigma^0(x,\mu)\big)^\trans & 0\\
        0 & 0
        \end{pmatrix}},
    \end{align}
    for any $(x,y,w,\mu, u)\in \mR^d\times \mR^d\times \mR^n\times \Pc_2(\mR^d)\times U$.
    \end{enumerate}

We denote $\bar\p \in R(\lambda, \pi)$ if $\bar\p$ is a weak solution to \eqref{eq:limit-sde-relaxed} with randomized policy $\pi$ and initial distribution $\lambda$.

\end{defi}

\bibliographystyle{abbrvnat}
\bibliography{ref}
\end{document}